\documentclass[11pt]{amsart}
\usepackage[margin=1in]{geometry}
\usepackage{amsmath,amssymb,amsthm,mathtools}
\usepackage{microtype}
\usepackage[colorlinks=true,citecolor=blue,linkcolor=black,urlcolor=blue]{hyperref}
\usepackage[nameinlink,noabbrev]{cleveref}

\newtheorem{theorem}{Theorem}[section]
\newtheorem{proposition}[theorem]{Proposition}
\newtheorem{lemma}[theorem]{Lemma}
\newtheorem{corollary}[theorem]{Corollary}

\newtheorem{problem}[theorem]{Problem}
\theoremstyle{definition}

\newtheorem{remark}[theorem]{Remark}

\newcommand{\CP}{\mathbb{CP}}
\newcommand{\Z}{\mathbb Z}
\newcommand{\Q}{\mathbb Q}
\newcommand{\Sha}{\operatorname{Sha}}

\title[Symplectic configurations and exotic four-manifolds]{Symplectic Configurations on Dolgachev Surfaces and Exotic Four-Manifolds}
\author{Anar Akhmedov}
\address{School of Mathematics, University of Minnesota, Minneapolis, MN 55455, USA}
\curraddr{Visiting Scholar, Department of Mathematics, Harvard University, Cambridge, MA 02138, USA}
\email{akhmedov@math.harvard.edu}
\author{B. Doug Park}
\address{Department of Pure Mathematics, University of Waterloo, Waterloo, ON N2L 3G1, Canada}
\email{bdpark@uwaterloo.ca}
\author{Sai-Kee Yeung}
\address{Department of Mathematics, Purdue University, West Lafayette, IN 47907, USA}
\email{yeungs@purdue.edu}
\subjclass[2020]{14J27, 14J29, 57K40, 53D05}
\keywords{Dolgachev surfaces, rational multisections, integral lattices, braid monodromy}
\date{}

\begin{document}
\hypersetup{pdftitle={Symplectic Configurations on Dolgachev Surfaces and Exotic Four-Manifolds},pdfauthor={Anar Akhmedov, B. Doug Park, and Sai-Kee Yeung}}
\raggedbottom
\begin{abstract}
We construct two triples of disjoint symplectic rational six-sections on a common marked
Dolgachev surface $E(1)_{2,3}$, with any prescribed admissible projection. The associated
$(-3,-2,-2)$ plumbing configurations are componentwise homologous after an ambient
diffeomorphism, but their complements have nonisomorphic fundamental groups.
Consequently, the order-seven quotients of the corresponding fake projective planes
are homotopy equivalent but not homeomorphic, and the fundamental groups of their
smooth loci are not abstractly commensurable. We establish relative realization
results and braid-monodromy obstructions for immersed six-sections, and construct
a symplectic rational blowdown in Keum's configuration yielding an exotic
$\CP^2\#8\overline{\CP}{}^2$. We also construct simply connected minimal symplectic
four-manifolds homeomorphic to
$\#_n(S^2\times S^2)$ and $\#_n(\CP^2\#\overline{\CP}{}^2)$
for every odd $n\ge5$. These manifolds contain disjoint primitive square-zero
symplectic surfaces of genera one and two with simply connected joint complement,
and each homeomorphism type admits infinitely many distinct smooth structures.
\end{abstract}
\maketitle

\section{Introduction}
The order-seven quotients of Keum's fake projective plane and the
$\mathrm{C20}$ plane give rise to triples of rational six-sections on
$(2,3)$-Dolgachev surfaces
\cite{Keum,KeumQuotients,BorisovKeum,YeungExotic}.
Each six-section occurs in a $(-3,-2,-2)$ plumbing. We realize the two
triples on one marked $E(1)_{2,3}$, with prescribed projection and a
common symplectic form, and compare the complements of the resulting
plumbings. The componentwise homology classes agree after an ambient
diffeomorphism, whereas the complement groups do not.

We use the rational elliptic surface
$y^2+uxy+v^3y=x^3$, with marked logarithmic transforms of orders
$2$ and $3$, as specified in \cref{sec:precursor}. Its order-three
translation is denoted $\tau$, and the components $\Theta_i$ of the
$I_9$ fiber are indexed by $\Z/9$, so that
$\tau\Theta_i=\Theta_{i+3}$. A holomorphic degree-six map
$g:\mathbb P^1\to\mathbb P^1$ is \emph{admissible} if its profiles over
the double and triple logarithmic values are $2^3$ and $3^2$, and
its other three branch values are simple, distinct, and regular.
Equivalently, after a M\"obius change of coordinate on the base,
$g=C^2/Q^3$, with $\deg C=3$, $\deg Q=2$, and simple disjoint zero
sets.

\begin{theorem}\label{thm:embedded-pattern-two}
For every admissible $g$, there are two triples
$(S_\nu,\tau S_\nu,\tau^2 S_\nu)$, $\nu=\mathrm{I},\mathrm{II}$,
of embedded spheres in $E(1)_{2,3}$ that are symplectic for one
$\tau$-invariant form. Each sphere has square $-3$ and projection
$g$ under an orientation-preserving parametrization. The spheres
within each triple are pairwise disjoint. The $I_9$ incidence
multisets of $S_{\mathrm I}$ and $S_{\mathrm{II}}$ are
\[
\{1,2,2,5,8,8\}\quad\text{and}\quad\{1,2,5,5,5,8\},
\]
respectively. For either triple, the spheres
$\tau^jS_\nu,\Theta_{1+3j},\Theta_{3j}$, for $j=0,1,2$, form
three disjoint chains of type $(-3,-2,-2)$.
\end{theorem}

\begin{theorem}\label{thm:main-complements}
Let $W_{\mathrm I}$ and $W_{\mathrm{II}}$ be the complements of
the plumbing neighborhoods in \cref{thm:embedded-pattern-two}.
Both have first homology $\Z/7$. Let $\widehat W_\nu\to W_\nu$ be the
cover corresponding to $[\pi_1(W_\nu),\pi_1(W_\nu)]$. Then
\[
H_1(\widehat W_{\mathrm I};\Z)\cong(\Z/2)^6,\qquad
H_1(\widehat W_{\mathrm{II}};\Z)\cong(\Z/2)^3 .
\]
In particular, the complements have nonisomorphic fundamental groups.
An orientation-preserving diffeomorphism of $E(1)_{2,3}$ carries the
classes of the nine plumbing spheres in pattern II to the corresponding
classes in pattern I, with chain $j$ matched to chain $-j$. After
moving the pattern II embedding by this diffeomorphism, the two
embeddings are componentwise homologous and symplectic for cohomologous
forms. The diffeomorphism can be taken equal to the identity near
a chosen generic regular fiber, and the forms are cohomologous
relative to this neighborhood.
\end{theorem}

Let $Y_{\mathrm K}$ and $Y_{\mathrm C}$ denote the order-seven quotients
of Keum's fake projective plane and the $\mathrm{C20}$ plane, respectively.
Each has three singularities of type $\frac17(1,3)$
\cite{KeumQuotients,BorisovKeum}.

\begin{corollary}\label[corollary]{cor:coarse-quotients}
The underlying spaces of $Y_{\mathrm K}$ and $Y_{\mathrm C}$ are homotopy
equivalent but not homeomorphic. The fundamental groups of their smooth
loci are not abstractly commensurable. In particular, no connected finite
cover of one smooth locus is homotopy equivalent to a connected finite
cover of the other.
\end{corollary}

\begin{theorem}\label{thm:main-normalization}
Fix an admissible $g$ and nonnegative integers $n_0,\ldots,n_8$ with
$\sum_i n_i=6$ and $\sum_i i n_i\equiv2\pmod3$. There is a
symplectically immersed rational six-section with $I_9$ incidence
vector $(n_i)$, projection $g$, any prescribed odd homological
self-intersection, and normal Euler number $-3$. Its lift to the
normalized pullback is a smooth section. One may prescribe the
standard meridian disks, transverse component germs and positive
simple branch germs as in \cref{prop:relative-immersed}.
For either incidence pattern of \cref{thm:embedded-pattern-two},
taking square $-3$ gives pairwise algebraic intersection zero
among the three translates.
\end{theorem}

The principal results are \cref{thm:embedded-pattern-two,thm:main-complements}:
the simultaneous symplectic realization of two algebraically known
six-section patterns on a fixed marked Dolgachev surface, and the
distinction between their plumbing complements. The algebraic
configurations originate in \cite{Keum,KeumQuotients,BorisovKeum};
the complement comparison also uses known arithmetic information
about the fake projective planes. Here the marking includes the chosen
logarithmic-transform fibers, the indexing of the $I_9$ components,
and the prescribed projection $g$. The relative comparison in
\cref{thm:main-complements} fixes a neighborhood of a generic
regular fiber. The geometric transfer and group calculations appear in
\cref{sec:embedded-transfer,sec:cyclic-cover}.

The immersed realization theorem and its braid obstruction are
proved in \cref{sec:nearby-normalization,sec:configuration-descent}.
The subsequent sections treat the Keum covering contour, gluings of
plumbing exteriors, a rational blowdown, and restrictions on small
covers of the order-seven quotients. These results do not assert
new diffeomorphism types where that distinction remains open.

Section~\ref{sec:spin-zero} develops a second, relative construction:
two square-zero symplectic tori with simply connected joint complement
are replaced by a torus and a genus-two surface with the same
complement property. Its normal-gluing parity calculation yields
signature-zero examples with additional marked surface configurations.
The existence ranges alone are not new; compare
\cite{APS2023,Baykur2026}.

\section{The Jacobian and the logarithmic transformations}
\label{sec:precursor}

We reserve $X$ for Keum's intermediate surface.

\begin{proposition}\label[proposition]{prop:rational-precursor}
In the classification of extremal rational elliptic surfaces
\cite{MirandaPersson,MirandaPerssonTorsion}, consider the following model. Let $J\to\mathbb P^1$ be the
minimal regular model of
\begin{equation}\label{eq:weierstrass-i9}
 y^2+u xy+v^3y=x^3,
 \qquad [u:v]\in\mathbb P^1.
\end{equation}
Then $J$ has singular fibers $I_9+3I_1$ and Mordell--Weil group $\mathbb Z/3$.
Its three sections
\[
 O,\qquad P=(0,0),\qquad -P=(0,-v^3)
\]
are pairwise disjoint embedded $(-1)$-spheres.  After a cyclic labeling of the
$I_9$ components, they meet $\Theta_0,\Theta_3,\Theta_6$, respectively.
\end{proposition}
\begin{proof}
For \eqref{eq:weierstrass-i9},
\[
 c_4=u(u^3-24v^3),\qquad
 \Delta=v^9(u^3-27v^3).
\]
The fiber at $v=0$ is split multiplicative of type $I_9$; those at
$u^3=27v^3$ are nodal of type $I_1$, and all others are smooth.
The fundamental line bundle is $\mathcal O_{\mathbb P^1}(1)$, so
$\chi(\mathcal O_J)=1$ and the minimal elliptic surface with section
is rational. The tangent $y=0$ meets the generic cubic three times
at $P$, giving $P$ exact order three and $-P=(0,-v^3)$.

The trivial lattice is $\langle O,F\rangle\oplus A_8$, whose first
summand is the odd unimodular plane with Gram matrix
$\bigl(\begin{smallmatrix}-1&1\\1&0\end{smallmatrix}\bigr)$
\cite{SchuettShioda}. Shioda--Tate \cite{Shioda} gives Mordell--Weil
rank zero; the discriminant formula and unimodularity of
$\operatorname{NS}(J)$ give
\[
 |\operatorname{MW}(J)_{\mathrm{tors}}|^2=|\operatorname{disc}(A_8)|=9.
\]
Each section of a rational elliptic surface is a rational curve of square
$-1$.  If $P$ meets component $\Theta_j$ of the $I_9$ fiber, the height
formula gives
\[
 0=2\chi(\mathcal O_J)+2(P\cdot O)-\frac{j(9-j)}9.
\]
The case $j=0$ would force $0=2+2(P\cdot O)$, which is impossible.
The nonzero component class has order three, so $j=3$ or $6$
and $P\cdot O=0$.
Translation gives pairwise disjointness; inversion exchanges
$\Theta_3$ and $\Theta_6$.
\end{proof}

Fix an oriented basis $a,b$ of a regular fiber with $a\cdot b=1$.  For a
primitive class $pa+qb$, use the right-twist convention
\[
 D_{(p,q)}=
 \begin{pmatrix}1-pq&p^2\\-q^2&1+pq\end{pmatrix}.
\]
\begin{proposition}\label[proposition]{prop:explicit-mcg}
There is a positive genus-one factorization with the fiber types of $J$:
\[
 t_b\,t_{3a+2b}\,t_{3a+b}\,t_a^9=1
 \qquad\text{in }\operatorname{Mod}(T^2).
\]
In this factorization, the three fishtail vanishing cycles are
$b,3a+2b,3a+b$.
\end{proposition}
\begin{proof}
Direct multiplication gives
\[
 D_bD_{(3,2)}D_{(3,1)}=
 \begin{pmatrix}1&-9\\0&1\end{pmatrix}=D_a^{-9}.
\]
Since $\operatorname{Mod}(T^2)\cong SL(2,\mathbb Z)$, the relation follows.
\end{proof}
We next identify this factorization for $J$. A full marking also
specifies a geometric torsion generator, ordered Tate components,
and based configuration-space paths.

\begin{proposition}
\label[proposition]{prop:actual-linear-monodromy}
The Jacobian $J$ admits an oriented fiber basis and distinguished
base paths for which its linear monodromy factorization is
$t_b t_{3a+2b}t_{3a+b}t_a^9=1$. Projectively its image is
$\Gamma^0(9)=\{[A]\in PSL_2(\mathbb Z): A_{12}\equiv0\pmod9\}$.
Its $SL_2(\mathbb Z)$ image in this basis is the lift with both diagonal
entries congruent to one modulo three.
\end{proposition}
\begin{proof}
For $J$ the $j$-map is
\[
j=\frac{u^3(u^3-24v^3)^3}{v^9(u^3-27v^3)},\qquad
j-1728=\frac{(u^6-36u^3v^3+216v^6)^2}
                  {v^9(u^3-27v^3)}.
\]
The degree-twelve Belyi passport is $(3^4),(2^6),(9,1,1,1)$, with
total ramification $8+6+8=22$. Contracting the bivalent white vertices
gives a trivalent planar graph with four vertices, six edges, three
monogons and a face of length nine. Trivalence places the loops at
distinct vertices; connectivity joins their free half-edges to the
fourth. Permuting the leaves and the half-edges of each loop identifies
all oriented embeddings, proving uniqueness of the dessin.

Put
$S=\bigl(\begin{smallmatrix}0&-1\\1&0\end{smallmatrix}\bigr)$,
$R=\bigl(\begin{smallmatrix}0&-1\\1&1\end{smallmatrix}\bigr)$,
$r=R^{-1}$, and $T=D_a$. The twelve left cosets of $\Gamma^0(9)$
are primitive projective top rows modulo nine. Representatives and
right actions are as follows:
\[
\begin{array}{c|c|c|rrr}
i&\text{row}&A_i&S&R&T\\\hline
1&(1,0)&1&2&2&3\\
2&(0,1)&S&1&3&2\\
3&(1,1)&r&4&1&5\\
4&(1,8)&rS&3&5&1\\
5&(1,2)&rSR&7&6&9\\
6&(1,5)&rSr&8&4&11\\
7&(1,4)&rSRS&5&9&6\\
8&(1,7)&rSrS&6&11&4\\
9&(1,3)&rSRSR&10&10&7\\
10&(3,2)&rSRSr&9&7&10\\
11&(1,6)&rSrSR&12&12&8\\
12&(3,1)&rSrSr&11&8&12
\end{array}
\]
The $S,R,T$ cycle types $(2^6),(3^4),(9,1,1,1)$ give the same dessin.
The subgroup is torsion free of index twelve and uniformizes a
genus-zero surface with four cusps. The $j$-map identifies it with
the projective period monodromy of $J$: ramification over each
modular orbifold point has exactly its order, and there is no other
ramification away from the cusps.

Write $B=D_b$, $C=D_{(3,2)}$, and $D=D_{(3,1)}$.
Computing $A_i X A_{iX}^{-1}$ for $X=S,R$ in the displayed table
gives, projectively, only the nonidentity Schreier generators
\[
B^{\pm1},\qquad BC^{\pm1}B^{-1},\qquad BD^{\pm1}B^{-1}.
\]
The subgroup is free of rank three, so its generators $B,C,D$ form
a free basis. The positive primitive parabolics $B,C,D$ represent
the three width-one cusps,
at $0,3/2,3$, respectively. The width-nine cusp is at infinity,
and $T^9BCD=1$. These positive peripheral classes give an orientation-preserving
peripheral identification of the punctured spheres. The peripheral
Dehn--Nielsen--Baer theorem
\cite[Theorem 8.8]{FarbMargalit} supplies
distinguished paths with this tuple; cyclic rotation gives the stated
order. Semistability of all four singular fibers of $J$ forces
their positive local monodromies to have trace two, determining the
$SL_2$ lift on the free basis. Each displayed matrix has diagonal
entries one modulo three, whereas $-I$ does not.
\end{proof}

The invariant torsion subgroup is $\langle b/3\rangle$.
The sign of $P$ is fixed together with the Tate component ordering.
Fukae's Table~3, No.~63 \cite{Fukae}, gives the same linear tuple
after conjugating the cycle vectors by $T^2$.

Translation by $P$ rotates the $I_9$ components by three. Its resolved
quotient has four $I_3$ fibers: at each nodal fiber the quotient of the fixed
node has an $A_2$ singularity \cite[Sections 7.6--7.8]{SchuettShioda}.
The logarithmic construction below preserves this translation.

In the following two lemmas the projection of a multisection to the
base is an orientation-preserving branched covering.

\begin{lemma}\label[lemma]{lem:boundary-slope}
Suppose an $m$-log transform is specified by
\[
 \phi_m(\mu_m)=m\mu+p_ma+q_mb.
\]
If a degree-$d$ multisection transverse to the reduced multiple fiber extends
over the filling, then $m\mid d$, its local permutation has type
$m^{d/m}$, and its exterior boundary braid has total fiber winding
$-(d/m)(p_m,q_m)$, up to the common boundary-orientation convention.
An isotopy through collision-free framed braids to the boundary
braid of $d/m$ disjoint standard meridian disks suffices for capping.
The cycle slopes and framing do not determine that isotopy class.
\end{lemma}
\begin{proof}
In a sufficiently small filling neighborhood, each transverse
intersection cuts out a meridian disk with boundary $\mu_m$.
Its image winds $m$ times around the base with fiber component
$(p_m,q_m)$. Summing the $d/m$ boundary classes gives the formula.
Conversely, perform the collar braid isotopy and attach the meridian disks.
\end{proof}

For the signed logarithmic transforms constructed below, each filling meridian has
slope $s_m a+m\mu$, with $s_2=1$ and $s_3=-1$. These homology classes do not
determine the boundary braid or its relative normal framing.

\begin{lemma}
\label[lemma]{lem:forced-ramification}
Let $C$ be an embedded degree-six multisection of an $E(1)_{2,3}$ fibration.
Assume that $C$ meets the smooth locus of each reduced multiple fiber
transversely.  The monodromy of $C\to\mathbb P^1$ at the double fiber has type
$(2^3)$ and that at the triple fiber has type $(3^2)$.  If $C$ is rational,
the residual ramification divisor has degree three.
\end{lemma}
\begin{proof}
For a multiple fiber $mF_{\rm red}$,
\[
 C\cdot F_{\rm red}=\frac{C\cdot F}{m}=\frac6m.
\]
The base coordinate has order $m$ on $C$ at each intersection.
The $6/m$ branches of index $m$ give cycle type $m^{6/m}$ and
ramification contributions three and four. Riemann--Hurwitz gives
total ramification $2\cdot6-2=10$, leaving $10-3-4=3$.
\end{proof}

\begin{proposition}\label[proposition]{prop:passport}
Compose permutations from right to left and set
\[
 \sigma_2=(12)(34)(56),\qquad
 \sigma_3=(136)(254),
\]
\[
 \tau_1=(14),\qquad \tau_2=(26),\qquad \tau_3=(35).
\]
Then
\[
 \sigma_2\sigma_3\tau_1\tau_2\tau_3=1,
\]
and the generated action is the full symmetric group $S_6$.  The corresponding
branched cover of the base has source a sphere and ramification profiles
\[
 (2^3),\quad(3^2),\quad(2),\quad(2),\quad(2).
\]
\end{proposition}
\begin{proof}
Direct calculation gives
\[
 \sigma_2\sigma_3=(14)(26)(35)=\tau_1\tau_2\tau_3.
\]
The right side is an involution. Conjugation by $\sigma_3$ gives
$(23),(15)$ and $(46)$; together with $(14),(26),(35)$ these form a
connected graph on six letters and generate $S_6$. The total
ramification $3+4+1+1+1=10$ gives genus zero by Riemann--Hurwitz.
\end{proof}

Embedded realization requires a lift of the permutation factorization
to the configuration bundle with the specified slopes, framing and
positive branch germs. At a nodal
value a positive simple branch has local form $xy=t$ with
$x=x_0+w$, $y=w^2/(x_0+w)$, and $x_0\ne0$. The configuration base
omits the singular, logarithmic, and residual branch values.

Order the $I_9$ components as
\[
 A_1,A_2,A_3,B_1,B_2,B_3,C_1,C_2,C_3.
\]
The two incidence patterns from Keum \cite[Section~3]{Keum} are
\[
 E_1\cdot A_2=E_2\cdot B_2=E_3\cdot C_2=1
\]
and, for $(\alpha,\beta,\gamma)=(2,1,2)$ or $(1,3,1)$,
\[
\begin{aligned}
 E_1\cdot(A_3,B_3,C_3)&=(\alpha,\beta,\gamma),\\
 E_2\cdot(A_3,B_3,C_3)&=(\gamma,\alpha,\beta),\\
 E_3\cdot(A_3,B_3,C_3)&=(\beta,\gamma,\alpha),
\end{aligned}
\]
with all other component intersections zero.  In component labels modulo nine,
the first six-section must realize
\[
 \{1,2,2,5,8,8\}\quad\text{or}\quad\{1,2,5,5,5,8\},
\]
and the other two multisets are obtained by adding three and six.  Both
multisets reduce on the quotient $I_3$ to
\[
 \{1,2,2,2,2,2\}\pmod3.
\]
The two upstairs patterns differ in their deck displacements.

\subsection{An explicit degree-six base cover}
\begin{proposition}\label[proposition]{prop:explicit-base-cover}
The rational map
\[
f(z)=\frac{(z^3+z+1)^2}{(z^2+1)^3}
\]
has degree six, monodromy $S_6$, and ramification profiles $(2^3),(3^2),(2),(2),(2)$. Its three residual simple branch values are
\[
c_\pm=\frac{63\pm5\sqrt5}{54},\qquad1.
\]
\end{proposition}
\begin{proof}
The cubic has discriminant $-31$ and is nonzero at $\pm i$, giving
three double zeros and two triple poles. Differentiation gives
\[
f'(z)=\frac{2(z^3+z+1)(z^2-3z+1)}{(z^2+1)^4}.
\]
The residual critical points $(3\pm\sqrt5)/2$ have values $c_\pm$, the
roots of $729t^2-1701t+961$. At infinity, $f=1-z^{-2}+O(z^{-3})$ gives
the third simple branch value, $1$.

Connectedness of the source gives transitivity. On two blocks of size three, only the
fixed-point-free involution could act nontrivially, interchanging them.
On three blocks of size two, the element of type $3^2$ induces a
three-cycle, the involution has order at most two, and the transpositions
fix the blocks. Both contradict the product relation, so the action is
primitive. The graph of conjugates of a transposition is then connected,
since its components form blocks; its edges generate $S_6$.
\end{proof}

Put $\omega=e^{2\pi i/3}$ and let $h$ be the unique M\"obius transformation taking $c_+,c_-,1$ to $3,3\omega,3\omega^2$, respectively. Then $g=h\circ f$ places the three simple branches at the three nodal values of \cref{eq:weierstrass-i9}. The real circle maps to the circle $|u/v|=3$, so $h(0)$ and $h(\infty)$ are distinct regular values, suitable for the two logarithmic fibers. The $I_9$ value is not a branch value. The relatively minimal pulled-back Jacobian has fibers
\[
6I_9+3I_2+12I_1,
\]
with $e=72$ and $\chi(\mathcal O)=6$. Its fundamental line bundle
is $\mathcal O_{\mathbb P^1}(6)$, so $R^1\pi_*\mathcal O=
\mathcal O_{\mathbb P^1}(-6)$ and $q=0$. Hence $p_g=5$.

\begin{lemma}
\label[lemma]{lem:holomorphic-log-markings}
At the regular values $h(0),h(\infty)$, choose transported oriented fiber
markings $a,b$ with $P=b/3$. There is a compact holomorphic logarithmic
transform $E(1)_{2,3}$ of $J$, identified with $J$ outside the two chosen
neighborhoods, whose gluing matrices are $M_{2,1},M_{3,-1}$ in these
markings. Here the columns of $M_{m,s}$ express the filling cycles in
the exterior basis $(a,b,\mu)$, and its meridian column is $(s,0,m)^T$.
Translation by $P$ extends to a holomorphic order-three automorphism $\tau$
of $E(1)_{2,3}$. The surface is simply connected and admits a
$\tau$-invariant K\"ahler form. No identification with Keum's marked
intermediate surface $X$ is asserted.
\end{lemma}
\begin{proof}
On a small regular disk, write the Jacobian analytically as
\[
J_\Delta=(\mathbb C\times\Delta_t)/\langle A(t),B(t)\rangle,
\]
where the holomorphic periods represent $a,b$ and $P(t)=B(t)/3$.
Set $t=w^m$, choose $s\in\{1,-1\}$, and take the lifted local torsion section
$Q(t)=-sA(t)/m$. The logarithmic neighborhood is the quotient of the base
change by
\[
G(z,w)=(z-sA(w^m)/m,\zeta_m w),\qquad \zeta_m=e^{2\pi i/m}.
\]
This is the holomorphic logarithmic construction of
\cite[Section 3]{BogomolovTschinkel}. Every nonidentity power acts
freely, even at $w=0$, since $Q$ has exact order $m$. The coordinate
\[
x=z+\frac{sA(t)}{2\pi i}\log w
\]
is independent of the logarithm branch modulo the periods and invariant
under $G$. It identifies the punctured quotient holomorphically with the
punctured Jacobian neighborhood. Gluing both quotients to the exterior
gives a compact smooth complex surface.

To compute boundary homology, freeze the period marking by an isotopy
over the disk and represent the filling cycle $a'$ by
\[
z=z_0+A(t)\theta/m,\qquad
w=\rho e^{-2\pi is\theta/m},\quad 0\le\theta\le1.
\]
The endpoints differ by $G^{-s}$. The exterior fiber coordinate has
zero winding and $t$ winds $-s$ times, giving $a'\mapsto-s\mu$.
Adding $B(t)$ at fixed $w$ gives $b'\mapsto b$. At fixed $z$, a
positive turn of $w$ gives exterior fiber winding $sa$ and base
winding $m\mu$. With both meridians oriented by their disk
coordinates, the boundary matrix is
\[
M_{m,s}=\begin{pmatrix}0&0&s\\0&1&0\\-s&0&m\end{pmatrix}.
\]
Use $(m,s)=(2,1)$ at the double fiber and $(m,s)=(3,-1)$
at the triple fiber.
With positive deck rotation the chosen torsion lifts are therefore
$Q_2=-a/2$ and $Q_3=a/3$. Although $-a/2=a/2$ as torsion points,
the chosen lift determines the meridian sign. Translation by $B(t)/3$
commutes with $G$ and with the exterior identification, so it extends
holomorphically across both neighborhoods.

The complement of these fibers in $J$ has fundamental group
$\mathbb Z$: the primitive vanishing cycles span the fiber lattice,
since the rational Jacobian with section is simply connected, and
kill the abelian fiber group. The zero section identifies the
remaining group with that of the annular base, generated by
$\mu_2=-\mu_3$. Van Kampen imposes $2\mu_2=0$ and $3\mu_3=0$;
surjectivity of boundary inclusion onto each filling group introduces
no generators. Thus $\pi_1(E(1)_{2,3})=1$. The even-first-Betti-number
criterion \cite{Buchdahl} supplies a K\"ahler form; averaging over the
finite holomorphic action makes it $\tau$-invariant.
The singular fibers give $e=9+3=12$, and the elliptic canonical-bundle
formula gives $K^2=0$. Thus $\chi(\mathcal O_{E(1)_{2,3}})=1$ by Noether's formula.
Since $q=0$, also $p_g=0$, so an integral class of type $(1,1)$ can
be chosen in the open K\"ahler cone. The Kodaira embedding theorem
then gives projectivity.
\end{proof}

For these logarithmic transforms, $s_2=1$ and $s_3=-1$. Let $F$ denote the homology class of a regular fiber and $K$ the canonical class of $E(1)_{2,3}$. Since $\chi(\mathcal O)=1$ and the multiple fibers
have multiplicities two and three, the canonical bundle formula gives
$\mathrm{PD}(F)=6K$ \cite{SchuettShioda}.

\begin{remark}\label[remark]{rem:torsor-gate}
The downstairs class has order six: localization has trivial
kernel for the rational Jacobian and the only nonzero local
invariants have orders two and three. The indicated ramification
kills those two local invariants. Pullback preserves the
six-torsion bound, so the upstairs class lies in $\Sha(J_g)[6]$.
The holomorphic class may survive \cite[Section 2.1]{DolgachevMartin}.
\end{remark}

\section{Transfer of the embedded six-sections}\label{sec:embedded-transfer}

Over the regular base the Jacobian is the flat group bundle
$(\Lambda\otimes\mathbb R)/\Lambda$, where $\Lambda$ is the period
lattice. For an integral period $v$ and a logarithmic transformation of multiplicity $m$, write
the deck action as $(z,w)\mapsto(z+v/m,e^{2\pi i/m}w)$, with $t=w^m$.
The exterior identification on a collar is
\[
 x=z-v\frac{\arg w}{2\pi}.
\]
This well-defined torus coordinate differs from
the holomorphic gluing of \cref{lem:holomorphic-log-markings} by a single-valued
radial translation absorbed in a collar. Replacing $v$
by $v+m\lambda$ leaves the cyclic quotient chart unchanged and changes
the exterior identification by the translation
$-\lambda\arg(t)/(2\pi)$ of winding $-\lambda$.

To move a logarithmic disk along a regular path, parallel transport the
complement and local model in these coordinates, keeping $w$
fixed in the disk and transporting the gluing period $v$.
Choose a base isotopy that is a translation near the center
and lift it by the flat connection outside the disk, away from the
semistable fibers and stationary logarithmic neighborhood. The lift
commutes with translation by $P$ and fixes the charts at the ordinary
singular fibers, even when the disk travels around a loop.
\begin{lemma}\label[lemma]{lem:component-rotation}
On $E(1)_{2,3}$ there is a smooth equivariant fibered self-diffeomorphism
which fixes the ordinary singular values and shifts the indices of the
$I_9$ components by a generator modulo three.
\end{lemma}
\begin{proof}
Let $B=D_b$ and $C=D_{(3,2)}$ in the notation of
\cref{prop:actual-linear-monodromy}. Move the multiplicity-three logarithmic transformation around a loop with
monodromy
\[
 M=CB^2=\begin{pmatrix}-23&9\\-18&7\end{pmatrix},
 \qquad M a=a+3\lambda,\qquad \lambda=-8a-6b .
\]
The loop avoids the other multiple fiber and the ordinary singular
values. Since $M\equiv I\pmod{3}$, the endpoint has the same cyclic quotient chart as $E(1)_{2,3}$. The two exterior gluings differ by an
identity-component translation cocycle of winding $\pm\lambda$
on the boundary collar of the multiplicity-three neighborhood.

For the downstairs Jacobian, \cref{prop:smooth-torsor-split} gives
$H^1(J^{0,\infty})=\Lambda_{\rm mon}\cong\Z/3$.
Only $I_9$ has a nontrivial fiber component group; its
connecting map to $H^1(J^{0,\infty})$ is reduction modulo three in the
positive Tate marking. A comparison in the full N\'eron sheaf therefore
kills the collar cocycle and translates the $I_9$ components by an index
congruent to $\pm[\lambda]$ modulo three. Here $[b]=0$ and $[a]$ is a generator, so
$[\lambda]=[a]$. The comparison translations extend across the multiple fiber
and the semistable fibers using the cyclic and Tate charts,
respectively. In the semistable chart a translation by $t^j u(t)$
shifts the component index by $j$ and acts by
$(x,y)\mapsto (u(t)x,u(t)^{-1}y)$ in the corresponding node
charts $xy=t$.
Compose this comparison over the identity on the base with the
disk transport.
\end{proof}

\subsection{The second algebraic configuration}
We use the two Dolgachev resolutions in Borisov's construction
\cite[Sections~1, 4 and 5]{BorisovKeum}. The five intersections
of the distinguished six-section with the $A$-orbit have
multiplicities $(1,1,3)$ in the Keum case and, for $\mathrm{C20}$,
$(2,2,1)$ up to order. The remaining intersection in each case is with
$B$, the middle sphere of the distinguished resolution chain.

\begin{proposition}\label[proposition]{prop:c20-seed}
The projection of the distinguished six-section of the $\mathrm{C20}$
resolution has profiles $2^3$ and $3^2$ over the double and
triple fibers and three distinct simple residual branches over
regular values. It is unramified over the four ordinary
singular values.
\end{proposition}
\begin{proof}
In the coordinates of \cite[Section~4 and Appendix (7.2)]{BorisovKeum},
put $r=i\sqrt7$ and $x=u_1^2/u_0^3$. The distinguished section
has $w_1=0$. Its parametrization with $t=w_4/w_3$ in
output~22 of \cite{BorisovData} gives the base map $x=C(t)^2/Q(t)^3$, where
\[
\begin{aligned}
Q(t)&=(5+9r)/2-(8+8r)t+(13+7r)t^2/2,\\
C(t)&=(-47+29r)/2+(42-42r)t+(-7+43r)t^2+(-21-31r)t^3/2.
\end{aligned}
\]
Here $C,Q$ are squarefree and coprime. The cubic $2C'Q-3CQ'$
is coprime to $CQ$, has nonzero discriminant, and its degree
shows that $t=\infty$ is unramified. The monic resultant
of $2C'Q-3CQ'$ and $xQ^3-C^2$ with respect to $t$ is
\[
 B(x)=x^3+\frac{-247+41r}{54}x^2
         +\frac{10031-2597r}{1458}x+\frac{-4949+1519r}{1458}.
\]
It has discriminant $(2107392+100352r)/387420489$, and
$B(1)=(-129+29r)/1458$. Thus the residual values are distinct
and avoid the $I_9$ value $1$. By \cref{sec:c20-checks},
the fibers over the roots of $B$ are smooth.
\end{proof}

For $\mathrm{C20}$, in the fiber $x=1$, the factors of $C^2-Q^3$ have
degrees $1,1,2,2$. In the coordinates of \cref{sec:c20-checks},
the linear factors give one point on each line component in Borisov's
model; the two quadratics give two points on each of the two conics.
Unramifiedness excludes the nodes of the resolved fiber. The six-section
avoids the contracted components and meets $B$ once, leaving the stated
five intersections on the $A$-orbit.

\subsection{Transport to the prescribed fibration}
\begin{proof}[Proof of \cref{thm:embedded-pattern-two}]
For each resolution, the classification of extremal rational elliptic
surfaces identifies the Jacobian with $J$ up to a base identification
\cite{MirandaPersson}. The residual order-three action fixes the base,
since it preserves the three distinct values of the double, triple, and
$I_9$ fibers. On a general fiber it is translation by $P$ or $-P$,
since the $j$-function is nonconstant. The rational Jacobian has trivial Tate--Shafarevich
group, so the fibration is determined as a torsor by its two local
invariants \cite[Section~2.1]{DolgachevMartin}. Use the cyclic quotient charts with these local torsion points.
In the multiplicity-three chart the torsion point lies outside
$\langle P\rangle$: otherwise translation by $P$ would fix the reduced
triple fiber pointwise, forcing the six-section to meet its translate
there, contrary to disjointness.

Move the two multiple-fiber values to $h(0)$ and $h(\infty)$ along paths in the
regular base. The reductions of $B$ and $C$ modulo two are opposite
elementary transvections, so their group is transitive on nonzero
two-torsion. Modulo three the monodromy fixes $P$ and acts transitively
on each of $\{a/3+kP\}$ and $\{-a/3+kP\}$. Inserting regular loops in the paths and, if necessary, inverting the
Jacobian identification matches the local torsion points with those of
$E(1)_{2,3}$. Inversion preserves the order-three subgroup. Order each
transported triple by the target generator $\tau$.
First move the residual branch values off the target logarithmic
neighborhoods by a base isotopy lifted over the regular part of the
original fibration. Then move the logarithmic neighborhoods successively,
with support away from the other multiple fiber and residual branch values. At the endpoint, on a collar where the lift differs by $m\lambda$,
the comparison cocycle has winding $-\lambda$ in the exterior
coordinates above. For the downstairs full smooth N\'eron sheaf,
$H^1(J^\infty)=0$ by \cref{prop:smooth-torsor-split}, so the cocycle is a
coboundary. The comparison translations commute with $P$, pull back on
the filling disk to translations by sections of $t=w^m$, and extend
on semistable disks in the Tate charts of \cref{lem:component-rotation}.
The resulting fibered diffeomorphism to $E(1)_{2,3}$ carries the disjoint
triple. All maps preserve the orientations of the base and the regular
and reduced multiple fibers.

In both configurations the $I_9$ cycle has the labels
$A,B,C,A_1,B_1,C_1,A_2,B_2,C_2$ in Borisov's notation.
Apply \cref{lem:component-rotation} and a power of $\tau$ to
place the component $B$ at $\Theta_1$. If the other five
intersections lie in residue $1+d$, their total component
sum modulo three is $6+5d$. Both source maps are unramified
at the ordinary singular values, by
\cref{prop:actual-residual-polynomial,prop:c20-seed}.
In the marking of $E(1)_{2,3}$ the sum of the component indices is
$2$ modulo three by \cref{prop:relative-immersed}, so $d=1$.
The adjacent component $C$ is therefore $\Theta_0$.
The incidences on $(\Theta_2,\Theta_5,\Theta_8)$ are
$(2,1,2)$ for $\mathrm{C20}$ and $(1,3,1)$ for Keum: algebraic
disjointness of the translates forces the two values in
\cref{sec:component-charges}, and their multiplicities distinguish the triples.

Choose the disk motions conformal near the critical values, giving the
transported cover its induced complex structure on the source sphere.
With the multiple values at $0,\infty$, the covers have the form $C^2/Q^3$.
Simple, disjoint zeros of the cubic and quadratic, and three simple,
distinct residual values away from the ordinary singular values define
a nonempty Zariski-open set. It is path connected, since a line through
two of its points meets the complement in finitely many points.

Join the transported cover to $g$ by a smooth path in this set. Extend
the motion of its labeled residual branch values to a base isotopy
conformal near those values and fixed near the six special fiber values.
After pullback, the monodromy on the punctured base is constant, and
the cover trivialization extends over the omitted disks by
$w\mapsto w^m$, $m=1,2,3$. Conformal coordinates make the source
reparametrization smooth and orientation preserving. Lifting the base isotopy
by a $\tau$-invariant connection on the regular part of $E(1)_{2,3}$
transports the triple with its incidences and prescribed projection $g$.
Orient the source spheres by their original complex orientations.
At residual branch points the tangent plane is the positively oriented
fiber plane; at logarithmic values the spheres meet the reduced multiple
fibers positively and transversely. Choose an area form on the punctured
base with expression near a logarithmic value of multiplicity $m$
\[
 \eta=\frac{1}{m^2}|t|^{2/m-2}\frac{i}{2}\,dt\wedge d\bar t .
\]
In the cyclic chart $t=w^m$ the pullback is
$\frac{i}{2}\,dw\wedge d\bar w$.
It is deck invariant and extends to a smooth, closed, semipositive
$(1,1)$-form $\beta$ on $E(1)_{2,3}$, positive on each sphere at its
logarithmic intersections by transversality. With $\eta$ smooth and
positive elsewhere, $\beta$ is positive on each sphere away from the
residual branch points. Near those points the invariant K\"ahler form
is positive on the sphere tangent plane. Compactness gives a single
$L>0$ for which $\omega+L\beta$ makes all six spheres symplectic and
is positive on the fiber components in the chains.
The six-sections retain square $-3$ under the oriented diffeomorphisms. The
sections meet the ordinary fiber components positively and transversely.
For $j=0,1,2$, the chains formed by $\tau^j S$, $\Theta_{1+3j}$,
and $\Theta_{3j}$ are disjoint, with weights $(-3,-2,-2)$.
\end{proof}

\subsection{Assignments of the six source points}

\begin{corollary}\label[corollary]{cor:fixed-assignments}
Fix an admissible $g$ and distinguish the six points of
$g^{-1}(\pi(\Theta_0))$ by their locations on the source.
For either incidence multiset in \cref{thm:embedded-pattern-two},
every assignment of these points to the components specified by
the multiset occurs. The distinguished six-section has at
least $180$ classes for pattern I and $120$ for pattern II
under isotopy through embeddings with projection $g$.
\end{corollary}
\begin{proof}
By the local cycle types and the block argument of
\cref{prop:explicit-base-cover}, every admissible $g$ has monodromy $S_6$. In normalized coordinates write
$f=h^{-1}\circ g=C^2/Q^3$ and let $\xi$ be the normalized
$I_9$ value. Along the family $C\mapsto aC$,
$a\in\mathbb C^*$, the six points over $\xi$ are the solutions of
$f(t)=\xi/a^2$. Delete the finitely many $a$ for which a
residual branch value hits an ordinary singular value. On
the parameter $\xi/a^2$ this deletes a finite set containing
the simple residual values. The resulting double cover of
punctured planes induces a normal subgroup of index two on
fundamental groups. The original punctured plane still has monodromy $S_6$.
A small loop about a residual value has zero winding about the origin,
so the image of this normal subgroup contains a transposition and
is all of $S_6$.

Along a loop returning to $g$, the transport of
\cref{thm:embedded-pattern-two} fixes the target near $I_9$, preserving
the components while permuting the source points by $S_6$, giving
$6!/(2!2!)=180$ and $6!/3!=120$ assignments. An isotopy over $g$ cannot
move a point to another component: the point is unramified and the
projection has zero derivative at a node. Nor can a source automorphism
over $g$ change a label, since the centralizer of $S_6$ in $S_6$ is trivial.
\end{proof}

\section{The plumbing complements and their cyclic covers}\label{sec:cyclic-cover}

For each pattern $\nu$, choose disjoint closed plumbing
neighborhoods $N_{\nu,j}=\tau^jN_{\nu,0}$ of the three chains of
\cref{thm:embedded-pattern-two}, and put
$W_\nu=E(1)_{2,3}\setminus\bigcup_j\operatorname{int}N_{\nu,j}$.
The link of $\frac17(1,3)$ is $L(7,3)$; its link orientation agrees
with that of $\partial N_{\nu,j}$ and is opposite to that in $\partial W_\nu$.

\begin{proposition}\label[proposition]{prop:marked-cover-character}
For either pattern, $H_1(W_\nu;\Z)\cong\Z/7$ and every boundary
inclusion induces an isomorphism on first homology. Let $m_j$
be the positively oriented meridian of $\Theta_{3j}$ and
normalize by $m_0\mapsto1$. In pattern I the meridian images
are $(1,4,2)$ and $\tau_*$ acts by multiplication by four.
In pattern II the images are $(1,2,4)$ and $\tau_*$ acts by
multiplication by two.
\end{proposition}
\begin{proof}
The plumbing lattice $R=H_2(\coprod_j N_{\nu,j};\Z)$ embeds in
$H=H_2(E(1)_{2,3};\Z)$ since its intersection form is nonsingular.
Excision, duality and the exact sequence of the pair
$(E(1)_{2,3},W_\nu)$ give
$H_1(W_\nu;\Z)=\operatorname{coker}(H\to R^*)$.
For the primitive saturation $\bar R=(R\otimes\Q)\cap H$,
unimodularity gives a surjection $H\to\bar R^*$. The determinant
of $R$ has absolute value $7^3$, so $[\bar R:R]$ is one or seven.
If it were one, the discriminant group $(\Z/7)^3$ would be
isomorphic to the cyclic discriminant group of its rank-one orthogonal complement. Thus $[\bar R:R]=7$, and
$R^*/\bar R^*$ is cyclic of order seven.

The meridians of $\Theta_{3j},\Theta_{1+3j},\tau^jS_\nu$
are $m_j,2m_j,3m_j$, with $7m_j=0$. If $(\alpha,\beta,\gamma)$
are the incidences on $(\Theta_2,\Theta_5,\Theta_8)$, the unused
component $\Theta_2$ gives the relation
\[
 (2+3\alpha)m_0+(1+3\gamma)m_1+3\beta m_2=0.
\]
It meets $\Theta_1$ and $\Theta_3$ once and meets the three
six-sections with multiplicities $\alpha,\gamma,\beta$ in this order.
The relation rows modulo seven are $(1,0,3)$ for pattern I and
$(5,4,2)$ for pattern II. Their cyclic shifts form matrices of rank two
over $\mathbb F_7$, with normalized null vectors $(1,4,2)$ and
$(1,2,4)$, respectively. Each $m_j$ generates the homology of its lens
space and has nonzero image. The action of $\tau$ follows
from $\tau m_j=m_{j+1}$. These marked characters are the
meridian versions of the covering coefficients in
\cite[Section~3]{KeumPreprint}.
\end{proof}

Fix a $\mathrm{Spin}^c$ structure on $E(1)_{2,3}$ and use its restriction
as the origin on each $\partial W_\nu$. Write a boundary twist as
$\sum_j x_j\,\mathrm{PD}_{\partial W_\nu}(m_j)$, with $x_j\in\Z/7$.
The resulting boundary structure extends over $W_\nu$ precisely when
\[
\begin{aligned}
 x_0+4x_1+2x_2&=0 &&\text{in pattern I},\\
 x_0+2x_1+4x_2&=0 &&\text{in pattern II}.
\end{aligned}
\]
Since the reference structure extends, the obstruction lies in the
connecting map $H^2(\partial W_\nu;\Z)\to H^3(W_\nu,\partial W_\nu;\Z)$.
Poincar\'e--Lefschetz duality identifies its kernel with that of
$H_1(\partial W_\nu;\Z)\to H_1(W_\nu;\Z)$, computed above.
For example, the twist $(3,1,0)$ extends in pattern I since $3+4=0$
in $\Z/7$, whereas $3+2\ne0$ in pattern II. Reindexing the chains by $j\mapsto-j$ interchanges $x_1$ and $x_2$
and the two equations.

\begin{corollary}\label[corollary]{cor:keum-cover}
The abelianization of $\pi_1(W_\nu)$ defines its characteristic
degree-seven cover $\widehat W_\nu$. Each of its boundary
components is $S^3$. Capping them gives $Z_{\mathrm I}$
diffeomorphic to the $\mathrm{C20}$ fake projective plane and
$Z_{\mathrm{II}}$ diffeomorphic to Keum's fake projective plane.
The groups $\pi_1(\widehat W_\nu)$ and $\pi_1(Z_\nu)$ are
isomorphic.
\end{corollary}
\begin{proof}
By \cref{prop:marked-cover-character}, the defining character is an
isomorphism on each lens space group. Each boundary therefore lifts
to an $S^3$, and capping preserves the fundamental group. The diffeomorphisms in
\cref{sec:embedded-transfer} identify the plumbing complements
with the complements of the resolved singular points of the
two order-seven quotients. The algebraic covering character is surjective. Since
$H_1(W_\nu;\Z)=\Z/7$, its kernel equals that of the marked character.
The transported algebraic boundary parametrizations identify the caps
with balls about the fixed points, recovering the two planes of
\cite{Keum,BorisovKeum}.
\end{proof}

The deck fixed points also exhibit the matching $j\mapsto-j$. Choose the deck generator $g$ given by $m_0$ and a primitive
seventh root of unity for which its tangent weights at the first point
are $(1,3)$. If $m_j$ maps to $g^{a_j}$, the weights of $g$ at the
$j$th point are $a_j^{-1}(1,3)$ modulo seven, using the same end of
each ordered resolution chain. By \cref{prop:marked-cover-character},
these pairs are $(1,3),(2,6),(4,5)$ in pattern I and
$(1,3),(4,5),(2,6)$ in pattern II. Thus the local terms in the
holomorphic Lefschetz formula agree under the matching. On either
capped cover the equivariant index of the canonical
$\mathrm{Spin}^c$ Dirac operator is the trivial representation:
$p_g=q=0$ and the deck group fixes the constant functions.

\subsection{Presentations and abelianization}
Let $\bar\Gamma$ be the ambient arithmetic lattice of
Cartwright--Steger for $(a=7,p=2,\{7\})$. The fundamental
group of Keum's plane is their subgroup
$(a=7,p=2,\{7\},D_3 2_7)$
\cite[Section~1]{BorisovKeum}; see also
\cite{CartwrightSteger,CartwrightData}. Their presentation
of $\bar\Gamma$ has generators $b,z$ and relators
\[
\begin{aligned}
 &b^3,\quad z^7,\quad (bz^{-2}bz^{-1})^3,\\
 &b^{-1}zbz^2bz^2b^{-1}z^{-1}bz^2b^{-1}z,\\
 &bz^2b^{-1}z^{-1}bz^{-1}bz^2b^{-1}z^{-1}bz^{-1}bz^{-3},\\
 &bz^2bzbz^{-2}b^{-1}zbz^{-1}bz^{-2}b^{-1}z^2 .
\end{aligned}
\]
Let $C_n$ denote the cyclic group of order $n$. The quotient is $C_7\rtimes C_3$, where $z$ maps to a
generator of $C_7$ and $b$ acts on it by squaring. The three
words $bzb^{-1}z^{-2}$, $bz^{-1}b^{-1}z^2$, and $zbz^3b^{-1}$
generate the kernel, of index $21$ \cite{CartwrightData}, namely
$\pi_1(Z_{\mathrm{II}})$ in $\bar\Gamma$.

The quotient of $\bar\Gamma$ by $\pi_1(Z_{\mathrm{II}})$, of order $21$,
is the full automorphism group of Keum's plane \cite{CartwrightData}.
The group $\pi_1(W_{\mathrm{II}})$ is the inverse image of its unique
subgroup $C_7$: removing the lifts of the three fixed points leaves the
universal ball simply connected, and the inverse image of $C_7$ acts
freely there with quotient retracting onto $W_{\mathrm{II}}$. Put $x_i=b^izb^{-i}$ for $i\in\Z/3$.
Reidemeister--Schreier rewriting with representatives $1,b,b^2$
gives generators $x_0,x_1,x_2$ and relators
listed below, together with their cyclic index shifts:
\[
\begin{aligned}
 &x_0^7,\\
 &x_1^{-2}x_2^{-1}x_0^{-2}x_1^{-1}x_2^{-2}x_0^{-1},\\
 &x_2x_0^2x_1^2x_0^{-1}x_1^2x_0,\\
 &x_1^2x_0^{-1}x_1^{-1}x_2^2x_1^{-1}x_2^{-1}x_0^{-3},\\
 &x_1^2x_2x_0^{-2}x_2x_0^{-1}x_1^{-2}x_0^2.
\end{aligned}
\]
The map to $C_7$ sends $x_i$ to $2^i$, using the image of $z$ as
generator. The meridians of \cref{prop:marked-cover-character} determine
the character without identifying them with the $x_i$ in the nonabelian group.

For $\mathrm{C20}$ the corresponding presentation, with the same
generator convention, is
\[
\begin{aligned}
 &b^3,\quad z^7,\quad (bz^3bz^{-1})^3,\quad (bz^3bz^{-2})^3,\\
 &bz^{-3}bz^{-3}bz^{-1}b^{-1}z^{-3}b^{-1}zbz^3bz^3,\\
 &bz^3bzb^{-1}z^{-3}b^{-1}z^3b^{-1}z^3b^{-1}z^3b^{-1}z^3 .
\end{aligned}
\]
As in the Keum case, $z$ maps to a generator of $C_7$ and
$b$ acts by squaring. Substitution kills the relators and the six generators of the index-$21$
subgroup for $\mathrm{C20}$ listed under $\mathrm{C20}$ in
\cite{CartwrightData}. This subgroup is therefore the kernel.
The inverse image of $C_7$ is $\pi_1(W_{\mathrm I})$ by the
punctured-ball argument above.

For either presentation, use the regular $21$-sheeted cover
of its presentation complex corresponding to the fake plane
subgroup. Index vertices by $(u,i)\in\Z/7\times\Z/3$,
corresponding to $z^u b^i$. The $b$ and $z$ edges from $(u,i)$
end at $(u,i+1)$ and $(u+2^i,i)$, respectively. Lift each relator from each of the $21$ vertices and use its signed
edge counts as a column, subtracting for a negative letter the edge
starting at the vertex it reaches. The $42\times126$ matrix of $\partial_2$
has Smith entries

\[
\begin{array}{c|rr}
 & \text{entries equal to }1 & \text{entries equal to }2\\ \hline
 \mathrm{C20} &16&6\\
 \text{Keum}&19&3 .
\end{array}
\]
Both matrices have rank $22$, and the connected edge graph
gives $\operatorname{rank}\partial_1=20$. Hence $H_1$ is the torsion subgroup of $\operatorname{coker}\partial_2$,
with the stated values, agreeing with \cite{CartwrightData} and unchanged
by capping. As $\pi_1(\widehat W_\nu)$ is the commutator subgroup of
$\pi_1(W_\nu)$, these abelianizations distinguish the abstract complement groups.

For monodromy $\operatorname{AGL}_1(\mathbb F_8)$, a group whose
fake-plane quotients were studied by Stover \cite{Stover}, we obtain:
\begin{proposition}\label[proposition]{prop:affine-eight}
Up to isomorphism over the exterior, there are nine connected
eight-sheeted covers of $W_{\mathrm I}$ and one of $W_{\mathrm{II}}$
with monodromy $\operatorname{AGL}_1(\mathbb F_8)$ in its natural
action on $\mathbb F_8$. In each cover, the inverse image of every
boundary lens space consists of a copy of $L(7,3)$ mapping by degree
one and a copy of $S^3$ mapping by degree seven.
\end{proposition}
\begin{proof}
Put $G=\pi_1(W_\nu)$, $K=[G,G]$ and $M=H_1(K;\mathbb F_2)$.
The quotient $G/K=C_7$ acts on $M$. Since seven is odd, transfer
for the sevenfold cover identifies the invariant subspace with
$H_1(W_\nu;\mathbb F_2)=0$. Over $\mathbb F_2$
the two nontrivial irreducible $C_7$-modules have dimension three.
Over $\mathbb F_8=\mathbb F_2[t]/(t^3+t+1)$ their characters form
the Frobenius orbits of $t$ and $t^3$.

Evaluate the lifted boundary columns at $z=\lambda$ by weighting each
edge from $(u,i)$ by $\lambda^u$ in row $b_i$ or $z_i$; for inverse
edges use the start of the corresponding positive edge.
At $\lambda\ne1$ the three $z_i$ map under $\partial_1$ to
$(\lambda^{2^i}-1)$ times their respective vertex generators.
Thus $\ker\partial_1$ has dimension three. Put $h=1+t+t^2$.
For $\partial_2$, rows $b_0,z_0,z_1$ and columns indexed by the six
relators on $b,z$, lifted from $(0,0)$, give the minors
\[
\begin{array}{c|c|c|c}
 &\lambda&\text{relators}&\text{minor}\\ \hline
 \mathrm{C20}&t^3&1,3,4&
 \left(\begin{smallmatrix}1&1+t&t\\0&h&h\\0&h&t\end{smallmatrix}\right)\\[2pt]
 \text{Keum}&t&1,4,5&
 \left(\begin{smallmatrix}1&h&t^2\\0&0&t^2\\0&1+t^2&t+t^2\end{smallmatrix}\right)
\end{array}
\]
Both determinants are nonzero, excluding the indicated characters and
their Frobenius conjugates from homology. The Smith calculation gives
$M$ dimension six and three, respectively. Thus $M$ consists in case I
of two copies of the irreducible module for the orbit of $t$, and in
case II of the irreducible module for the orbit of $t^3$.

Write $A=\mathbb F_8\rtimes\mathbb F_8^\times$. Every epimorphism
$G\to A$ maps $K$ onto the translation subgroup $[A,A]$, so its
kernel is the inverse image in $K$ of a $C_7$-invariant subspace
of $M$ with irreducible three-dimensional quotient. Conversely, such a subspace gives a quotient of $G$ of order $56$.
Schur--Zassenhaus splits the extension of its translation subgroup by
$C_7$; the faithful irreducible action identifies the quotient with $A$.
In case I the invariant kernels are the lines in $\mathbb F_8^2$,
of which there are nine; in case II only the zero subspace occurs.
The point stabilizers in $A$ are conjugate, of order seven and with
trivial core. Each kernel gives a unique cover up to isomorphism over $W_\nu$,
and distinct kernels give distinct covers.

By \cref{prop:marked-cover-character}, a boundary generator maps to
a generator of $G/K$. Its image in $A$ acts on $\mathbb F_8$ with one fixed point and one
seven-element orbit, giving the asserted boundary covers.
\end{proof}

\subsection{Matching the individual sphere classes}

\begin{proof}[Completion of the proof of \cref{thm:main-complements}]
Write $f=F/6$, so $\mathrm{PD}(f)=K$. The sums of the three six-section
classes have equal pairings with the components of $I_9$, since the
incidence patterns fix the sum on each residue orbit. Their difference
is a multiple of $f$. Both sums have square $-9$ and pair to three with
$f$, so comparison of their squares makes the multiple zero.

Write $F_3=F/3=2f$ for the class of the reduced triple fiber.
For $k=3,4,5$ set
\[
 r_k=F_3-\Theta_k-\Theta_{k+1}-\Theta_{k+2}.
\]
The $I_9$ matrix gives $r_k^2=-2$ and $r_k\cdot r_\ell=0$
for $k\ne\ell$. Each integral reflection
$s_k(x)=x+(x\cdot r_k)r_k$ fixes $F$. Their product $s$
fixes $\Theta_0,\Theta_1$ and interchanges
$\Theta_3$ with $\Theta_6$ and $\Theta_4$ with $\Theta_7$.
For example, on $\Theta_3$ the three pairings are
$(1,-1,0)$, so $s(\Theta_3)=\Theta_3+r_3-r_4=\Theta_6$.
The other leg images follow from the same matrix.

For a six-section class $A$ with component vector $(n_i)$,
\[
 A\cdot r_k=2-(n_k+n_{k+1}+n_{k+2}).
\]
The component pairings of $r_k$ are $+1$ at $k,k+2$,
$-1$ at $k-1,k+3$, and zero elsewhere. Applying this to
the three pattern II vectors gives, in order, the
pattern I vectors of $S_{\mathrm I}$, $\tau^2 S_{\mathrm I}$
and $\tau S_{\mathrm I}$. The incidence vector and fiber pairing determine the class up to a
rational multiple of $f$, fixed by the square since $A\cdot f=1$.
Hence $s[\tau^jS_{\mathrm{II}}]=[\tau^{-j}S_{\mathrm I}]$.

Fix a generic regular fiber $F_0$. The displayed combination of fiber
components and the reduced triple fiber lifts each $r_k$ to
$H_2(E(1)_{2,3}\setminus F_0;\Z)$ with square $-2$. L\"onne's theorem
for the fiber complement \cite[Theorem~6 in the preprint]{Loenne}
represents it there by an embedded sphere. A smooth Dehn twist in its
tubular neighborhood induces $s_k$. Their product is a diffeomorphism
$d$ inducing $s$ and equal to the identity on a neighborhood $U$ of
$F_0$. Each twist has this support condition; the root spheres need
not be geometrically disjoint.
The three consecutive components in $r_k$ have one representative
from each $\tau$-orbit. A $\tau$-invariant symplectic form therefore
evaluates on their sum as $\omega(F)/3$, so $[\omega]\cdot r_k=0$.
Thus $s$ fixes $[\omega]$ for the common form of
\cref{thm:embedded-pattern-two}. Moving pattern II by $d$ preserves
its complement diffeomorphism type and makes it symplectic for
$(d^{-1})^*\omega$. The forms agree on $U$ and differ by an exact form
with a primitive vanishing on $U$. For each twist, the change in $\omega$
is compactly supported inside its disk bundle of Euler number $-2$
and integrates to zero over the core, whose area is zero. Since the
boundary is a rational homology sphere,
$H^2(N,\partial N;\mathbb R)\to H^2(N;\mathbb R)$ is an isomorphism
for this neighborhood $N$, giving a compactly supported primitive in
$N$. Pulling back and summing these primitives gives one for the
product, vanishing near $F_0$.
\end{proof}

\begin{remark}
If the three classes $r_k$ have Lagrangian sphere representatives
for the common form, their symplectic Dehn twists realize the same
three reflections. This would give the componentwise homologous
configurations for a single form. The calculation above proves
the vanishing of the three symplectic areas.
\end{remark}

\subsection{Seiberg--Witten basic classes and the plumbing complements}
\label{sec:sw-plumbing}

For a regular fiber $F$ we have $6K=\mathrm{PD}(F)$.
Since $b_2^+=1$ and $b_2^-=9$, we use the small-perturbation invariant.
For $H$ in the positive cone of a K\"ahler class, the sign of $k\cdot H$
selects the chamber at $k$ \cite[Lecture~5]{FintushelSternLectures}.

Write $t=e^K$. Before the logarithmic transforms, the negative-chamber
series on the fiber line is $\sum_{m\geq0}e^{(2m+1)\mathrm{PD}(F)}$.
The reduced double and triple fibers of $E(1)_{2,3}$ have classes $F/2$
and $F/3$. The logarithmic transform formula
\cite[Lectures~3 and~5]{FintushelSternLectures} gives the two chamber
series on the fiber line, up to a common sign:
\[
 P_-(t)=(t^3+t^{-3})(t^4+1+t^{-4})
              \sum_{m\geq0}t^{6(2m+1)},\qquad
 P_+(t)=-P_-(t^{-1}).
\]
The sole negative power in $P_-$ is $t^{6-3-4}=t^{-1}$, with coefficient
one. Since $K\cdot H>0$, the surviving terms are $t^{-1}$ from $P_-$ and
$-t$ from $P_+$. There are no other basic classes: $E(1)_{2,3}$ is
trefoil knot surgery on $E(1)$ \cite[Section~2]{AkbulutDolgachev}, and
the $n=1$ twist-knot calculation gives exactly two
\cite[Lecture~5, Figure~10]{FintushelSternLectures}. Hence
\[
 \operatorname{SW}^0_{E(1)_{2,3}}=\pm(t^{-1}-t),
\]
where the overall sign depends on the homology orientation.

To restrict these classes, fix a pattern $\nu$ and write a chain,
in order, as $S,B,C$, with six-section $S$. Since $F\cdot S=6$ and $B,C$ lie in a fiber,
\[
 (K\cdot S,K\cdot B,K\cdot C)=(1,0,0).
\]
Let $N$ be the plumbing neighborhood. In the ordered sphere basis of
$H_2(N;\Q)$, the intersection matrix and the vector dual to
$K|_N$ under the rational intersection form are
\[
 Q=\begin{pmatrix}-3&1&0\\1&-2&1\\0&1&-2\end{pmatrix},
 \qquad
 Q^{-1}\begin{pmatrix}1\\0\\0\end{pmatrix}
 =-\frac17\begin{pmatrix}3\\2\\1\end{pmatrix}.
\]
Thus $(K|_N)^2=-3/7$. Here and below the square on a piece $M$
is the pairing of the class with its relative lift in
$H^2(M,\partial M;\Q)$. The lift is unique since each boundary
component is a rational homology sphere.

For the three chains write $S_j=\tau^jS_\nu$, $B_j=\Theta_{1+3j}$
and $C_j=\Theta_{3j}$. The rational Mayer--Vietoris sequence along the three lens spaces splits the
intersection form orthogonally into those of $W_\nu$ and the plumbings.
Since $K^2=F^2/36=0$,
\[
 (K|_{W_{\mathrm I}})^2=(K|_{W_{\mathrm{II}}})^2
   =0-3(-3/7)=9/7 .
\]
Equivalently, the projection of $K$ orthogonal to the nine sphere
classes is
\[
 K+\tfrac17\,\mathrm{PD}\!\left(\sum_{j=0}^2(3S_j+2B_j+C_j)\right).
\]
Its restriction to $W_\nu$ is $K|_{W_\nu}$; the correction gives the
coefficients of $\Delta$ below. For $-K$ the evaluations reverse sign
and the squares agree. A relative Seiberg--Witten invariant of $W_\nu$
requires a separate gluing argument.
\subsection{Holomorphic configurations}

\begin{proposition}\label[proposition]{prop:complex-origins}
Suppose the three chains of either marked pattern are holomorphic
for the elliptic structure on $E(1)_{2,3}$. Their projective
contraction has a characteristic degree-seven cover of its
smooth locus, which completes to a fake projective plane.
For pattern I the plane is of type $\mathrm{C20}$ and for pattern II
it is of Keum's type, up to complex conjugation.
\end{proposition}
\begin{proof}
Write the chains as $S_j-B_j-C_j$ and set
\[
\Delta=\frac17\sum_j(3S_j+2B_j+C_j),\qquad D=K+\Delta .
\]
The chain matrix gives $D^2=9/7$ and $D\cdot S_j=D\cdot B_j
=D\cdot C_j=0$. On any other horizontal curve positivity
follows from $6K\equiv F_{\rm reg}$, where $F_{\rm reg}$ is a regular fiber divisor. Each uncontracted fiber
component meets $\Delta$, using the incidence vectors at $I_9$
and the positive degrees on the other fibers. Hence $D$ is nef and big, vanishing precisely on the chains.
The surface is projective, being K\"ahler with $p_g=0$, and
$\Delta$ has simple normal crossings and coefficients less than one.
The base-point-free theorem for klt pairs \cite{FujinoBPF} gives the
projective contraction associated to a suitable multiple of $D$. Its three singularities are
cyclic quotient points of type $\frac17(1,3)$ by the
Hirzebruch--Jung resolution criterion, and $D$ is the pullback
of the ample canonical divisor of the contraction.

The boundary isomorphisms of \cref{prop:marked-cover-character} ensure
that normalization in the cover of the smooth locus lifts each local
cyclic quotient to a smooth ball germ. The completed cover $Z$ has ample
canonical divisor with $K_Z^2=7D^2=9$. Each plumbing has
Euler characteristic four, so
$e(Z)=7(12-3\cdot4)+3=3$. Equality in the
Bogomolov--Miyaoka--Yau inequality makes $Z$ a ball quotient.
The characteristic cover admits a lift of $\tau$, with the nontrivial
order-three action on the deck group of \cref{prop:marked-cover-character}.
The cube of a lift is a deck element fixed by this action and hence is the identity.
Thus $Z$ admits $C_7\rtimes C_3$. The classification of compact
ball quotients of Euler number three and the automorphism group
of the Cartwright--Steger surface imply that $Z$ is a fake
projective plane \cite{CartwrightKoziarzYeung,YeungEuler}.
The order-$21$ planes whose order-seven quotient resolutions
have multiplicities $(2,3)$ are the two pairs in
\cite[Section~1]{BorisovKeum}. Their elliptic fibrations are the resolutions' Iitaka fibrations, and
the $A$-orbit incidences, $(2,2,1)$ and $(1,1,3)$ up to order,
distinguish the quotient resolutions with their chains.
\end{proof}

For a fixed holomorphic elliptic structure, an incidence vector admits
at most one holomorphic six-section of square $-3$: the vector determines
the class as in the proof of \cref{thm:main-complements}, and two distinct irreducible
curves in that class would intersect negatively. Nor can both marked
triples be holomorphic for one complex structure. The $I_9$ matrix
applied to their difference vectors gives
\[
 [S_{\mathrm I}]\cdot[\tau^jS_{\mathrm{II}}]
   =0,-1,-2\quad\text{for }j=0,1,2 .
\]
For each $j$, the square of the difference comes from the
component pairings, and both six-sections have square $-3$.
The negative values exclude simultaneous holomorphic realization.

\begin{proof}[Proof of \Cref{cor:coarse-quotients}]
By \cref{sec:embedded-transfer} and \cref{thm:main-complements}, identify
the resolutions with $E(1)_{2,3}$ so that corresponding exceptional
curves have equal integral classes, matching chain $j$ to chain $-j$.
Let $E$ be the disjoint union of three abstract chains of three spheres.
Parametrize both exceptional divisors by $E$ with this matching and
the complex orientations. Each chain is homotopy equivalent to a wedge
of three $2$-spheres, one for each component. Simple connectivity of
$E(1)_{2,3}$ makes the Hurewicz map
$\pi_2(E(1)_{2,3})\to H_2(E(1)_{2,3};\Z)$ an isomorphism, so the
maps $E\to E(1)_{2,3}$ are homotopic on each chain.

Collapsing each chain to its singular point identifies each quotient
space with the pushout of $E(1)_{2,3}\leftarrow E\to\pi_0(E)$, where
$\pi_0(E)$ consists of three points. Triangulate the resolutions with
the exceptional divisors as subcomplexes; their inclusions are
cofibrations, so these are homotopy pushouts. The homotopic inclusions
yield $Y_{\mathrm K}\simeq Y_{\mathrm C}$.

For either fake plane $P$ with quotient $Y$, deleting the three fixed
points gives a connected unbranched sevenfold cover of $Y^{\rm reg}$.
Removing finitely many points from a smooth four-manifold preserves
its fundamental group, so $\pi_1(P)$ has index seven in $\pi_1(Y^{\rm reg})$. The two fake-plane lattices belong to different
arithmetic commensurability classes: the adjoint trace field
is $\Q$ for Keum's plane and $\Q(\sqrt7)$ for $\mathrm{C20}$
\cite{PrasadYeung,CartwrightSteger,Stover}. The degrees of these fields
also distinguish the classes after complex conjugation. By Mostow
rigidity \cite{Mostow}, an isomorphism between finite-index subgroups
of the two lattices would be induced by a holomorphic or antiholomorphic
isometry of the complex ball. Thus the lattices and the two smooth-locus groups are not abstractly
commensurable, proving the assertion about finite covers. Each singular
point has link $L(7,3)$ and is distinguished from manifold points by
local integral homology. A homeomorphism of the quotient spaces would
therefore restrict to one of their smooth loci.
\end{proof}

\section{Smooth sections and immersed multisections}
\subsection{Smooth sections of the normalized base change}
Let $\mathcal J^\infty$ be the sheaf of $C^\infty$ sections of the full
N\'eron model of $J_g$, including its components over semistable fibers,
and let $\mathcal J^{0,\infty}$ be its identity-component subsheaf.
A locally trivial smooth torsor is represented by a \v{C}ech cocycle of
translations for $\mathcal J^\infty$. Its local models are the smooth
N\'eron loci of the resolved genus-one model, where all resulting sections
lie. Forgetting holomorphicity gives such cocycles for the holomorphic
locally trivial torsors considered here.
\begin{proposition}\label[proposition]{prop:smooth-torsor-split}
For the nodal-branch model $g=h\circ f$ of \cref{prop:explicit-base-cover}
and for every admissible $g$, every locally trivial genus-one torsor
under the pulled-back Jacobian is trivial in the smooth category. In particular, the normalized relatively minimal pullback $S_g$ of the logarithmic torsor in \cref{rem:torsor-gate} admits a smooth section.
\end{proposition}
\begin{proof}
Let $U$ be the complement of the singular values, $j:U\hookrightarrow\mathbb P^1$, and $\Lambda$ the integral homology local system of the smooth fibers. The smooth exponential sequence is
\[
0\longrightarrow j_*\Lambda\longrightarrow\mathcal V^\infty
\longrightarrow\mathcal J^{0,\infty}\longrightarrow0,
\]
where $\mathcal V^\infty$ is the fine sheaf of smooth sections of the Lie
line bundle. For local exactness at a semistable fiber, take $q=t^n$ and
an identity-component coordinate $z=u(t)$ with $u(0)\ne0$.
A local smooth logarithm of $u$ gives a Lie lift. Over the punctured disk,
the periods are an angular period and $(2\pi i)^{-1}\log q$.
An integral combination involving the latter cannot extend smoothly
to $t=0$, so the kernel is the invariant stalk of
$j_*\Lambda$. The other component charts are $z=t^j u(t)$, $0\le j<n$.
Hence $H^1(\mathcal J^{0,\infty})=H^2(j_*\Lambda)$. Since the quotient of $j_*\Lambda$ by $j_!\Lambda$ is a skyscraper sheaf, compact-support duality on $U$ identifies this group with the monodromy coinvariants of $\Lambda$. The component skyscraper sheaf $\Phi$ of the full N\'eron model gives
\[
H^1(\mathcal J^\infty)=\operatorname{coker}
\{H^0(\Phi)\longrightarrow\Lambda_{\rm mon}\}.
\]
For a semistable fiber $I_n$ with primitive transported vanishing cycle $v$, monodromy contributes the relation $nv=0$. Its component generator contributes $v$ to the connecting map: in a local Tate model $q=t^n$, component one is represented by $z=t$.
On a cut punctured disk its logarithmic lift changes by the angular period
$v$ after a positive circuit, whereas the logarithmic lattice period
changes by $nv$. Consequently
\[
H^1(\mathcal J^\infty)=\Lambda/
\langle\text{all transported primitive vanishing cycles}\rangle.
\]

The branch permutations at the two multiple-fiber values act
transitively on the six sheets: every orbit has size divisible by
two and three. Their Jacobian monodromies are trivial. Thus we can
choose a lift of each vanishing path ending at an unramified preimage
without changing its fiber transport. The primitive vanishing cycles
of $J$ span $\Lambda$, by van Kampen and simple connectivity of $J$.
The same cycles occur after base change, giving $H^1(\mathcal J^\infty)=0$.

For $S_g$, the base change $t=u^m$ removes multiplicity $m$ and the
normalized quotient chart has section $z=0$. At a semistable fiber
a smooth point of any component gives a local section. Using these
sections as origins identifies the smooth locus locally with the
N\'eron model, so $S_g$ is locally trivial.
\end{proof}

\subsection{Prescribed local data and symplectic immersion}
The fiber monodromy coinvariants form $C_3$, whose dual under the
fiber intersection pairing is the invariant torsion subgroup
$\operatorname{MW}(J)_{\mathrm{tors}}$: invariant points of $J[n]$ extend
as N\'eron sections, and torsion sections are invariant. The sheet argument
above gives the same monodromy image after base change. In the Tate
labeling the component generator at $I_9$ maps to $[a]$; its pairing
with $P=b/3$ is $1/3$ modulo integers, so $[a]$ generates the coinvariants.

\begin{proposition}\label[proposition]{prop:relative-immersed}
Use $E(1)_{2,3}$ of \cref{lem:holomorphic-log-markings}, with the chosen zero section on the complement, slopes $s_2=1$, $s_3=-1$, and translation $P=b/3$. Any multiset of six component indices whose sum is $2$ modulo three can be attained by a smooth section of $S_g$, together with standard positively oriented meridian disks at the multiple fibers, positive simple branch germs at smooth points of the nodal fibers for $g$, or at regular fibers for an admissible cover, and transverse germs at $I_9$. Its projection to $E(1)_{2,3}$ is an immersed sphere of fiber degree six. For a compatible $\tau$-invariant symplectic fibration form, adding sufficiently large base area makes this sphere and its translates symplectic immersions. The normal Euler numbers of the immersions are $-3$.
\end{proposition}
\begin{proof}
Choose additive local origins $e_i$ and write coordinates as $x_i=p-e_i$.
On overlaps put $c_{ij}=e_j-e_i$, so a global section must satisfy
$x_i-x_j=c_{ij}$. Define the required component class, with this sign
convention, by
\[
\beta=-[c]\in H^1(\mathcal J^{0,\infty}).
\]
For prescribed component values $k\in H^0(\Phi)$, the N\'eron connecting
homomorphism is represented by the coboundary $x_j-x_i$ of local lifts.
Thus $\delta(k)=\beta$ is necessary and sufficient: equality of the
\v{C}ech classes permits adjustment by identity-component sections to
satisfy the overlap equation. The obstruction group is the $C_3$ computed above.

To compute $[c]$, use the pulled-back Jacobian origin $O$ outside the five
logarithmic source disks; it extends in component zero at every singular
source fiber. On each logarithmic disk use $z=0$ in the normalized
cyclic-cover model. Choose a source coordinate $u$ with $t=u^m$, absorbing
the nonzero unit into $u$. Then \cref{lem:holomorphic-log-markings}, with $w=u$, gives
\[
c_{\mathrm{out},i}=
\frac{s_m A(u^m)}{2\pi i}\log u.
\]
This is single-valued modulo the period lattice; its Lie lift on a cut
annulus changes by $s_m A$ after a positive circuit, contributing $s_m a$
per source disk. Normalize the coinvariants so that the component-one
lift $z=t$ at an $I_9$ fiber maps to $a$.
The three disks above the double logarithmic value and the two above the
triple value then give
\[
[c]=3s_2+2s_3=1\pmod3,\qquad
\beta=-(3s_2+2s_3)=2\pmod3.
\]
At the six $I_9$ source fibers, $\delta$ is the sum of the prescribed
component labels. The nodal primitive cycles have zero image in these
coinvariants, so the $I_2$ component generators contribute zero; the
prescribed nodal branch germs lie in their zero components. Thus the peripheral relation is $\sum_i k_i+3s_2+2s_3\equiv0\pmod3$,
or equivalently $\sum_i k_i\equiv2\pmod3$ for the six $I_9$ labels.

After the components agree, the difference from each prescribed germ
lies in the identity component. Lift it to the Lie line bundle, multiply
by a cutoff, and exponentiate in disjoint source neighborhoods. At a
simple branch over a nodal value, use
\[
xy=t,\qquad x=c+w,\qquad y=\frac{w^2}{c+w},\quad c\ne0,
\]
so $t=w^2$ and the vertical derivative is nonzero at a smooth point of
the nodal fiber. At a regular residual value the holomorphic graph
$(t,z)=(w^2,c+w)$ has the same property. At the multiple fibers use
standard holomorphic meridian disks. Elsewhere $dg\ne0$, so the
projected section is immersed.
Take the $\tau$-invariant K\"ahler form $\omega$ supplied by
\cref{lem:holomorphic-log-markings}. For a positive base area form $\eta$, use $\omega_L=\omega+L\pi_{E(1)_{2,3}}^*\eta$. The chosen branch germs give positive area at the ramification points; outside their neighborhoods, $g^*\eta$ is positive and dominates any negative contribution for sufficiently large $L$. The same $L$ works for all three maps. Since $\omega_L$ is
K\"ahler, with $A$ the descended class we have
$K\cdot A=1$ and $e(\nu)=-K\cdot A-2=-3$.
\end{proof}

After a generic perturbation, $A^2=-3+2\delta$, where $\delta$ is the signed count of double points. The component intersection numbers and the fiber degree fix $A$ only up to adding $kf$, where $f=F/6$; such an addition changes $A^2$ by $2k$. The unique integral class in this coset with square $-3$ is
\[
A_*=A-\frac{A^2+3}{2}f.
\]
Its integrality follows because $f$ is characteristic and $A\cdot f=1$. For $D=\tau A-A$, one has $D\cdot f=0$. The nine $I_9$ components span $f^\perp$ over $\Q$, and their intersection numbers determine $D$ modulo the line spanned by the fiber class, which cannot change $D^2$. The intersection-form calculation in \cref{sec:component-charges} gives
$D^2=-6$ for the two plumbing patterns. Normalization leaves $D$
unchanged, so for these patterns $A_*\cdot\tau A_*=A_*\cdot\tau^2A_*=0$. Here $A_*$ is a homology class. Geometric disjointness requires
control of intersection signs: the symplectic graphs $w=0$ and
$w=\varepsilon\overline z$, $0<\varepsilon<1$, in standard
$\mathbb C^2$ meet negatively.

\subsection{The section lattice and the pushforward class}
For an admissible cover, let $p:S\to E(1)_{2,3}$ be the resolved
pullback, $F_S$ its fiber, and $S_0$ a smooth section with the prescribed
germs. Set $A_0=p_*[S_0]$ and $k_0=(A_0^2+3)/2$.
The canonical-bundle formula gives $K_S=4F_S$, so the vertical tangent
bundle has Euler number $-6$ on every smooth section. Delete the component
met by $S_0$ in each of the six $I_9$ fibers, write $R=6A_8$, and put
\[
T=\langle S_0,F_S,R\rangle^\perp.
\]
The section--fiber plane is unimodular. A second section with the same
component data therefore has integral class
\[
[S_x]=[S_0]+x-\frac{x^2}{2}F_S,\qquad x\in T.
\]
The converse with fixed germs is proved below.
For $x\in T$, all pairings of $p_*x$ with the downstairs $I_9$ components
vanish. These nine components span $f^\perp$ over $\Q$, where $f=F/6$;
hence $p_*x=\ell(x)f$. Here $f$ is integral since $F=2F_2=3F_3$
for the reduced multiple fibers, and primitive since $A_0\cdot f=1$.
Thus $\ell(x)\in\Z$. Since $p_*F_S=6f$,
\[
k(S_x)=k_0+\ell(x)-3x^2.
\]
If $u$ is the rational $T$ projection of $p^*A_0$, the projection formula
gives $\ell(x)=u\cdot x$. Thus realizing square $-3$ requires an integral
solution of $k_0+u\cdot x-3x^2=0$.

\subsection{Relative realization and normalization}\label{sec:nearby-normalization}
Farb and Looijenga develop the smooth translation and Leray
description for genus-one fibrations with integral fibers, including
a relative version \cite[Propositions 3.3, 3.5 and 3.6 and Section 3.4]{FarbLooijenga}.
For reducible semistable fibers we use classes orthogonal to their
components, and vary sections while fixing them near prescribed fibers.

\begin{proposition}\label[proposition]{prop:relative-integral-realization}
Let $\pi:S\to\mathbb P^1$ be a simply connected relatively minimal semistable elliptic surface
with a smooth section $S_0$ meeting the smooth locus of every fiber.
Write $d=\chi(\mathcal O_S)$. Let $F$ be the fiber
class, let $R$ be generated by the components not met by $S_0$, and put
\[
T=\langle S_0,F,R\rangle^\perp.
\]
For every $x\in T$ there
is a smooth section $S_x$, agreeing with $S_0$ on smaller neighborhoods of
any prescribed finite collection of section germs, such that
\[
[S_x]=[S_0]+x-\frac{x^2}{2}F.
\]
\end{proposition}
\begin{proof}
Put $\mathcal L=j_*\Lambda$, where $\Lambda$ is the integral cohomology
local system of the smooth fibers, identified with homology by fiberwise
Poincar\'e duality. At an $I_n$ fiber, specialization collapses the
parallel primitive vanishing circles. On $H_1$ this is the primitive
quotient by the vanishing cycle; in cohomology it identifies the rank-one
stalk with the primitive invariant sublattice. Hence $R^1\pi_*\mathbb Z=\mathcal L$ integrally.

The base has cohomological dimension two, so no differential meets
$E_2^{1,1}$ in the integral Leray spectral sequence. Its filtration gives
\[
H^1(\mathbb P^1,\mathcal L)
\cong K/\mathbb ZF,\qquad
K=\{z:z\cdot F=0,\ z\cdot C=0\text{ for every fiber component }C\}.
\]
Indeed, restriction to the section splits pullback from the base, whose
class survives with primitive image $\mathbb ZF$. The first filtration
subgroup is the kernel $K$ of restriction to all fiber components, with
quotient by $\mathbb ZF$ equal to $H^1(\mathbb P^1,\mathcal L)$. The Gram matrix of
$\langle S_0,F\rangle$ is
$\left(\begin{smallmatrix}-d&1\\1&0\end{smallmatrix}\right)$,
since the relative canonical class is $dF$. This plane splits integrally,
giving $K=\mathbb ZF\oplus T$; each omitted component is $F$ minus
the sum of the others.

Let $\mathcal J^{0,\infty}$ denote the smooth identity-component section
sheaf of the Jacobian. The smooth exponential sequence is
\[
0\longrightarrow\mathcal L\longrightarrow\mathcal V^\infty
\xrightarrow{\exp}\mathcal J^{0,\infty}\longrightarrow0.
\]
The sheaf $\mathcal V^\infty$ is fine. At a semistable fiber its kernel
is the invariant rank-one lattice, since the second period does not extend
across the central $\mathbb C^*$ component. Every class of $H^1(\mathcal L)$
is therefore represented by a global translation section. To identify its
integral Leray class, triangulate the base with singular values at vertices.
Near each such vertex, a cutoff of a local logarithm makes the translation
the identity on a smaller disk without changing its connecting class.
Use the zero logarithm on these disks.

Over each remaining face choose a logarithm $v$ and join the graphs
fiberwise by $s\mapsto S_0+\exp(sv)$, $0\le s\le1$. Along a common edge,
traversing one sweep and returning along the other gives a closed fiber
path. Its lift to the universal cover has displacement equal to the
difference of the logarithms in $\Lambda$. Intersection with an integral
fiber cycle gives its pairing with that period, with coefficient one.
These boundaries of the local sweeps represent the $(1,1)$ edge class
of the Poincar\'e dual of the difference of the graphs. Under fiberwise
Poincar\'e duality, they are the logarithm-difference cocycle on the dual
edges. The sweeps agree near singular vertices, so, up to the common
orientation choice for the dual edges, the integral edge class equals
the translation's connecting class. This realizes every $x\in T$ modulo $\mathbb ZF$.

A small semistable neighborhood retracts onto its central fiber, inducing
an isomorphism on $H^2$. The local Leray filtration gives
$H^1(D,\mathcal L)=0$ on the base disk, so every identity translation
has a Lie logarithm there. Multiply it by a cutoff supported in a larger
disk and equal to one on the prescribed smaller disk, then subtract the
global exponential. This fixes all prescribed germs without changing the
absolute connecting class, and works equally at regular fibers.

Every resulting section has square $-d$, since its normal bundle
is the vertical tangent bundle. Writing its class as $S_0+x+bF$
now gives $2b+x^2=0$. The Wu formula also gives $x^2\equiv
(d-2)F\cdot x=0\pmod2$, since the canonical class is $(d-2)F$.
\end{proof}

An explicit admissible example is $g_\varepsilon=h\circ f_\varepsilon$,
where
\[
 f_\varepsilon(z)=\frac{((1+\varepsilon)z^3+z+1)^2}{(z^2+1)^3},
 \qquad \varepsilon=10^{-3}.
\]
Write $C=1001z^3+1000z+1000$ and $Q=z^2+1$. The derivative is
\[
f'_\varepsilon(z)=\frac{2C(z)(1003z^2-3000z+1000)}{10^6Q(z)^4}.
\]
The separable cubic has $C(\pm i)=1000\mp i$, so the zeros and poles have
profiles $2^3$ and $3^2$. The finite residual branch values are the roots of
\[
729000729t^2-1702243458t+962674729.
\]
Its discriminant is $90470473380288000>0$, and it is coprime to the old
branch polynomial $(t-1)(729t^2-1701t+961)$. The third residual branch,
simple at infinity, has value $1002001/10^6$, distinct from $1$ and all
old and new finite residual values. All three therefore lie at distinct
regular fibers. The pole of $h$ is nonreal, since $h$ maps the real circle
to the circle through the three nodal values. It is not a branch value
of $f_\varepsilon$, so $I_9$ is unramified.

\begin{proposition}\label[proposition]{prop:nearby-normalization}
For every admissible $g$ and every compatible component vector, a
smooth source section descends to a symplectically immersed rational
six-section with any specified odd square and normal Euler number $-3$.
The local logarithmic, residual branch, and component germs
installed for $g$ are retained during the section variation.
\end{proposition}
\begin{proof}
The normalized source has fibers $6I_9+18I_1$, Euler characteristic $72$,
holomorphic Euler characteristic $6$, and canonical class $4F$.

By \cref{prop:smooth-torsor-split,prop:relative-immersed}, the primitive
vanishing cycles span the source fiber lattice and a smooth section $S_0$
has the specified germs. Van Kampen gives $\pi_1(S)=1$. The canonical
class $K_S=4F$ and Poincar\'e duality make the intersection form even and
unimodular, of signature $(11,59)$. The
section--fiber plane is unimodular and $R=6A_8$ has rank $48$. Their
common orthogonal complement $T$ has signature $(10,10)$ and rank $20$.
Let $\overline R$ be the primitive saturation of $R$ in the complement
of the section--fiber plane. Then $\overline R/R$ is an isotropic subgroup
$H\subset A_R$, and $A_{\overline R}=H^\perp/H$. Since
$A_R=(\mathbb Z/9)^6$, this quotient has exponent dividing nine and length
at most six. The lattice $T=\overline R^\perp$ has the opposite discriminant form.
Nikulin's integral hyperbolic-plane splitting theorem
\cite[Corollary~1.13.5]{Nikulin} applies at rank twenty and again to the
remaining rank-eighteen lattice, of signature $(9,9)$ with the same
discriminant form. Hence $T=U_1\oplus U_2\oplus L$.

Put $A_0=p_*[S_0]$ and $k_0=(A_0^2+3)/2\in\mathbb Z$. The orthogonal decomposition is
\[
p^*A_0=6S_0+(33+2k_0)F+v+u,\qquad u\in T^*.
\]
Indeed, $u\cdot x=p^*A_0\cdot x\in\mathbb Z$ for every $x\in T$, so $u\in T^*$.
For a general incidence vector, write $s=\sum_i i n_i$. The
component of $p^*A_0$ in the six $A_8$ summands has square
$v^2=V/9$, where
\[
 B_{ij}=-\min(i,j)(9-\max(i,j)),\quad
 V=\sum_{k,i,j=0}^8 n_k n_i n_j B_{[i-k]_9,[j-k]_9}.
\]
Here $[\,\cdot\,]_9$ is the least nonnegative residue. Omitting its zero
row and column, $B/9$ is the inverse of the negative $A_8$ matrix. The term
indexed by $k$ deletes the component met by $S_0$ and occurs $n_k$ times.
Since $B_{ij}\equiv ij\pmod9$, the compatibility $s\equiv2\pmod3$
gives
\[
 V\equiv\sum_k n_k(s-6k)^2\equiv-6s^2\equiv3\pmod9.
\]
Also $V\equiv0\pmod4$. Indeed, the diagonal terms in $V/2$
cancel modulo two in pairs $(k,i),(i,k)$, since
$B_{aa}=B_{9-a,9-a}$ and $n_k n_i^2\equiv n_i n_k^2\pmod2$.
The off-diagonal terms of $V/2$, modulo two, count unordered
triples of distinct labels of odd multiplicity with all three
cyclic gaps odd. For increasing labels this means alternating
parities. The list of odd-multiplicity labels has even length.
Swapping two adjacent opposite parities changes the count by an
even number: each triple containing both swapped positions
changes its contribution, and every other contribution is
unchanged in total. After sorting the parities the count is zero.

Squaring the decomposition and using $(p^*A_0)^2=6A_0^2$
now gives $9u^2=-1782-108k_0-V$. It is $2$ modulo four and
$6$ modulo nine. Thus neither $u/2$ nor $u/3$ belongs to $T^*$,
since the exponent-nine bound gives $9y^2\in\Z$ for every $y\in T^*$.
Consequently the pairing ideal $u\cdot T$ is divisible by neither
two nor three. For a relative section variation $x$ the square of
the pushforward is $-3+2k(S_x)$ with
\[
k(S_x)=k_0+u\cdot x-3x^2.
\]

Write $T=U(e_1,f_1)\oplus L_0$, where $L_0$ contains $U_2$.
For $z\in L_0$ set
\[
e(z)=e_1+z-\frac{z^2}{2}f_1,\qquad
P(z)=u\cdot e_1+u\cdot z-\frac{z^2}{2}u\cdot f_1.
\]
The vector $e(z)$ is primitive isotropic, with $e(z)\cdot f_1=1$.
For $p=2$ or $3$, the polynomial $P$ cannot vanish identically on
$L_0/pL_0$. If it did, evaluating at zero and polarizing would first give
$u\cdot e_1=0$, then $u\cdot f_1=0$ (use two vectors in $U_2$ of product
one), and then $u\cdot L_0=0$, all modulo $p$. This contradicts the
pairing ideal just proved. The polarization identity is valid also
modulo two, since $z^2/2$ is integral on the even lattice and its
polarization is $z\cdot w$. Choose nonzero values modulo both primes and
use the Chinese remainder theorem to obtain $z$ with
$c=u\cdot e(z)$ coprime to six. Put $e=e(z)$, $f=f_1$, $a=u\cdot f$,
and choose $\epsilon\in\{1,-1\}$ with $c\equiv\epsilon\pmod6$.
For a desired square $-3+2k$, set
\[
n=(c-\epsilon)/6,\qquad m=\epsilon(k-k_0-an),\qquad x=me+nf
\]
Then $n,m\in\mathbb Z$ and
\[
k_0+u\cdot x-3x^2=k_0+(c-6n)m+an=k.
\]
Relative realization preserves the prescribed germs. The projected
section is immersed: its vertical derivative is nonzero at the positive
branch germs, and its base derivative is nonzero elsewhere. Sufficiently
large base area makes it and its torsion translates symplectic for a
compatible downstairs form. The canonical pairing is one, giving normal
Euler number $-3$.
\end{proof}

\subsection{Intersection numbers with fiber components}\label{sec:component-charges}
In the Tate labeling, the intersection vector of either plumbing pattern has the form
\[
n=(0,1,\alpha,0,0,\beta,0,0,\gamma),\qquad
\alpha,\beta,\gamma\ge0,\quad\alpha+\beta+\gamma=5.
\]
Let $Q_9$ be the intersection matrix of the $I_9$ components, with diagonal
entries $-2$ and adjacent entries one, and let $q_i=n_{i-3}-n_i$ with subscripts modulo nine. For a translated difference
$D=\tau A-A$, its component pairings are $q$. Solving $Q_9w=q$ gives
\[
D^2=q^Tw=-2\bigl(\alpha^2+\beta^2+\gamma^2-\alpha\beta
-\alpha\gamma-\beta\gamma+\alpha-\beta+1\bigr).
\]
The fiber ambiguity in $w$ does not affect the square. The condition
$D^2=-6$ reduces to
\[
\alpha^2+\beta^2+\gamma^2-\alpha\beta-\alpha\gamma-\beta\gamma
+\alpha-\beta=2.
\]
Putting $x=\alpha-\gamma$ and $y=\beta-\gamma$ yields
$x^2+y^2-xy+x-y=2$. Completing the square bounds
$x\in\{-2,-1,0,1\}$ and $y\in\{-1,0,1,2\}$.
The six solutions are $(-2,-1),(-2,0),(0,-1),(0,2),(1,0),(1,2)$;
$3\gamma+x+y=5$ and nonnegativity leave
$(\alpha,\beta,\gamma)=(2,1,2),(1,3,1)$.
These give the two plumbing patterns in \cref{thm:embedded-pattern-two}.

For general $n$, put $u_i=n_i+n_{i-1}+n_{i-2}$ with cyclic indices.
The translate difference satisfies
\[
D^2=-\sum_{i=0}^8(u_i-2)^2.
\]
Indeed, if $D$ is represented rationally by a combination of
fiber components with coefficient vector $w$, then
$Q_9w=(n_{i-3}-n_i)_i$. Setting $d_i=w_{i+1}-w_i$ gives
$d_i-d_{i-1}=-(u_i-u_{i-1})$, and $\sum_i d_i=0$ forces
$d_i=2-u_i$. Now $w^TQ_9w=-\sum_i d_i^2$. When $A^2=-3$,
algebraic disjointness from its translates is equivalent to
$D^2=-6$. There are $999$ incidence vectors of total six
satisfying the peripheral congruence. Iterating over all
$0\le i_1\le\cdots\le i_6\le8$, retaining only those with
$\sum i_j\equiv2\pmod3$ and $\sum(u_i-2)^2=6$, gives $99$
vectors. Taking the lexicographically least cyclic shift gives
the following eleven representatives, written as $n_0\cdots n_8$.
\[
\begin{array}{rrrr}
001002012&001011003&001011111&001020021\\
001020102&001101021&001102101&001110012\\
001110201&001201002&010101012 .
\end{array}
\]
These are the incidence vectors of the immersed square-$(-3)$
classes with algebraically disjoint translates. Geometric
disjointness has been established for the two plumbing patterns.

\section{Braid obstructions to embedded multisections}\label{sec:configuration-descent}
\subsection{Lifting the quotient configurations}
Let $T$ be a regular fiber with the order-three translation $P$, and put $\bar T=T/\langle P\rangle$. Let $\mathcal C_6^P(T)$ be the space of unordered six-point subsets of $T$ meeting each $P$-orbit at most once. Projection defines an unbranched degree-$3^6$ covering
\[
\mathcal C_6^P(T)\longrightarrow\operatorname{UConf}_6(\bar T).
\]
Each quotient point has three representatives. The ordered covering is
regular with group $C_3^6$; the unordered covering need not be regular.

Choose representatives $x_1,\ldots,x_6$. The monodromy of a quotient braid has a permutation $\sigma$ and displacements $d_i\in\mathbb F_3$, written
\[
x_i\longmapsto x_{\sigma(i)}+d_iP.
\]
The data $(d,\sigma)$ lie in $C_3^6\rtimes S_6$.

\begin{proposition}\label[proposition]{prop:orbit-lift}
Given monodromies $(d_j,\sigma_j)$ of a quotient configuration section on generating loops of the punctured base, a global choice of six representatives exists exactly when one vector $v\in\mathbb F_3^6$ satisfies
\[
\ v_{\sigma_j(i)}-v_i=d_{j,i}\quad\text{for every }j,i.\
\]
Equivalently, the signed sum of the displacements along each cycle in the graph with edges $i\to\sigma_j(i)$ is zero. If the sheet action is transitive and the system is solvable, it has exactly three solutions, differing by constant vectors; these produce the three translation-related lifts.
\end{proposition}
\begin{proof}
The representative $x_i+v_iP$ returns as $x_{\sigma_j(i)}+(d_{j,i}+v_i)P$,
so the displayed equation is exactly the lifting condition. A value at
one vertex determines those along any path, independently of the path
precisely when every signed cycle sum vanishes. For a connected graph,
the three choices at one vertex give the constant translates.
\end{proof}

For an individual loop, the displacement sum around each permutation cycle must vanish. A lift over the whole base requires the same $v$ for every generator.
\subsection{Pure braids and the finite monodromy representation}
In a small disk of the quotient torus, the pure full twist $\sigma_1^2$
on two points has trivial permutation, translation displacement, and total
torus winding, but is nontrivial in the configuration group. Lift it to
the ordered configuration space and forget the other four strands. The
resulting identification is
\[
\operatorname{Conf}_2(T^2)\cong T^2\times(T^2\setminus\{0\}),\qquad
(x_1,x_2)\longmapsto(x_1,x_2-x_1).
\]
The difference path is a nontrivial puncture meridian in the
free group on two generators. The Fadell--Neuwirth fibrations
\cite{FadellNeuwirth} give asphericity, which passes to the finite covers.

\subsection{The relative braid relation}
Let $B$ be the base sphere with disks removed around all logarithmic values, singular fibers, and residual branch values. Write $r$ for the number of boundary circles of $B$; the nearby cover has $r=9$. Fix the affine
fiber transports and the chosen sheet cover. Use the twisted ordered
configuration bundle $\mathcal E_g\to B$ with fiber
\[
\mathcal F=
\{(p_1,\ldots,p_6)\in\operatorname{Conf}_6(T):
 p_i-p_j\notin\{0,P,-P\}\text{ for }i\ne j\}.
\]
The fiber is connected, being the complement of real codimension-two
collision and translated-collision diagonals in $T^{\times 6}$.
Affine fiber transport acts on the points, while monodromy of $g$
permutes their labels. Put $\Pi=\pi_1(\mathcal F)$ and
$\mathcal G=\pi_1(\mathcal E_g)$. As a finite cover of the ordered
configuration space of $T/\langle P\rangle$, the fiber is aspherical, and
\[
1\longrightarrow\Pi\longrightarrow\mathcal G
\longrightarrow\pi_1(B)\longrightarrow1
\]
splits noncanonically because $\pi_1(B)$ is free.

The first homology of $\mathcal F$ fits into
\[
0\longrightarrow
\bigoplus_{1\leq i<j\leq6}
 \frac{\Z\mu_{ij,0}\oplus\Z\mu_{ij,P}\oplus\Z\mu_{ij,-P}}
      {\Z(\mu_{ij,0}+\mu_{ij,P}+\mu_{ij,-P})}
\longrightarrow H_1(\mathcal F;\Z)
\longrightarrow H_1(T^{\times 6};\Z)\longrightarrow0 .
\]
Here $\mu_{ij,q}$ is the positive meridian of $p_i-p_j=q$. Remove the
intersections of translated diagonals, of real codimension at least four;
ambient $H_1$ and $H_2$ are unchanged. Excision then gives one meridian
per diagonal. For each pair $(i,j)$, the three translates have the same
intersection functional on ambient $H_2$. A product torus with
complementary slopes in factors $i,j$ realizes the relation with coefficient
one and has zero intersection with diagonals from every other pair. Thus
$H_1(\mathcal F;\Z)$ is free of rank $42$.

\begin{proposition}
\label[proposition]{prop:full-relative-braid-equation}
Fix embedded collar germs with the prescribed positive local extensions at the multiple fibers,
simple branch points, nodal fibers, and the $I_9$ fiber. Require
disjointness from the translates and the prescribed identifications
of normal framings on the collars. The equation below concerns the underlying
configuration section; extension of a normal framing over the whole surface
is discussed after the proof. Fix based peripheral arcs on $B$ and choose configuration paths
over these arcs from a common configuration to the germs. They give elements $b_i\in\mathcal G$ over positive peripheral
loops $\gamma_i$, with $\gamma_1\cdots\gamma_r=1$.
A collision-free section agreeing with the collar germs exists if and only
if connecting-path choices can be made so that
\[
\prod_{i=1}^r h_i b_i h_i^{-1}=1
\quad\text{in }\mathcal G,\qquad h_i\in\Pi.
\]
With the connecting paths fixed, the condition is $b_1\cdots b_r=1$.
\end{proposition}
\begin{proof}
A section supplies connecting paths with null-homotopic peripheral
product. Conversely, cut $B$ along the paths and trivialize over the
resulting polygon. The boundary product lies in $\Pi$ because
$\gamma_1\cdots\gamma_r=1$. Since $\Pi$ injects into $\mathcal G$,
the boundary loop bounds a disk in the fiber exactly when this product
is trivial. Filling the polygon and smoothing relative to the collars
gives the section. Changing a connecting path conjugates the corresponding
$b_i$ by an element of $\Pi$.
\end{proof}

\begin{corollary}\label[corollary]{cor:abelianized-collar}
Let $L=\Pi/[\Pi,\Pi]$, and let $A_i$ be the action on $L$ of
conjugation by $b_i$. Let $c$ be the class of $b_1\cdots b_r$
in $L$. The relative equation has a solution modulo $[\Pi,\Pi]$
if and only if
\[
 -c\ \in\
 \sum_{i=1}^r A_1\cdots A_{i-1}(1-A_i)L .
\]
In particular, failure of this condition obstructs embedded descent
with the chosen collars.
\end{corollary}
\begin{proof}
In $\mathcal G/[\Pi,\Pi]$, write $h_i b_i h_i^{-1}$ as
$(1-A_i)[h_i]$ followed by $b_i$, using additive notation for $L$.
Moving these $L$-terms left past the $b_i$ applies $A_1\cdots A_{i-1}$
to the $i$th term. Every element of $L$ lifts to $\Pi$, so the product
classes form exactly the displayed coset translated by $c$.
\end{proof}

An abelianized solution leaves a product in $[\Pi,\Pi]$.
The collar framings also determine a relative Euler number. A global
frame agreeing with all the framings that extend over the local disks would force
normal Euler number zero.

A solution with the prescribed embedded local extensions gives
embedded spheres separated from their translates. Adding base
area makes them symplectic, and adjunction gives square $-3$.
The transferred collars in \cref{sec:embedded-transfer} admit such
a solution. For independently prescribed collar germs, we do not know whether the full braid relation has a solution in general.

\subsection{The abelianized obstruction}\label{sec:computed-braid-obstruction}

For fixed admissible $g$, let $n_i$ count the sheets meeting $\Theta_i$
in the prescribed collars. Use standard positive simple branch germs
at the three residual values. At ordinary singular fibers, require the
marked configuration and its translates to lie disjointly in the smooth
loci. In cyclic charts at multiple fibers, take transverse meridian germs
whose marked points remain disjoint from their translates on the reduced
fibers. All these conditions are local.

\begin{theorem}\label{thm:abelianized-obstruction}
The class of the peripheral product in the coinvariants of
$H_1(\mathcal F;\Z)$ takes values in $\Z/3\oplus\Z$. Its finite
coordinate vanishes precisely when $\sum_i i n_i\equiv2\pmod3$.
With positive meridians about the omitted base disks, its
integer coordinate is
\[
 3-\frac12\sum_{i=0}^8(n_i+n_{i-1}+n_{i-2}-2)^2 ,
\]
where all indices are cyclic. Thus the relative braid equation
can be solved modulo the commutator subgroup precisely when
the peripheral congruence holds and the displayed integer
vanishes.
\end{theorem}
\begin{proof}
Write $L=H_1(\mathcal F;\Z)$ and let $G$ be the transport
action on $L$. For $P_i=A_1\cdots A_i$ and $P_0=1$, the
subgroup in \cref{cor:abelianized-collar} is generated by
$(P_{i-1}-P_i)L$. Telescoping identifies it with the subgroup
generated by $(1-P_i)L$. The $P_i$ generate the same group as
the $A_i$, so the obstruction lies in $L_G$.

Ordinary singular-value loops fix the source sheets and generate the
linear Jacobian monodromy $\Gamma$. The five branch meridians, around
the double and triple logarithmic values and the three residual values,
have trivial linear monodromy and generate the source monodromy $S_6$
by the block argument in \cref{prop:explicit-base-cover}. Translation
isotopies show that affine translations act trivially on $L$. The action on $L$
therefore comes from independent linear and sheet transports. Write
$\Lambda=H_1(T;\Z)$. The ambient quotient of $L$ is $\Lambda^6$;
summing coordinates gives coinvariants $\Lambda_\Gamma=\Z/3$
by \cref{prop:relative-immersed}.

Sheet permutations identify the diagonal meridians for all unordered
pairs. Reversing a pair identifies the meridians at $P$ and $-P$,
preserving orientation, while linear monodromy fixes $P$. Their relation
therefore leaves one generator $\mu$, with zero-diagonal meridian
$-2\mu$ in coinvariants.

Let $\mathcal L$ be the fundamental line bundle of $J$, of degree
one. On a regular Jacobian fiber choose a Weierstrass
$x$-coordinate. The function
\[
 \mathcal D(p_1,\ldots,p_6)=
 \prod_{i<j}\bigl(x(p_i-p_j)-x(P)\bigr)
\]
is independent of the fiber origin and symmetric since $x(-p)=x(p)$.
It maps $\mathcal E_g$ to the complement of the zero section of
$\mathcal L^{30}$ over $B$: additive shifts of the Weierstrass
$x$-coordinate cancel, and linear changes have weight two. A trivialization
over $B$ defines integer winding on loops in $\mathcal E_g$, whose
restriction to $L$ is independent of that choice and transport-invariant.
On a fiber, $\mathcal D$ has winding $-2$ at the zero diagonal and $1$
at either translated diagonal, since $x$ has a double pole at zero
and $x$ is unramified at points of order three. Thus $\mu$ maps to one.
Right exactness of coinvariants identifies the meridian image in $L_G$
with the kernel of $L_G\to(\Lambda^6)_G$. Winding proves that it is
freely generated by $\mu$ and splits it off, giving $L_G\cong \Z/3\oplus\Z$.

Forgetting diagonal exclusions gives the finite coordinate. The resulting
twisted product bundle has abelian fiber group, so
\cref{prop:full-relative-braid-equation} detects extension with collisions
allowed and sheet labels tracked by $g$. This is a section of the
normalized pullback relative to the chosen local sections. The smooth
N\'eron calculation in \cref{prop:relative-immersed} gives the stated
peripheral congruence, with stipulated components and differences within
each component adjusted by local Lie lifts.

For the integer coordinate, compute the winding of $\mathcal D$ on collar
circles in holomorphic trivializations over the omitted disks. Their sum
minus $\deg(\mathcal L^{30})=30$ is the peripheral-product winding.
Indeed, a frame of $\mathcal L^{30}$ over $B$ has total boundary winding,
measured positively around the omitted disks in their frames, equal to
the line's degree. Changing to the common frame subtracts that degree.
Outgoing and returning connecting paths contribute opposite windings.

At a positive simple branch the difference of the colliding
pair is a nonzero multiple of a square root of the base
coordinate to first order. Its $x$-factor has winding $-1$,
and all other factors have winding zero. At an $I_1$
fiber the difference of two marked smooth points is in the
multiplicative group. The points and their translates are
distinct there, so each factor extends with nonzero limiting
value. At each multiple fiber, work in the unramified
torus factor of the cyclic chart before taking its quotient.
Over the central fiber the lifts of the points on distinct
meridian disks stay apart modulo the cyclic subgroup of the
logarithmic transformation. The sheets of a single disk
differ by nonzero elements of that subgroup. The latter
intersects $\langle P\rangle$ trivially for both
logarithmic transformations. Thus all factors have a
finite nonzero limit in the cyclic chart. Their symmetric
product has zero winding in the base coordinate.

At $I_9$ choose the Tate coordinate $q=t^9u(t)$, with $u(0)\ne0$.
For a difference of points on distinct components let
$d\in\{1,\ldots,8\}$ be its component index. Its multiplicative
representative is $z=t^dv(t)$ with $v(0)\ne0$. In the Tate
expansion of $x(z;q)$, up to a term independent of $z$, the
leading terms come from $z/(1-z)^2$ and
$(q/z)/(1-q/z)^2$ \cite[Chapter~V]{SilvermanAdvanced}.
Their orders are $d$ and $9-d$, respectively. The corresponding
order for $P$ is three. If $\min(d,9-d)=3$, cancellation in the
difference of the two $x$-coordinates would mean that the
specialized difference equals $P$ or $-P$ in its component,
excluded by the collar condition. For two points on the same
component, the difference specializes to a nonidentity smooth
point of component zero. Its $x$-difference has a nonzero
limit. These order computations also give the winding for
smooth transverse germs, since the leading term is a power of
$t$ times a nonzero limiting coefficient. The $I_9$ winding is
therefore
\[
 M=\sum_{i<j}n_i n_j\min(j-i,9-j+i,3).
\]

Put $u_i=n_i+n_{i-1}+n_{i-2}$. Two component indices occur
together in exactly $3-\min(j-i,9-j+i,3)$ cyclic windows of
length three, so $\sum_i u_i^2=108-2M$. Also $\sum_i u_i=18$.
It follows that $M=36-\tfrac12\sum_i(u_i-2)^2$.
The sum of local windings is $M-3$, and subtracting $30$
gives the displayed integer.
\end{proof}

For a square-$(-3)$ class $A$, the integer is
$3+\frac12(\tau A-A)^2$ by \cref{sec:component-charges}.
Thus the abelianized obstruction vanishes for the standard collars of
all $99$ incidence vectors with algebraically disjoint translates. The remaining extension condition takes
values in the commutator subgroup.

\subsection{Matching paths between simple branch values}
A matching arc is an embedded arc between two simple branch values for which the transported local transpositions agree.
\begin{proposition}\label[proposition]{prop:no-matching}
For a degree-six sphere cover with profiles $2^3$, $3^2$, and three simple residual branches, no embedded matching arc joins two residual branch values while avoiding the other critical values. This includes arcs that wind around the logarithmic values.
\end{proposition}
\begin{proof}
Take a small disk neighborhood of the arc. Its boundary monodromy
is the product of the two matching transpositions, hence the
identity. The complementary disk contains the three remaining
branch values, so their peripheral permutations multiply to the
identity and have cycle types $2^3$, $3^2$, and $2\,1^4$. Cyclically reorder the tuple to write its fixed-point-free involution as $Z$ and its transposition as $t$. The third permutation is, up to inversion and conjugation, $Zt$.

If the two letters of $t$ belong to the same pair of $Z$, the product $Zt$ has cycle type $2^2 1^2$. If they belong to different pairs, its type is $4\,2$. Neither is $3^2$. This contradicts the required remaining logarithmic profile.

\end{proof}

\section{The source cover and joining disks in Keum's configuration}
\label{sec:ordinary-block}
In Keum's degree-three cover, the quotient six-section lifts to three
rational curves mapping isomorphically to it \cite[Proposition~2.1]{Keum};
the three six-sections therefore share a source cover. Quotienting a
smooth fiber by the order-three section $P$ gives an elliptic fiber
with six marked points. Its Jacobian $\bar J$ has four $I_3$ fibers
and constant three-torsion local system, since the local monodromies
are third powers of Dehn twists.
Borisov's supplementary parametrization
\cite[Section~5 and \texttt{FindingKeumFPP.nb}]{BorisovKeum}
gives the base function $u_1(t)^2/u_0(t)^3$, where $r=i\sqrt7$ and
\[
\begin{split}
u_0(t)&=-(3+r)/18-2(1+r)t/9+(6-r)t^2/9,\\
u_1(t)&=(5-r)/54+(-7+3r)t/54-(7+9r)t^2/54
             +(14-r)t^3/27.
\end{split}
\]
The $I_9$ value is $1$, where the residual polynomial below is
nonzero; the cover is therefore unramified at $1$. At each other
ordinary singular value, the quotient six-section meets the
uncontracted component of the $I_3$ fiber in six distinct points,
away from the contracted components \cite[Section~2 and Proposition~2.1]{Keum}.
The quotient map is unramified at these points, so their lifts give
six distinct intersections and the source cover is unramified there.

\begin{proposition}\label[proposition]{prop:actual-residual-polynomial}
For Keum's source map $g(t)=u_1(t)^2/u_0(t)^3$, the
three residual ramification points are the roots of
\[
 H(t)=(-21-31r)t^3+(-161-67r)t^2+(-139+63r)t+57+11r.
\]
They are simple, avoid the zeros of $u_0u_1$, and have distinct images.
Their images are precisely the roots of
\[
 B(x)=11664x^3+(6939-945r)x^2-(4046+2646r)x-245-833r.
\]
\end{proposition}
\begin{proof}
Direct differentiation gives
\[
 243(2u_1'u_0-3u_1u_0')=H,\qquad
 g'=\frac{u_1H}{243u_0^4}.
\]
Reduction using $r^2=-7$ gives
\[
 \operatorname{disc}(H)=-56917504-356039168r\ne0,
 \qquad \gcd(H,u_0)=\gcd(H,u_1)=1.
\]
The discriminants of $u_0,u_1$ and their resultant are
$(26+14r)/81$, $(10528+10080r)/531441$, and
$(1504+1440r)/531441$, respectively. The simple zeros of
$u_1$ and $u_0$ give the double- and triple-fiber ramification.
The nonzero leading coefficient of $H$ gives a nonzero linear term
in the expansion of $g$ in $1/t$, so infinity is unramified.
Eliminating $t$ from $H(t)=0$ and $u_1(t)^2-xu_0(t)^3=0$ gives a
nonzero scalar multiple of $B(x)$, whose monic normalization has discriminant
\[
 \operatorname{disc}\bigl(B/11664\bigr)
 =\frac{-390383392+190660960r}{387420489}\ne0.
\]
Thus the three residual critical values are distinct.
\end{proof}

\subsection{A disk containing the semistable fiber values}
To construct a boundary with source-disk degrees $1,1,4$,
normalize the multiple values to $0,\infty$ and take branch cycles
\[
 (13)(25)(46),\quad (123)(456),\quad (24),\quad (45),\quad (15),
\]
composed from right to left. Their product is one, their action is
transitive, and their ramification defects sum to ten. The Riemann
existence theorem gives a sphere cover. Over a disk enclosing the
last three branch values lie two trivial sheets and a connected
degree-four component with one boundary and Euler characteristic
one. Choose the branch values away from the ordinary singular values
and enlarge the disk along thin corridors to include the latter.
As these values are unramified, the source-disk degrees are unchanged.

After normalization at $0,\infty$, the model and Keum covers belong
to the path-connected open set of pairs $(C,Q)$ in the proof of
\cref{thm:embedded-pattern-two}. Join them by a path and extend the
residual branch motion to a base isotopy fixing the multiple and
ordinary singular values. Transporting the disk identifies its
branched covers throughout, since its boundary remains unramified.
Keum's inverse image therefore has the same disk degrees.
\begin{theorem}\label{thm:ordinary-block-obstruction}
Let $U$ be a disk containing all four ordinary singular values
and all three residual branch values of Keum's source cover, but
neither multiple-fiber value. Suppose its source preimage consists
of disks of degrees $1,1,4$. Then the monodromy of the torus with eighteen marked points over
$\partial U$ preserves no contractible disk class containing precisely
the three $P$-translates of either degree-one sheet. Neither triple
therefore gives a fiberwise product of three annuli over this boundary.
\end{theorem}
\begin{proof}
The quotient Jacobian $\bar J$ has four $I_3$ fibers and is smooth
at the logarithmic values. Its three-torsion local system is constant:
the local monodromies are conjugate to third powers of Dehn twists,
act trivially modulo three, and generate the punctured-base monodromy.

Choose either degree-one component as origin. It extends through
smooth N\'eron components because the source cover is unramified at
the ordinary singular values. The selected boundary triple is
$Q=\{0,P,2P\}$. Subtract this origin and trivialize the Jacobian over
the complementary disk, where it is smooth despite the logarithmic
values. Then $P$ is constant and the triple is fixed after forgetting
the other marks. Write $E$ for the fiber and $\bar E=E/\langle P\rangle$.
Suppose the marked monodromy preserves an enclosing disk class $D$.
Its fourth power fixes all eighteen marks. After forgetting the
fifteen outside points, the mapping class is trivial; the cutting/gluing
kernel consists of opposite boundary twists \cite{FarbMargalit}.
Cancel the disk restriction against the complementary boundary twist
to represent the remaining motion outside $D$. The closed track classes
in $H_1(E\setminus Q;\mathbb Z)$ are unchanged, since the identity
component of the torus diffeomorphism group fixing $Q$ is contractible.

The three translated tracks of an omitted orbit have equal
closed-torus homology. They lie in the image of
$H_1(E\setminus\operatorname{int}D;\mathbb Z)$, whose projection to
$H_1(E;\mathbb Z)$ is injective, so their classes in
$H_1(E\setminus Q;\mathbb Z)$ agree. In $\bar E$, choose free generators
$a,b$ of the punctured torus with covering character
$a\mapsto1$, $b\mapsto0$ in $C_3$. A homology basis for the cover is
\[
 A=a^3,\qquad B_0=b,\quad B_1=aba^{-1},\quad B_2=a^2ba^{-2}.
\]
Deck translation fixes $[A]$ and cycles the $[B_i]$, so an invariant
class projects to $3n[a]+3m[b]$ in $H_1(\bar E;\mathbb Z)$.
Every omitted quotient track would therefore have period divisible
by three, equivalently trivial three-division monodromy.

Keum's six-section meets one component in six points in three
$I_3$ fibers, and two components in one and five points in the fourth
\cite[Section~2]{Keum}. The former lift to $I_1$ fibers and the latter
to $I_9$. At the fourth quotient fiber, let $r$ and $c$ be the
exceptional and common residues in $\mathbb Z/3$, so $r-c\ne0$.
These incidences yield nonzero three-division monodromy as follows.

Subtracting the origin on each source disk gives a section of the
pulled-back Jacobian through the regular branch values and smooth
N\'eron components. At an $I_3$ fiber the Tate parameter is
$q=t^3u(t)$, with $u$ a holomorphic unit. A section on component
$j$ has representative $t^jh(t)$, with $h$ a unit, and its
three-division lift acquires $j$ times the nonzero multiplicative
three-torsion generator. Component-zero sections contribute zero,
as do regular source branch points, since multiplication by three
is \mbox{\'etale} over the smooth family.

The three quotient fibers corresponding to $I_1$ contribute zero,
since all six points and the origin meet the same component.
Constancy of $\bar J[3]$ lets us add the fourth-fiber contributions
without conjugating transport. If the origin has residue $a$, the
other degree-one disk contributes $b-a$ and the degree-four disk
contributes $\sum_{j=1}^4(r_j-a)$ in a common nonzero torsion
direction. These remain the values on the fourth power of the
boundary loop: it traverses the first disk four times, with $4=1$
modulo three, and the degree-four boundary once.

If either fixed sheet is exceptional, their difference is nonzero.
Otherwise the degree-four disk contains the exceptional sheet and
contributes $r-c\ne0$. Both cases contradict trivial three-division
monodromy.
\end{proof}

\subsection{Monodromy around the multiple-fiber values}

\begin{lemma}\label[lemma]{lem:pair-component}
Let $U$ be a disk containing both multiple values and no ordinary
singular value, and let $V$ be its complementary disk. Suppose two
degree-one sheets over $V$ meet different components at the $I_3$
fiber of the quotient corresponding to $I_9$ upstairs. The marked
monodromy preserves no disk containing precisely these two points.
\end{lemma}
\begin{proof}
Choose one section over $V$ as origin. Their difference extends
through the smooth N\'eron group over $V$. Over $U$ the Jacobian
$\bar J$ is smooth; trivialize it as a group to measure the boundary
winding of the difference. An invariant disk class lets us isotope
the endpoint of the point motion, relative to the marks, to preserve
the disk. A lift preserving a chosen disk lift fixes both lifted
marks; every other lift changes both displacements by the same
period. Their relative displacement, hence the winding of the
difference, is zero. Its three-division monodromy is therefore trivial.

Constancy of $\bar J[3]$ identifies the boundary class of $V$
with the sum of the four local classes. The three fibers corresponding
to $I_1$ contribute zero because both points meet the same component.
At the fourth, their residues have nonzero difference $j$ in
$\mathbb Z/3$. The Tate representative $t^jh(t)$, with $h$ a unit,
contributes $j$ times the nonzero multiplicative three-torsion generator,
contradicting the trivial boundary class.
\end{proof}

\begin{theorem}\label{thm:explicit-keum-pair}
There is a contour enclosing both multiple values and one
residual branch value, and no ordinary singular values, with
source permutation of type $(3,1,1,1)$. For the based paths specified
below, the fixed sheets are $1,3,5$. Any invariant disk
containing exactly two of the six quotient marks must contain
sheets $1$ and $3$.
\end{theorem}
\begin{proof}
Label the source points over $x=1$ by increasing real part;
the cover is unramified at $1$. Borisov places $t=(1+r)/4$ on
component $B$ by the rank test with its two vertices
\cite[\href{https://sites.math.rutgers.edu/~borisov/FPP-Aut21/FindingKeumFPP.nb}{\texttt{FindingKeumFPP.nb}},
outputs 195 and 198]{BorisovKeum}.
Substitution of $t=(1+r)/4$ into $u_1(t)^2-u_0(t)^3$ gives zero
in $\mathbb Q(r)$. The root isolator below identifies it as sheet
$5$, the unique sheet off the common component by Keum's $(1,5)$
quotient incidence.

Use counterclockwise squares of half-width $0.016$ about
\[
 -0.96114-0.15520i,\qquad -0.21224-0.13876i,\qquad
 0.57847+0.50832i,
\]
with straight paths from $1$ to their upper right corners.
The based permutations are $(26),(46),(12)$.
The first two paths meet only at the basepoint and avoid each
other's square. Let $V$ be a thin closed disk neighborhood of these
paths and square interiors, enlarged along disjoint corridors to
contain the ordinary singular values and avoid the other branch
values. Transporting labels to its boundary along an arc in $V$
avoiding distinguished values identifies the boundary permutation
up to change of basepoint. The generators act on $2,4,6$ and fix
$1,3,5$. The complementary disk $U$ contains the remaining residual
value and both multiple values. The fixed sheets extend over $V$,
and \cref{lem:pair-component} excludes either pair containing sheet
$5$. A three-cycle preserves no two-element subset involving a moving
sheet, leaving only $\{1,3\}$. For the locations and corridors see
\cref{sec:keum-contour-check}.
\end{proof}

\subsection{Verification of the permutations}
The accompanying \texttt{keum\_monodromy.py} verifies the permutations
by rational Rouch\'e tests. It isolates the roots of $B$ in disks of
radius $10^{-4}$ about the square centers and, at $x=1$, the six roots
of $F_x(t)=u_1(t)^2-xu_0(t)^3$ in disks of radius $10^{-7}$ with
disjoint real projections. Their ordered centers are
\[
\begin{array}{r@{\qquad}r}
\operatorname{Re}(t)&\operatorname{Im}(t)\\
-.612923476&-.751724953\\
-.500000000&1.322875656\\
-.449644125&.309289525\\
0&0\\
.250000000&.661437828\\
.410393688&.672500758
\end{array}
\]
For a root disk with center $z$ and radius $R$, expand
$F_x(z+\xi)=\sum_j d_j\xi^j$. On a segment from $x$ to $y$
it suffices to verify
\[
 |d_1|R>
 |d_0|+\sum_{j\ge2}|d_j|R^j+
 |y-x|\max_{|\xi|=R}|u_0(z+\xi)|^3 .
\]
The six disks must be disjoint, with each endpoint disk, tested at
radius $R/2$, contained in its predecessor. Bisect any segment that
fails and test both halves.
NumPy supplies candidate centers; inequalities and identifications use
rational arithmetic. The script uses the upper endpoint of
$[2.64575131106459,2.64575131106460]$ for $\sqrt7$, with a rational
coefficient-error allowance on each disk. The option
\texttt{--appendix-b} uses the paths in \cref{sec:keum-contour-check}.
For $\{1,3\}$ the component residues agree. The integral
relative winding and invariance of the disk in the marked mapping
class group remain open.

\begin{lemma}\label[lemma]{lem:division-disk}
Suppose two marked points are fixed individually by the
peripheral permutation and the fiber mapping class preserves
the isotopy class of a disk containing just those two points.
Then the monodromy of the four halves of their difference
has a fixed point.
\end{lemma}
\begin{proof}
Join the points by an arc in the disk. Transport around the contour
returns an arc isotopic to it relative to the points. Closing this
isotopy and subtracting the first point gives paths in the Jacobian
from zero to the difference. Lift them under multiplication by two,
starting at zero. Their endpoints form a continuous half returning
to its initial value. A fiberwise isogeny of odd degree identifies
the two-division torsors of the difference and its image, so the
construction is unchanged.
\end{proof}

For $\{1,3\}$ in the fibers of \cref{sec:keum-contour-check}, project
the plane cubic from the third intersection of the chord joining
the pair. The four ramification points satisfy $2z\sim p_1+p_3$,
so subtracting $p_1$ gives the four halves. They are the roots of
the binary quartic discriminant of the projection's quadratic equation.
Numerical continuation along the bouquet gave no fixed half; applying
\cref{lem:division-disk} requires rigorous continuation bounds for
all four roots.

\section{Gluing the plumbing exteriors}\label{sec:gluing-exteriors}

Let $N$ be the oriented plumbing with weights $(-3,-2,-2)$, and
orient $L=\partial N$ by the outward normal convention.
The continued fraction $[3,2,2]^-=7/3$ gives $L=L(7,3)$ in the
convention of \cref{sec:cyclic-cover}. Each boundary component of
$W_{\nu}$ has the opposite orientation.

The lens space $L$ admits no orientation-reversing diffeomorphism.
For a generator $x$ of $H_1(L;\Z)$, the linking form has
$\ell(x,x)=a/7\in\Q/\Z$ with $a$ prime to seven. A reversing map sending
$x$ to $ux$ would require $u^2a\equiv-a\pmod 7$, whereas the
nonzero squares are $1,2,4$. Thus two copies of $N$ cannot be glued
while retaining both plumbing orientations. This obstruction applies
to every boundary component of two exteriors, even after permuting
the components. These chains lie on the Dolgachev resolution; a
complex-oriented fake projective plane has $b_2^-=0$ and contains
no such plumbing.

Reversing the second piece lets the identity define the smooth
double $N\cup_{L}(-N)$.
For exteriors, identify the $j$th plumbing in either configuration
with the same ordered model, preserving sphere orientations and
positive terminal meridians. For $\mu,\nu\in\{\mathrm I,\mathrm{II}\}$ set
\[
 X_{\mu\nu}=W_{\mu}\cup_{\partial}(-W_{\nu})
\]
using these identifications on all three components.

\begin{proposition}
Put $T_{\mu\nu}=\Z/7$ if $\mu=\nu$ and $T_{\mu\nu}=0$ otherwise.
For the marked gluing the integral homology groups, in degrees
zero through four, are
\[
 \Z,\qquad \Z^2\oplus T_{\mu\nu},\qquad
 \Z^2\oplus T_{\mu\nu},\qquad \Z^2,\qquad \Z.
\]
Moreover $e(X_{\mu\nu})=\sigma(X_{\mu\nu})=0$ and
$b_2^+(X_{\mu\nu})=b_2^-(X_{\mu\nu})=1$.
\end{proposition}

\begin{proof}
Using terminal meridians as generators, the Mayer--Vietoris map
$(\Z/7)^3\to(\Z/7)^2$ has rows $v_\mu$ and $-v_\nu$, where
\[
 v_{\mathrm I}=(1,4,2),\qquad v_{\mathrm{II}}=(1,2,4)
\]
by \cref{prop:marked-cover-character}. Its rank is one for equal
patterns and two otherwise. The $H_0$ boundary map has kernel
$\Z^2$, since the exteriors are connected and the boundary has
three components; the resulting extension by this free group splits.

The Dolgachev surface has Euler characteristic $12$ and signature
$-8$; each plumbing retracts onto three spheres in a tree and has
Euler characteristic $4$ and signature $-3$. Thus $e(W_\nu)=0$ and
$\sigma(W_\nu)=1$. Opposite-orientation gluing gives the asserted
Euler characteristic and signature, hence $b_2=2$. Integral duality
identifies $H_3\cong H^1\cong\Z^2$ and $H_2\cong H^2$, while
the universal coefficient theorem identifies the torsion of $H^2$
with $\operatorname{Ext}(H_1,\Z)\cong T_{\mu\nu}$.
\end{proof}

Integral homology distinguishes the marked mixed gluing from either
identity double. Interchanging the last two boundary components on
one side exchanges the character rows and changes the mixed-case rank.

For comparison, the plumbing double $N\cup_L(-N)$ is simply
connected by van Kampen, since $L$ is connected and $N$ retracts
onto a tree of spheres. Its Euler characteristic is eight.
Duality and the universal coefficient theorem give $H_2=\Z^6$,
$H_1=H_3=0$ and $H_0=H_4=\Z$.

\begin{theorem}
Write $G_\lambda=\pi_1(W_\lambda)$, and denote the based positive
terminal meridian on its $j$th boundary component by $m_{\lambda,j}$.
Use separate left and right copies of these groups, also when
$\mu=\nu$. Then
\[
\begin{split}
 \pi_1(X_{\mu\nu})\cong
 \big(G_\mu^{\rm L}*G_\nu^{\rm R}*\langle t_1,t_2\rangle\big)
 \big/\big\langle\!\big\langle\,
 &m_{\mu,0}^{\rm L}(m_{\nu,0}^{\rm R})^{-1},\\
 &t_jm_{\mu,j}^{\rm L}t_j^{-1}(m_{\nu,j}^{\rm R})^{-1}
 \quad(j=1,2)\,\big\rangle\!\big\rangle .
\end{split}
\]
Both vertex groups embed. The fundamental groups of
$X_{\mathrm I\mathrm I}$, $X_{\mathrm I\mathrm{II}}$, and
$X_{\mathrm{II}\mathrm{II}}$ are pairwise nonisomorphic.
\end{theorem}

\begin{proof}
Choose basing paths to the three boundary components. The exteriors
and collars give a graph of groups with two vertices and three edges,
each edge having group $C_7$. Edge inclusions are injective because their
composites with abelianization are isomorphisms by
\cref{prop:marked-cover-character}. Taking edge zero as a maximal
tree gives its meridian relation by van Kampen and the displayed
stable letters from the other edges. The marking identifies positive
meridians; reversing the right four-manifold does not invert loops.
Changing basing paths conjugates edge inclusions and preserves the
presentation up to isomorphism. The normal form theorem gives the
vertex injections \cite{SerreTrees}. Killing the vertex groups
retracts onto the free group on $t_1,t_2$; abelianization recovers
the homology calculation's free generators and boundary matrix.

The index-seven fake-plane subgroup of $G_\lambda$
(\cref{cor:keum-cover}) acts properly and cocompactly on the complex
two-ball. It is one-ended, as is $G_\lambda$. Since the Bass--Serre
edge stabilizers are finite, every finitely generated one-ended
subgroup fixes a vertex by Stallings' theorem \cite{SerreTrees}.
An infinite vertex stabilizer fixes only its own vertex. The maximal
finitely generated one-ended subgroups are therefore precisely the
vertex stabilizers, whose isomorphism types are intrinsic.
By \cref{sec:cyclic-cover}, the abelianizations of
$[G_\lambda,G_\lambda]$ are $(\Z/2)^6$ and $(\Z/2)^3$ for the two
patterns. Hence $G_{\mathrm I}$ and $G_{\mathrm{II}}$ are nonisomorphic;
each identity double has one vertex type, and the mixed gluing has both.
\end{proof}

\subsection{Dual spheres and the one-plumbing gluing}

In the identity double of $N$, double three disjoint normal fiber
disks to the core spheres, away from plumbing intersections. Matching
normal framings gives disjoint square-zero spheres $D_i$. For the
left core spheres $A_i$, orient the doubles so that
$A_i\cdot D_j=\delta_{ij}$. Their intersection matrix is
$\left(\begin{smallmatrix}Q&I\\ I&0\end{smallmatrix}\right)$, where $Q$
is the plumbing matrix. Its determinant has absolute value one,
so these six classes form an integral basis.

For the three-boundary gluings, $\pi_2(X_{\mu\nu})=0$.
By \cref{sec:cyclic-cover}, each exterior's universal cover is
homotopy equivalent to the complex two-ball minus a locally finite
set of points. Every sphere map extends over a three-ball, avoiding
the removed points by general position. Injectivity of the edge
groups makes the gluing's universal cover a tree of these vertex
spaces with edge spaces homotopy equivalent to $S^3$.
Mayer--Vietoris on finite subtrees, followed by the direct limit,
gives $H_2=0$; Hurewicz proves the assertion. No sphere in
$X_{\mu\nu}$ is therefore geometrically dual to a closed oriented surface.

Let $V_\lambda$ be the complement of the interior of just one of
the three plumbings in the Dolgachev resolution of pattern $\lambda$.
Glue $V_\mu$ to $-V_\nu$ along the remaining lens space by the
ordered plumbing identification, and denote the result by $M_{\mu\nu}$.

\begin{theorem}
The manifold $M_{\mu\nu}$ is simply connected and homeomorphic to
$\#_7\mathbb{CP}^2\mathbin{\#}\#_7\overline{\mathbb{CP}}{}^2$.
For every $\mathrm{Spin}^c$ structure its Bauer--Furuta and
Seiberg--Witten invariants vanish.
\end{theorem}

\begin{proof}
In either lattice presentation of \cref{sec:cyclic-cover}, the map
to $C_3$ sends $b$ to a generator and $z$ to zero. Schreier rewriting
with $b^3=1$ gives generators $x_i=b^izb^{-i}$, $0\le i\le2$,
for its kernel $G_\lambda$. Up to conjugacy in $G_\lambda$, the
subgroups $\langle x_i\rangle$ are the peripheral subgroups.
Indeed, $z$ fixes a ball point projecting to an order-seven fixed
point of the fake plane. Its stabilizer in $G_\lambda$ injects into
the deck group because the fake-plane subgroup acts freely, so it
is generated by $z$. The automorphism induced by $b$ cycles the
three fixed points: otherwise a stabilizer would contain
$C_7\rtimes C_3$, which has no faithful two-dimensional complex
representation, since nontrivial $C_7$ characters have orbits of
size three under $C_3$. Small links identify the other stabilizers
with the remaining peripheral subgroups.

Restoring two simply connected plumbings kills two peripheral
normal closures, leaving a cyclic quotient generated by the remaining
$x_i$. Its abelianization vanishes because either filled boundary
group surjects onto $H_1(W_\lambda;\Z)$. Hence $\pi_1(V_\lambda)=1$,
and van Kampen gives $\pi_1(M_{\mu\nu})=1$.

We have $e(V_\lambda)=12-4=8$ and $\sigma(V_\lambda)=-8+3=-5$.
Hence $e(M_{\mu\nu})=16$, $\sigma(M_{\mu\nu})=0$ and
$b_2^+=b_2^-=7$. The form is odd, since an untouched six-section
on the left has square $-3$. The classification of indefinite
unimodular forms and Freedman's theorem \cite{FreedmanTopology}
give the stated homeomorphism type. In particular $H_2=\Z^{14}$
and $H_1=H_3=0$.

An untouched six-section on the right is a sphere of square $+3$.
Since $b_2^+>1$, the stable cohomotopy adjunction theorem
\cite[Theorem~2.8]{YasuiStable} gives vanishing of the Bauer--Furuta
invariant and its ordinary Seiberg--Witten image.
Applied to $D_i$, it also gives both vanishings for the plumbing
double, where $b_2^+=3$.
\end{proof}

It remains open whether any $M_{\mu\nu}$ gives an exotic smooth
structure on $\#_7\mathbb{CP}^2\mathbin{\#}\#_7\overline{\mathbb{CP}}{}^2$
with vanishing Seiberg--Witten and Bauer--Furuta invariants.

\subsection{The three-boundary gluings and wall crossing}\label{sec:gluing-wall-crossing}

Each gluing lens space in $X_{\mu\nu}$ is nonseparating: the other
two collars still connect the exteriors. Lens spaces are $L$-spaces.
By Mukherjee's separating theorem \cite[Theorem~1.3]{MukherjeeEmbedding},
$X_{\mu\nu}$ admits no symplectic structure in either orientation.

For the ordinary Seiberg--Witten chamber difference, collapse the
exteriors to vertices and collars to edges. The homology calculation
shows that this induces an isomorphism on integral $H^1$, so all
products of integral degree-one classes vanish. Fix a homology
orientation and a $\mathrm{Spin}^c$ structure with first Chern
class $c$ and expected dimension $d=c^2/4$. Let $U$ be the degree-two
point insertion and $\gamma_1,\gamma_2$ a basis of first homology modulo
torsion. For even $d\ge0$, the chamber values on $U^{d/2}$ agree;
for even $d\ge2$, their difference on
$\gamma_1\gamma_2 U^{(d-2)/2}$ has absolute value one. The form
$(a,b)\mapsto\langle a\smile b\smile c,[X_{\mu\nu}]\rangle/2$
in the universal wall-crossing formula \cite{OkonekTelemanWall}
vanishes, leaving evaluation on the oriented volume element in
exterior degree two.

For an identity double, set $W=W_\lambda$ and $X=W\cup(-W)$.
Restrict to $W$ the $\mathrm{Spin}^c$ structure with determinant
$K$ on the Dolgachev surface. For $k\in\operatorname{Tor} H^2(W;\Z)
\cong\Z/7$, twist by the line bundle of class $k$ and double across
the identity, equivalently taking the boundary $\mathrm{Spin}^c$
structure on $\partial(W\times I)$ induced from the product.
Call it $\mathfrak s_k$. Its determinant has square zero on $X$
by cancellation between the halves. For $k\ne0$,
\[
 BF(X,\mathfrak s_k)=0,\qquad
 SW^+(X,\mathfrak s_k)=SW^-(X,\mathfrak s_k)=0 .
\]
Here $BF$ denotes the absolute stable cohomotopy invariant.

Orient $L$ as $\partial N$. For a characteristic covector
$u=(a,b,c)$, with $a$ odd and $b,c$ even, label its boundary
structure by $i=3a+2b+c\pmod7$. Since $(3,2,1)Q=(-7,0,0)$,
this labels the seven classes modulo $2Q\Z^3$. The negative plumbing
formula of Ozsv\'ath and Szab\'o \cite{OSPlumb} gives
\[
 d(L,i)=\max_{u\;\mathrm{of\ label}\;i}(u^t Q^{-1}u+3)/4 .
\]
In order $i=0,\ldots,6$ the values of $14d(L,i)$ are
$-7,1,-3,9,9,-3,1$. For the maximum it suffices to test
$a=\pm1,\pm3$ and $b,c=0,\pm2$: these already give
$-u^tQ^{-1}u\le5$ in every class, and
$u_j^2\le(-Q_{jj})(-u^tQ^{-1}u)$ excludes every omitted covector
from improving a maximum.

The untwisted label is $3$ on every component, since $K|_N$
evaluates as $(1,0,0)$. The Bockstein identifies torsion line bundles
on $W$ with characters of $H_1(W)$, so restriction shifts labels by
$k(1,2,4)$ up to permutation and a common nonzero scalar, absorbed
in the generator $k$. The determinant's twisting factor two is also
a unit modulo seven. The table gives $\sum_j d(L,i_j)=-1/14$ for
all $k\ne0$.

Each component of $\partial W$ has orientation $-L$, so
$2h(-L,i)=d(L,i)$ by the correction-term convention
\cite{LinRubermanSaveliev}. In the notation of Fr\o yshov
\cite[Theorem~1.2(i)]{FroyshovNecks}, the rational square on $W$
is $9/7$ by \cref{sec:cyclic-cover}, and
\[
 d(W)=(9/7-1)/4+0-1=-13/14.
\]
Thus $2\sum_j h(-L,i_j)=-1/14\le-d(W)$. The boundaries admit
positive scalar curvature and $b_2^+(W)=1$, so the theorem gives
a metric and perturbation with empty moduli space and hence absolute
Bauer--Furuta vanishing. Since the closed expected dimension is zero,
wall crossing gives ordinary vanishing in both chambers.
The absolute Bauer--Furuta invariant for all structures on the doubles
and mixed gluings is determined in \cref{cor:subplumbing-bf} below.

For all marked gluings, including the mixed case, the pair sequence
of $(E(1)_{2,3},W)$ identifies $H_2(W;\Z)$ with the plumbing
lattice's orthogonal complement. By excision the adjacent relative
groups are $H^1(N^{\sqcup3})=0$ and $H^2(N^{\sqcup3})$; the
latter map gives the nine intersection numbers. The saturation
index seven in \cref{prop:marked-cover-character} gives saturated
discriminant $7^3/7^2=7$. Its rank-one orthogonal complement in the
unimodular ambient lattice is generated by $u$ of square seven.
Let $c$ be the image of the relative Poincar\'e dual of $u$ in
$H^2(W;\Z)$. It vanishes on the boundary, has rational square seven,
and is characteristic because it evaluates oddly on $u$ and
$H_1(W;\Z)$ has odd order. Choose this determinant on each half,
with either sign.
The boundary structures are the unique spin structures and hence
glue, giving determinant square $7-7=0$. Now $d(W)=(7-1)/4-1=1/2$
and the spin label is $i=0$, so $2\sum_j h(-L,0)=-3/2\le-1/2$.
The neck theorem again gives absolute Bauer--Furuta vanishing and
ordinary vanishing in both chambers for these structures on $X_{\mu\nu}$.

\subsection{Gluing subplumbing exteriors with both orientations fixed}
Write $A_j,B_j,C_j$ for the spheres of the $j$th marked chain,
with weights $-3,-2,-2$. In two copies of $E(1)_{2,3}$, of either
pattern, choose a nonempty subset of the nine marked spheres and
remove the interior of a regular neighborhood of each connected
component. The table lists the connected components and
their possible partners when both ambient orientations are retained.
Boundaries carry the plumbing orientation, opposite to the exterior's.
\[
\begin{array}{c|c|c}
\text{weights}&\partial P&\text{weights of partner}\\ \hline
(-2)&L(2,1)&(-2)\\
(-3)&L(3,1)&(-2,-2)\\
(-2,-2)&L(3,2)&(-3)\\
(-3,-2)&L(5,2)&(-3,-2)\\
(-3,-2,-2)&L(7,3)&\text{none}
\end{array}
\]

\begin{theorem}\label{thm:subplumbing-gluings}
The two exteriors admit an oriented gluing along their entire
boundaries if and only if their boundary components can be paired as in the
table. Suppose there are $r\ge1$ pairs and $k$ selected spheres
in total, counting both sides. For every such pairing and every
choice of orientation-reversing boundary identifications, the closed
manifold $X$ satisfies
\[
 \pi_1(X)\cong F_{r-1},\qquad b_2^+(X)=2,\qquad b_2^-(X)=18-k,
\]
where $F_0=1$. In particular, gluing along a single boundary gives
a simply connected manifold. For the $(-2)$, mixed order-three,
and $(-3,-2)$ pairs, respectively, its homeomorphism type is
$2\mathbb{CP}^2\mathbin{\#}n\overline{\mathbb{CP}}{}^2$ with
$n=16,15,14$.
\end{theorem}

\begin{proof}
Negative continued fractions give the boundary parameters.
In the quotient model $L(p,q)$, generated by
$(z,w)\mapsto(\zeta z,\zeta^q w)$, conjugating the second coordinate
reverses orientation from $L(p,q)$ to $L(p,-q)$, giving the order-two
and order-three pairings. On $L(5,2)$, the reversing map
$(z,w)\mapsto(\bar w,z)$ descends because it intertwines the
generator with its $-2$ power. Different orders cannot pair, and
linking forms exclude reversing self-maps in orders three and seven:
$-1$ is a nonsquare modulo both primes. Thus the order-three pairing
must use opposite types, completing the table.

For either exterior $V$, van Kampen shows that boundary images
normally generate $\pi_1(V)$: the ambient surface and removed
plumbings are simply connected, with connected plumbing boundaries.
If the selection in a marked chain is a single connected proper
subchain, an adjacent omitted sphere meets its end once and misses
all other selected components. Puncturing
this sphere gives a disk in $V$ bounding an end meridian. This
meridian generates the cyclic boundary group: the two-vertex
plumbing relation expresses the other meridian as its multiple;
for one vertex, the circle-bundle fiber generates the boundary group.

The only disconnected selection in one chain is $A_j$ and $C_j$.
The omitted $B_j$ gives an annulus in $V$, identifying their
meridians up to conjugacy and inversion in $\pi_1(V)$. Their orders
divide three and two, so both vanish. The disks and annuli miss the
other chains, proving $\pi_1(V)=1$ for every selection. One gluing
collar gives a simply connected space; each of the remaining $r-1$ collars
adds a free generator by van Kampen, as both boundary maps are trivial.

A plumbing on $s$ vertices has Euler characteristic $s+1$ and
signature $-s$. Additivity gives $e(X)=24-k-2r$ and
$\sigma(X)=-16+k$. Substituting $b_1=r-1$ gives the asserted Betti
numbers. For $r=1$ an untouched $(-3)$-sphere on either side makes
the form odd. The three homeomorphism types now follow from
Freedman's theorem \cite{FreedmanTopology}, with $k=2,3,4$,
respectively.
\end{proof}

\begin{corollary}\label[corollary]{cor:three-order-five}
In each of two copies of $E(1)_{2,3}$, remove the interiors of the three
plumbing neighborhoods of $A_j\cup B_j$, $j=0,1,2$. Glue the three
boundary components of one exterior to those of the other in pairs
by orientation-reversing diffeomorphisms of $L(5,2)$, retaining the
given orientation on both exteriors. The resulting closed manifold $X$
has
\[
 \pi_1(X)\cong F_2,\qquad e(X)=6,\qquad \sigma(X)=-4,\qquad
 (b_2^+(X),b_2^-(X))=(2,6).
\]
Its integral homology groups in degrees zero through four are
$\mathbb Z,\ \mathbb Z^2,\ \mathbb Z^8,\ \mathbb Z^2,\ \mathbb Z$.
Among the gluings in \cref{thm:subplumbing-gluings}, this realizes
the smallest second Betti number.
\end{corollary}

\begin{proof}
Each removed plumbing has Euler characteristic three and signature
$-2$, leaving each exterior with Euler characteristic $12-3\cdot3=3$
and signature $-8+3\cdot2=-2$. The punctured terminal spheres $C_j$
bound the meridians, so the exteriors are simply connected and their
three-boundary gluing has group $F_2$ by
\cref{thm:subplumbing-gluings}. Additivity gives the stated invariants.
Since $H_1(X;\mathbb Z)$ is free of rank two, duality and the universal
coefficient theorem give $H_3(X;\mathbb Z)\cong\mathbb Z^2$ and
free $H_2(X;\mathbb Z)$ of rank eight. An admissible gluing selects
at most two spheres per chain, so $k\le12$ and $b_2=20-k\ge8$,
with equality here.
\end{proof}

Using two of the three $(-3,-2)$ subplumbings on each side instead
gives $\pi_1(X)=\mathbb Z$ and $b_2(X)=12$.

\begin{corollary}\label[corollary]{cor:subplumbing-bf}
Let $X$ be a gluing of \cref{thm:subplumbing-gluings} or a full-plumbing
gluing $X_{\mu\nu}=W_\mu\cup_\partial(-W_\nu)$. The ordinary
$S^1$-equivariant Bauer--Furuta invariant $\mathrm{BF}(X,\mathfrak s)$
vanishes for every $\mathrm{Spin}^c$ structure $\mathfrak s$ on $X$. In particular this holds for the three-pair gluing of
\cref{cor:three-order-five}.
\end{corollary}
\begin{proof}
The left exterior $V$, with boundaries $L_1,\ldots,L_r$, is simply
connected for subplumbings by \cref{thm:subplumbing-gluings}.
For full plumbings, $V=W_\mu$ has $H_1(V;\mathbb Z)=\mathbb Z/7$
by \cref{thm:main-complements}; thus $b_1(V)=0$ in either case.
Over $\mathbb Q$, the form of $E(1)_{2,3}$ splits into the forms
of $V$ and the plumbings because each $L_i$ is a rational homology
sphere. The plumbings are negative definite, so $b_2^+(V)=1$.

Transfer to the right exterior neighborhoods of $r-1$ disjoint
properly embedded arcs in $V$ joining its boundaries in a tree.
The common boundary becomes $Y=L_1\#\cdots\#L_r$; for $r=1$,
keep the original cut. For the remaining piece $V'$, general position
moves loops and their homotopies off the arcs relative to boundary
data, giving $\pi_1(V')\cong\pi_1(V)$ and $b_1(V')=0$.
Recovering $V$ from $V'$ attaches only $3$-handles, so
$H_2(V';\mathbb Q)\to H_2(V;\mathbb Q)$ is onto. The form on $V'$
is the pullback of the form on $V$, hence $b_2^+(V')=1$.

Positive scalar curvature makes the rational homology sphere $Y$
of SWF-spherical type for every boundary $\mathrm{Spin}^c$ structure
\cite[Definition~2.2 and the discussion
preceding Remark~1.16]{KatoKishimotoNakamuraYasui}. Since $b_1(V')=0$
and $b_2^+(V')=1$, Proposition~2.10 there gives
$\mathrm{BF}(V',\mathfrak s|_{V'})=0$, and Proposition~2.13 along
$Y$ gives $\mathrm{BF}(X,\mathfrak s)=0$.
For full-plumbing gluings, $b_2^+(X)=1$; see
\cref{sec:gluing-wall-crossing} for the ordinary Seiberg--Witten
chamber differences.
\end{proof}

\subsection{Self-gluings in a single Dolgachev surface}
In one copy of $E(1)_{2,3}$ with either configuration, remove
the interiors of plumbing neighborhoods of $A_0\cup B_0$ and
$A_1\cup B_1$.
Glue their boundaries by an orientation-reversing diffeomorphism
of $L(5,2)$ to obtain $X^{(1)}$.

For $X^{(2)}$, remove the interiors of disjoint neighborhoods of $A_0$, $C_0$,
$B_1\cup C_1$, and $C_2$. Pair the $(-3)$-sphere boundary with
the $(-2,-2)$-plumbing boundary, and pair the two $(-2)$-sphere
boundaries. The reversing identifications in
\cref{thm:subplumbing-gluings} retain the Dolgachev exterior's
orientation in both constructions.

\begin{proposition}\label[proposition]{prop:self-plumbing}
For any of these boundary identifications the invariants are
\[
\begin{array}{c|c|r|r|c|c}
 &\pi_1&e&\sigma&(b_2^+,b_2^-)&H_2(-;\mathbb Z)\\ \hline
 X^{(1)}&\mathbb Z&6&-4&(1,5)&\mathbb Z^6\\
 X^{(2)}&F_2&3&-3&(1,4)&\mathbb Z^5
\end{array}
\]
For $m=1,2$, the groups $H_1$ and $H_3$ of $X^{(m)}$ are both
$\mathbb Z^m$. Its ordinary $S^1$-equivariant Bauer--Furuta invariant
vanishes for every $\mathrm{Spin}^c$ structure.
\end{proposition}

\begin{proof}
In the first exterior, punctured $C_0,C_1$ kill the boundary generators.
In the second, punctured $A_1,B_2$ kill those of $B_1\cup C_1$ and
$C_2$. Twice-punctured $B_0$ identifies the meridians of $A_0$ and
$C_0$ up to conjugacy and inversion; both vanish because their
orders divide three and two. Filling the simply connected plumbings
recovers the simply connected ambient surface, so these boundary
images normally generate each exterior's fundamental group.
Both exteriors are therefore simply connected, and van Kampen
assigns one free generator to each of the $m$ gluing collars.

The two removed plumbings in the first example have total Euler
characteristic $6$ and signature $-4$. In the second the totals are
$2+2+3+2=9$ and $-1-1-2-1=-5$. Additivity, starting with $e=12$
and $\sigma=-8$, gives the table since the collars contribute zero.
Integral duality gives $H_3\cong H^1$; the universal coefficient
theorem and duality give torsion-free $H_2$ since $H_1$ is free.

For Bauer--Furuta vanishing, write the manifold as the exterior $V$
and $m$ gluing cylinders. Join the $2m$ boundaries in $V$ by a tree
of $2m-1$ disjoint arcs and transfer their neighborhoods to the
cylinders. The enlarged cylinder union is connected, with common
boundary the connected sum of the $2m$ lens spaces. The remaining
exterior $V'$ has $b_1(V')=0$ and $b_2^+(V')=1$, as in
\cref{cor:subplumbing-bf}. The common boundary is a rational homology sphere with positive
scalar curvature; Propositions~2.10 and~2.13 of
\cite{KatoKishimotoNakamuraYasui} give vanishing.
\end{proof}

The chamber difference for the ordinary Seiberg--Witten invariants can
also be computed. In both examples the integral form is unimodular and
odd, since its signature is not divisible by eight. In a diagonal basis
of type $(1,n)$, take the characteristic class $c=(3;1,\ldots,1)$.
It is the determinant class of a $\mathrm{Spin}^c$ structure. In
$X^{(1)}$ we have $n=5$, $c^2=4$, and expected dimension
$d=(c^2-2e-3\sigma)/4=1$. In $X^{(2)}$ we have $n=4$, $c^2=5$,
and $d=2$. Thus $d=b_1=m$ in each case. For an integral basis
$\gamma_1,\ldots,\gamma_m$ of $H_1$, the top exterior degree term
of the wall-crossing formula \cite{OkonekTelemanWall} gives
\[
 \left|\bigl(SW^+_c-SW^-_c\bigr)
       (\gamma_1\cdots\gamma_m)\right|=1 .
\]
The insertion has degree $b_1$, so only the exponential's constant
term contributes.

The standard connected sums with the same fundamental groups and
integral intersection forms are, respectively,
\[
 (S^1\times S^3)\#\mathbb{CP}^2\#5\overline{\mathbb{CP}}{}^2
 \quad\text{and}\quad
 \#_2(S^1\times S^3)\#\mathbb{CP}^2\#4\overline{\mathbb{CP}}{}^2 .
\]
They have the same wall-crossing differences. It remains open whether
either self-gluing is homeomorphic to the corresponding connected sum
and, if so, whether it defines an exotic smooth structure.

\section{A rational blowdown in Keum's configuration}\label{sec:keum-rational-blowdown}

Urz\'ua constructs degenerations of simply connected Godeaux surfaces
by contracting and smoothing a $(-4)$-curve on a $(2,3)$-Dolgachev
surface \cite[Section~5]{UrzuaNeighbors}; see also \cite{DiasRitoUrzua}.
In Keum's configuration, the incidences in the $I_9$ fiber give a
symplectic $(-4)$-sphere and a geometric dual.

\begin{theorem}\label{prop:keum-minus-four}
In pattern $\mathrm{II}$ on $Y=E(1)_{2,3}$, the class
$[S]+[\Theta_2]+[\tau S]$ is represented by an embedded symplectic
$(-4)$-sphere $D$ with simply connected complement. Its rational
blowdown is a symplectic four-manifold homeomorphic but not
diffeomorphic to
$\mathbb{CP}^2\mathbin{\#}8\overline{\mathbb{CP}}{}^2$.
\end{theorem}

\begin{proof}
Write $S_0=S$ and $S_1=\tau S$. The incidences of $S_0$ with
$(\Theta_2,\Theta_5,\Theta_8)$ are $(1,3,1)$, and $\tau$ shifts
indices by three. Hence $S_0\cdot\Theta_2=1$ and
$S_1\cdot\Theta_2=S_0\cdot\Theta_8=1$. These positive transverse
intersections are distinct because $S_0$ and $S_1$ are disjoint.
Symplectic smoothing joins the three spheres to a sphere $D$
of square $-3-2-3+2+2=-4$.

The sphere $\Theta_4$ meets $S_1$ once and misses $S_0$ and
$\Theta_2$. Smoothing away from $\Theta_4$ leaves $\Theta_4$
meeting $D$ transversely once. Outside $\nu D$ it is a disk
bounding the meridian in $V=Y\setminus\operatorname{int}\nu D$.
Since $\nu D$ and $Y$ are simply connected, this meridian normally
generates $\pi_1(V)$ by van Kampen, and $\pi_1(V)=1$.

Replace $\nu D$ by the rational ball $B_2$ of Fintushel and Stern
\cite{FSRationalBlowdown}, and write $Z$ for the resulting manifold.
The inclusion of its lens space boundary induces the surjection
$\Z/4\to\pi_1(B_2)=\Z/2$, so $Z$ is simply connected.
Symington's theorem \cite{SymingtonBlowdown} supplies a symplectic
form $\omega_Z$ agreeing with $\omega_Y$ off the surgery neighborhood.
The surgery changes Euler characteristic and signature by minus
one and plus one, respectively, giving $e(Z)=11$, $\sigma(Z)=-7$,
and $(b_2^+,b_2^-)=(1,8)$. The signature forces the unimodular
form to be odd, so Freedman's theorem \cite{FreedmanTopology}
gives the homeomorphism.

For the smooth distinction, let $F$ be the regular fiber. The
canonical bundle formula gives $K_Y=\operatorname{PD}[F]/6$
in rational cohomology. The form of \cref{sec:embedded-transfer}
has the same canonical class, since $\omega+t\beta$, $0\le t\le L$,
joins it to the K\"ahler form. Adjunction gives $K_Y\cdot D=2$.
Since $B_2$ is a rational homology ball with rational homology
sphere boundary, restriction and orthogonal projection identify
$H^2(Z;\Q)$ with $[D]^\perp\subset H^2(Y;\Q)$. Agreement on $V$ identifies $K_Z$
with $K_Y+\tfrac12\operatorname{PD}[D]$. Thus
\[
 K_Z\cdot[\omega_Z]
 =\tfrac16\int_F\omega_Y+\tfrac12\int_D\omega_Y>0.
\]
On the standard rational surface
$\mathbb{CP}^2\mathbin{\#}8\overline{\mathbb{CP}}{}^2$ the
symplectic canonical class can be written
$-3H+\sum_{i=1}^8 E_i$ in a basis with
$[\omega]=aH-\sum_{i=1}^8 b_iE_i$, $a>0$ \cite{LiLiuCanonical}.
Positive square gives $\sum b_i^2<a^2$, so
$\sum b_i\le\sqrt{8}(\sum b_i^2)^{1/2}<3a$. The negative canonical pairing proves the smooth distinction.
\end{proof}

Whether this blowdown is diffeomorphic to an earlier exotic manifold
of the same homeomorphism type remains open.

\section{Signature-zero resolutions of the order-seven quotients}\label{sec:order-seven-zero}

Let $G$ be either order-seven quotient group displayed in \cref{sec:cyclic-cover}, and let $x_0,x_1,x_2$ generate its
three peripheral cyclic subgroups. For a transitive degree-$d$
action, write $f_i=|\operatorname{Fix}(x_i)|$ and
$f=f_0+f_1+f_2$. The resolution formulas are
\[
 e=\frac{3d+27f}{7},\qquad
 K^2=\frac{9d-3f}{7},\qquad
 \sigma=\frac{d-19f}{7},\qquad
 \chi(\mathcal O)=\frac{d+2f}{7}.
\]
Each $f_i$ is congruent to $d$ modulo seven.

\begin{proposition}
A positive-degree cover with signature-zero resolution and
$e\le48$ necessarily has
\[
 d=57,\qquad(f_0,f_1,f_2)=(1,1,1),\qquad
 (e,K^2,\chi(\mathcal O))=(36,72,9).
\]
Every positive-degree signature-zero resolution obtained by this
order-seven covering construction is nonspin. If the degree-$57$
resolution is simply connected, then $b_2^+=b_2^-=17$.
\end{proposition}
\begin{proof}
Signature zero gives $d=19f$, and hence $e=12f$. Thus
$1\le f\le4$ and $f_i\equiv5f\pmod7$. For $f=1,2,4$, respectively,
each $f_i$ is at least $5,3,6$, contradicting $\sum f_i=f$.
For $f=3$, each $f_i$ is congruent to one, so all three equal one.
The displayed invariants follow. In every positive-degree case,
$d=19f$ forces $f>0$; an exceptional $(-3)$-sphere makes the
intersection form odd. If the resolution is simply connected,
$b_2=e-2=34$, and signature zero gives the asserted Betti numbers.
\end{proof}

\begin{proposition}
Any transitive action of either displayed group on $57$ sheets,
with each $x_i$ of cycle type $1\,7^8$, is primitive. Its image
is contained in $A_{57}$.
\end{proposition}
\begin{proof}
A nontrivial block system would have either three or nineteen
blocks. In the former case, each order-seven generator acts
trivially on the three blocks. Since these generators generate
$G$, this contradicts transitivity on the blocks. In the latter
case the blocks have size three. Each $x_i$ fixes at least five
blocks, because its action on nineteen blocks has only cycles of
length one or seven. Its restriction to each fixed block is
trivial, since $S_3$ has no element of order seven. It would
therefore fix at least fifteen sheets, contrary to the hypothesis.
Thus the action is primitive. Every seven-cycle is even, so the
three generators, and hence the whole image, lie in $A_{57}$.
\end{proof}

\subsection{Exclusion of the projective-plane action}

Take the two ambient presentations in \cref{sec:cyclic-cover}. The
index-three presentations are obtained with transversal
$1,b,b^2$ and $x_i=b^izb^{-i}$. All fifteen resulting relators
are tested.

\begin{proposition}
Neither displayed group admits a transitive action on the
$57$ points of $\mathbb P^2(\mathbb F_7)$ through
$\operatorname{PGL}_3(\mathbb F_7)$ in which each peripheral
generator fixes exactly one point.
\end{proposition}
\begin{proof}
An element of projective order seven in characteristic seven
has a unipotent representative. Its possible nontrivial Jordan
types are $(3)$ and $(2,1)$. Their eigenspaces have dimensions
one and two, so they fix respectively one and eight projective
points; the identity fixes all $57$. Thus the required local
type is exactly the regular unipotent type $(3)$.

All regular unipotents are conjugate. Fix
\[
 A=x_0=\begin{pmatrix}1&1&0\\0&1&1\\0&0&1\end{pmatrix}.
\]
All relators are checked projectively: central scalar matrices are
permitted, and the derived Keum matrix $x_2$ is rescaled to its
unipotent representative before the local Jordan-type test.
There are $114912$ possibilities for either remaining regular
unipotent generator. This count and the complete list are
checked in two ways. The search enumerates trace-zero matrices
$N$ with characteristic polynomial $t^3$ and $N^2\ne0$, and
uses $I+N$. A second enumeration instead chooses the flag
$\ker N\subset\ker N^2$. There are $57\cdot8=456$ such flags;
in a fixed adapted basis, all corresponding matrices are
\[
 N=\begin{pmatrix}0&u&v\\0&0&w\\0&0&0\end{pmatrix},
 \qquad u,w\in\mathbb F_7^*,\quad v\in\mathbb F_7.
\]
This produces $456\cdot6\cdot7\cdot6=114912$ distinct matrices
and agrees exactly with the first enumeration.

For Keum's displayed group, the relator
\[
 x_2x_0^2x_1^2x_0^{-1}x_1^2x_0=1
\]
determines $x_2$ from $x_0,x_1$. Testing every $x_1$, requiring
$x_2$ to be regular unipotent, and imposing all fifteen relators
leaves $148$ solutions. Their orbit sizes are
\[
 (8,49),\qquad(8,21,28),\qquad(1,56),\qquad
 (1,7,7,7,7,7,7,7,7).
\]
The first three patterns occur $49$ times each, and the last
occurs once. None is transitive.

For the displayed $\mathrm{C20}$ group, the full projective
centralizer of $A$ consists of the $49$ matrices
$I+u(A-I)+v(A-I)^2$. It has $2412$ orbits on the possible
$x_1$. The orbit computation checks that the supplied representatives
have disjoint centralizer orbits covering the complete set. All $2412\cdot114912=277167744$ pairs
$(x_1,x_2)$ are then tested. The first relator
\[
 x_1^3x_2^{-1}A^3x_1^{-1}x_2^3A^{-1}=1
\]
leaves $622$ pairs, and the next cyclic family leaves $36$.
The remaining relators leave one pair, with orbit sizes
$(1,7,7,7,7,7,7,7,7)$. It is not transitive.

A second calculation enumerates the same pairs using the
flag construction and checks the first relation by direct matrix
products, rather than the coefficient map used in the search. It reproduces all $622$ first-relation solutions,
all final solutions, and all orbit decompositions. The scripts,
exact matrices, and verification report are included in the accompanying computation files.
\end{proof}

\subsection{Remaining covering conditions}

The exclusion imposes no extension to the ambient order-$21$
group, so it is stronger than a search restricted to extendable
representations. It nevertheless concerns only the natural
projective-plane action of $\operatorname{PGL}_3(\mathbb F_7)$.
No classification of primitive groups is used. Arbitrary
primitive permutation images inside $A_{57}$ remain unexcluded.

The existing mod-two affine covers have degrees eight and
sixty-four, and cannot supply degree $57$. More generally, put
$\Pi=\pi_1(P)\triangleleft G$, of index seven. An index-$57$
subgroup $H$ must satisfy $H\Pi=G$, since
$[G:H\Pi]$ divides both $7$ and $57$. Thus
$[\Pi:H\cap\Pi]=57$. The required cover entails an odd-index
subgroup of the fake-plane group; it is not produced by its
displayed mod-two abelian quotient.

To obtain the target complex surface by this route one still
needs an actual transitive $57$-sheeted action with the three
specified local cycle types and a proof that the stabilizer is
normally generated by the three fixed peripheral lifts. The
numerical conditions and the present finite-target exclusion
do not establish such an example.

\subsection{Order-three quotients and even local resolution lattices}

The order-seven calculation has an intrinsic parity obstruction: every
signature-zero resolution in that construction contains a $(-3)$-sphere.
A different possibility is an order-three action with three isolated fixed
points of type $\frac13(1,2)$ on a fake projective plane $P$. We restrict
attention to this local action type (compare \cite{KeumQuotients}).
The exceptional configuration over each singularity is of type $A_2$.

\begin{proposition}\label{prop:order-three-zero}
Let $G_3$ be the orbifold fundamental group of such a quotient, and let
$z_1,z_2,z_3$ generate the three local isotropy groups. For a transitive
permutation representation of degree $d$, let $f_i$ be the number of
fixed sheets of $z_i$ and put $f=\sum_i f_i$. The minimal resolution $V$
of the corresponding orbifold cover satisfies
\[
 e(V)=d+\frac{8f}{3},\qquad K_V^2=3d,\qquad
 \sigma(V)=\frac{3d-16f}{9}.
\]
In particular, signature zero implies $d=16t$, $f=3t$, and $e(V)=24t$
for an integer $t\ge1$. If $e(V)\le48$, the only possible data are
$(d;f_1,f_2,f_3)=(16;1,1,1)$ and $(32;2,2,2)$.
\end{proposition}
\begin{proof}
The smooth locus of $P/\langle z\rangle$ has Euler characteristic zero:
its threefold cover is $P$ minus three points. Over the $i$th singular
point there are $(d-f_i)/3$ smooth points and $f_i$ singular points of
 type $A_2$. Each resolved $A_2$ has Euler characteristic three. Adding
these contributions gives the formula for $e$. The quotient canonical
square is $9/3=3$; the cover is orbifold etale and the $A_2$ resolutions
are crepant. Thus $K_V^2=3d$. The signature formula follows from
$3\sigma=K^2-2e$. The fixed-point congruences $f_i\equiv d\pmod3$
and $3d=16f$ give the stated possibilities.
\end{proof}

Unlike the order-seven case, the exceptional lattice is even. This
removes the local odd-sphere obstruction but does not prove that the
resolved surface is spin. The canonical class must be divisible by two
in integral cohomology. If $H<G_3$ is the sheet stabilizer, van Kampen
identifies $\pi_1(V)$ with the quotient of $H$ by the normal closure of
all nontrivial local isotropy subgroups in $H$ (one for each fixed sheet,
up to the corresponding double-coset identification). Indeed the
resolution neighborhoods are simply connected and kill the lens-space
boundary groups. This is the group test to apply to a candidate
permutation representation. If the degree-sixteen candidate is simply
connected, its two Betti numbers $b_2^\pm$ are both eleven; for degree
thirty-two they are both twenty-three. Neither the existence of these
representations nor the triviality of the indicated quotient is asserted.

\subsection{A point-stabilizer obstruction for orbifold covering actions}
\label{sec:orbifold-stabilizer-obstruction}

The preceding order-three and order-seven numerical calculations
require actual transitive permutation actions.  A permutation
representation also gives a preliminary test for the fundamental
group of the resolution, before constructing a presentation for the
full covering lattice.  The test is especially useful when searching
for the degree-sixteen order-three candidate.

\begin{proposition}
\label{prop:orbifold-stabilizer-obstruction}
Let $G$ be the orbifold fundamental group of a complex orbifold
surface with isolated cyclic quotient singularities, with peripheral
subgroups $C_i=\langle z_i\rangle$.  Let
$\rho:G\to\mathfrak S_d$ be a transitive representation,
$H=\rho^{-1}(\Gamma_*)$ the stabilizer of a specified sheet, and
$\Gamma=\rho(G)$, $\Gamma_*\le\Gamma$ its point stabilizer.
Assume the associated orbifold covering surface has only cyclic
quotient singularities, and let $V$ be its minimal resolution.
For every $g\in G$ and $i$ put
$J_{g,i}=H\cap gC_i g^{-1}$ and let
$K=\langle\!\langle J_{g,i}:g\in G,\ i\rangle\!\rangle_H$.
Then
\[
 \pi_1(V)\cong H/K
 \quad\hbox{and}\quad
 \pi_1(V)\twoheadrightarrow
 \Gamma_*/\langle\!\langle\rho(J_{g,i}):g\in G,\ i\rangle\!\rangle_{\Gamma_*}.
\]
If every $C_i$ has odd order, and the sign character of the
permutation action is nontrivial on $\Gamma_*$, then
$\pi_1(V)$ has a quotient $\mathbb Z/2$.  In particular,
for $d\ge3$, full symmetric monodromy $\Gamma=\mathfrak S_d$
precludes simple connectivity of $V$.
\end{proposition}
\begin{proof}
Remove small orbifold neighborhoods of the singular points. The
resulting cover of the regular locus has fundamental group $H$.
Gluing the simply connected resolution plumbings along the lens-space
boundaries kills precisely the conjugates, inside $H$, of the local
isotropy subgroups; these are the nontrivial intersections
$H\cap gC_i g^{-1}$. Van Kampen yields the first isomorphism.
Since $\rho|_H$ maps onto $\Gamma_*$, the natural epimorphism onto
the indicated stabilizer quotient follows.
If the $C_i$ have odd order, all of their permutation images are
even. Thus the sign character vanishes on every $J_{g,i}$ and descends
to the quotient $H/K$. If it is nontrivial on $\Gamma_*$, this descended
character is nontrivial.  Finally the stabilizer in the natural
$\mathfrak S_d$ action is $\mathfrak S_{d-1}$, which has nontrivial
sign for $d\ge3$.
\end{proof}

For the degree-sixteen order-three numerical candidate in
Proposition~\ref{prop:order-three-zero}, the three local generators
have cycle type $1\cdot3^5$.  In any transitive permutation
representation each has exactly one fixed sheet.  The covering
stabilizer contains one corresponding order-three inertia subgroup
per singular point, up to conjugacy in $H$.  Therefore a necessary
condition for simple connectivity is that these three inertia
subgroups normally generate $H$.  At the level of the permutation
image, they must normally generate $\Gamma_*$; in particular the
image cannot be the full symmetric group $\mathfrak S_{16}$.
This necessary test is not sufficient: the kernel of $\rho|_H$ may
survive in $\pi_1(V)$ even when the stabilizer quotient is trivial.

The same argument applies to the order-seven covers, since their
local inertia elements also have odd order.  It does not apply
without modification to involution quotients: order-two local
inertia may map to odd permutations, and killing the local
subgroups can then eliminate the sign character.

\section{Marked complements and signature-zero constructions}\label{sec:spin-zero}

We first prove a conversion theorem for a pair of square-zero symplectic
tori with simply connected joint complement. Three Luttinger
surgeries on $\Sigma_2\times T^2$ give the intermediate configuration,
and the Akhmedov--Park block $Y_1(1,1)$ completes the construction.
The integral normal gluing determines the spin parity. We then apply
the conversion to the genus-nine fibration construction and to a
smaller marked configuration. The later subsections analyze the
limitations of related involution and quotient constructions.

Write
\[
 H=\begin{pmatrix}0&1\\1&0\end{pmatrix},
 \qquad I_{1,1}=\langle1\rangle\oplus\langle-1\rangle.
\]
All manifolds and diffeomorphisms are oriented.

\begin{theorem}
\label{thm:torus-pair-conversion}
Let $B$ be a closed connected spin symplectic four-manifold containing
disjoint square-zero symplectic tori $T_0,T$ with
\[
 \pi_1\bigl(B\setminus\nu(T_0\cup T)\bigr)=1.
\]
There is a construction, with normal gluing parameters
$(r,k,\ell,m)\in\mathbb Z^4$, of simply connected minimal symplectic
four-manifolds $W_{r,k,\ell,m}$ such that
\[
 \begin{gathered}
 e(W_{r,k,\ell,m})=e(B)+4,\qquad
 \sigma(W_{r,k,\ell,m})=\sigma(B),\\
 b_2^\pm(W_{r,k,\ell,m})=b_2^\pm(B)+2.
 \end{gathered}
\]
Each contains disjoint square-zero symplectic surfaces $T',S'$ of
genera one and two, with primitive classes and
\[
 \pi_1\bigl(W_{r,k,\ell,m}\setminus\nu(T'\cup S')\bigr)=1.
\]
The manifold $W_{r,k,\ell,m}$ is spin if and only if $k$ is even.
\end{theorem}

The four parameters describe normal-bundle identifications in
$H^1(\Sigma_2;\mathbb Z)$. The theorem determines their effect on
parity and on the retained complement; it does not distinguish
diffeomorphism types within either parity. Applied to the published
two-torus configuration of \cite{APS2023}, it gives both parities for
every odd $n\ge29$; see \cref{cor:independent-relative-geography}.
That construction starts from a genus-nine fibration and its multisection.

A smaller marked configuration gives the following range.

\begin{theorem}\label{thm:main}
For every odd integer $n\ge5$ and every $\varepsilon\in\{0,1\}$ there
is a simply connected minimal symplectic four-manifold $Z_n^\varepsilon$
with
\[
 e(Z_n^\varepsilon)=2n+2,\qquad \sigma(Z_n^\varepsilon)=0,
 \qquad
 Q_{Z_n^\varepsilon}\cong
 \begin{cases}
 nH,&\varepsilon=0,\\
 nI_{1,1},&\varepsilon=1.
 \end{cases}
\]
The manifold $Z_n^0$ is spin and homeomorphic to $\#_n(S^2\times S^2)$;
$Z_n^1$ is nonspin and homeomorphic to
$\#_n(\CP^2\#\overline{\CP}{}^2)$.
Each contains disjoint symplectic surfaces $T_n^\varepsilon,S_n^\varepsilon$
such that
\[
 g(T_n^\varepsilon)=1,\qquad g(S_n^\varepsilon)=2,\qquad
 (T_n^\varepsilon)^2=(S_n^\varepsilon)^2=0,
\]
\[
 \pi_1\bigl(Z_n^\varepsilon\setminus
       \nu(T_n^\varepsilon\cup S_n^\varepsilon)\bigr)=1.
\]
Both surface classes are primitive.
\end{theorem}

The square-zero torus also gives infinite families of irreducible
symplectic and nonsymplectic manifolds in each homeomorphism type;
see Corollary~\ref{cor:signature-zero-families}.
The proofs separate normal generation in a marked complement,
spin matching on the summing boundaries, and the meridian of a retained
parallel fiber.

The completing block and surgery conventions come from
\cite{ABP2008,AP2008,AP2010Odd}. The diagonal in
$\Sigma_2\times\Sigma_2$ occurs in the graph constructions of
\cite{APGokova2008,AHP2013}; the smaller configuration pairs it
with a square-$+2$ smoothing of coordinate tori in $T^4$.
A related pairing and its peripheral calculations appear in
\cite[Section~2]{Baykur2026}, which also obtains signature-zero
existence results. Here the relevant additional structure is the
retained torus--genus-two pair with simply connected joint exterior,
and the integral normal-gluing calculation. We do not claim that the
closed manifolds are new diffeomorphism types. Related homology
constructions are discussed in \cref{sec:homology-antecedents}.

\subsection{The completing block and its integral normal gluings}

\begin{lemma}\label{lem:Y1-completion}
Let $P$ be a group with elements $x,y,v$ such that
\[
 [y,v]=1,\qquad P/\langle\!\langle x\rangle\!\rangle_P=1.
\]
Suppose that $\iota:P\to G$ is a homomorphism and that $G$ is
normally generated by $\iota(P)$ and two elements $c,d$.
Using the same letters for the images of $x,y,v$, suppose that
\[
 \begin{gathered}
 x=[y^{-1},d^{-1}],\qquad y=[x^{-1},d],\\
 c=[d^{-1},v^{-1}],\qquad d=[c^{-1},v],\qquad [y,c]=1.
 \end{gathered}
\]
Then $G=1$.
\end{lemma}

\begin{proof}
The element $y$ commutes with $c$ and $v$, and hence with
$d=[c^{-1},v]$.  Therefore $x=[y^{-1},d^{-1}]=1$ and
$y=[x^{-1},d]=1$. Normal generation of $P$ by $x$ gives
$\iota(P)=1$.  In particular $v=1$, so $d=[c^{-1},1]=1$ and
$c=[1,1]=1$.  These elements and $\iota(P)$ normally generate $G$.
\end{proof}

The displayed relations are five of the relations for the
Akhmedov--Park block $Y=Y_1(1,1)$ in
\cite[Section~9, equation (16)]{AP2010Odd}, with
$(a_1,b_1,b_2)=(x,y,v)$.  They hold in the exterior of its coordinate
genus-two surface $S$.  The same passage gives normal generation of
that exterior by $a_1,b_1,a_2,b_2,c,d$, with meridian $[c,d]$.
The initial deduction $x=y=1$ is the argument in the proof of
\cite[Lemma 8]{AP2010Odd}.  We use its algebraic form to separate the
published $Y_1$ calculation from the geometry of the other summand.

\begin{proposition}\label[proposition]{prop:Y1-parity-completion}\label[proposition]{prop:Y1-completion-pair}
Let $X$ be a closed connected spin symplectic four-manifold containing
disjoint square-zero surfaces $F,T$, where $F$ is symplectic of genus
two and $T$ is a symplectic or Lagrangian torus. Fix a spin structure,
a normal framing of $F$, and a based oriented symplectic marking
$(x,y,u,v)$ for which $q_F(x)=q_F(y)=1$. Here $q_F$ is the
quadratic refinement induced by the chosen spin and normal framing,
with value one denoting nonbounding spin. Put
\[
 P=\pi_1(X\setminus\nu(F\cup T)),\qquad \mu=\mu_F.
\]
Suppose
\[
 [y,v]=1,\qquad P/\langle\!\langle x\rangle\!\rangle_P=1,
 \qquad [y]=0\quad\text{in }H_1(X\setminus\nu F;\mathbb F_2).
\]
For every $(k,\ell,m)\in\mathbb Z^3$, there is a symplectic sum
$Z_{k,\ell,m}=X\#_{F=S}Y_1(1,1)$ with based boundary identification
\[
 (a_1,b_1,a_2,b_2,\mu_S)\longmapsto
 (x,y\mu^k,u\mu^\ell,v\mu^m,\mu^{-1}).
\]
It is simply connected and minimal, has $e=e(X)+4$ and
$\sigma=\sigma(X)$, and is spin
if and only if $k$ is even. It retains the torus $T$ with its original
symplectic or Lagrangian type and a square-zero symplectic genus-two
surface $S'$ with
\[
 \pi_1(Z_{k,\ell,m}\setminus\nu(T\cup S'))=1.
\]
In particular both retained surface classes are primitive.
\end{proposition}

\begin{proof}
Write $Y=Y_1(1,1)$. Its four selected Luttinger slopes are
$a_1,b_1,c,d$, as in \cite[Section~9, equation~(15)]{AP2010Odd}.
Product spins with nonbounding restrictions to these longitudes extend
over all four unit surgeries. Thus the extending product spins have
$q_Y(a_1)=q_Y(b_1)=1$, while $q_Y(a_2),q_Y(b_2)$ are independent.
Choose the latter two to equal $q_F(u)+\bar\ell$ and
$q_F(v)+\bar m$, respectively. A normal gauge of degrees
$(0,k,\ell,m)$ realizes the displayed based identification. It can
be chosen constant on a disk containing the based connecting tree,
and it defines an admissible normal-bundle identification for the
symplectic sum. 

Choose a product neighborhood $N=\Sigma_2\times D$ in $Y$,
disjoint from its four surgery neighborhoods, and put two coordinate
fibers $S,S'$ in its interior.  The outer exterior
$E=Y\setminus\operatorname{int}N$ is the published fiber exterior,
up to a change of tubular radius.  Between $E$ and small disjoint
neighborhoods of $S,S'$ lies
\[
 \Sigma_2\times\bigl(D\setminus
              (\operatorname{int}D_S\cup
               \operatorname{int}D_{S'})\bigr).
\]
Use one collar arc to transport all the published based generators
to the summing boundary.  Their relations in $\pi_1(E)$ therefore
persist in the two-fiber exterior.  Product annuli identify their
surface generators with those on that boundary.  Choose the inner
meridian orientations and collar paths so that the pair-of-pants
relation reads
\[
 \mu_{\mathrm{out}}=[c,d]=\mu_S\mu_{S'}.
\]
The second fiber remains in the sum as the required symplectic
surface $S'$ of square zero, disjoint from $T$.

Set $\widetilde y=y\mu^k$ and $\widetilde v=v\mu^m$. Since the
meridian commutes with the surface subgroup,
$[\widetilde y,\widetilde v]=1$. The AP exterior relations give
\[
 x=[\widetilde y^{-1},d^{-1}],\qquad
 c=[d^{-1},\widetilde v^{-1}],\qquad
 d=[c^{-1},\widetilde v],\qquad [\widetilde y,c]=1.
\]
Thus $\widetilde y$ commutes with $d$ and $x=1$. Normal generation
then kills $P$, including $\mu$, and the remaining two displayed
relations kill $c,d$. In the two-fiber collar,
$[c,d]=\mu_S\mu_{S'}$, up to the fixed orientations, so the
remaining fiber meridian also vanishes. Van Kampen gives normal
generation by these groups and meridians, proving the joint-exterior
assertion. Filling both surfaces preserves simple connectivity. The relative
homology sequence implies primitivity.

If $k$ is even, the chosen quadratic values match after the normal
gauge, so the sum is spin. For odd $k$, consider all spin structures
on the two single-surface exteriors. Differences of spin structures
are first cohomology classes. Since $[y]=0$, every spin structure on
the $X$ exterior has the same framed $y$ value, namely one. On the
$Y$ exterior the relation $b_1=[a_1^{-1},d]$ likewise makes the
framed $b_1$ value equal to one for every spin structure. Its meridian
$[c,d]$ is also zero in first homology, so every spin structure has
bounding restriction to the normal circle. Any $X$ boundary spin
structure which could match must have the same bounding restriction.
For these spin structures, the normal gauge changes the framed
$b_1$ value by $\bar k$: a rotating oriented normal two-frame lifts
as a closed loop to its double spin cover precisely for even winding. The mismatch for odd $k$ cannot be absorbed
on either side. Thus no spin structure on the closed sum exists.

The two closed summands are spin and therefore minimal. Usher's
positive-genus symplectic-sum theorem \cite{Usher} proves minimality for every
normal gauge. Finally $e(Y)=\sigma(Y)=0$ gives the invariant formulas.
\end{proof}

\subsection{Converting a pair of tori}

\begin{proposition}
\label[proposition]{prop:torus-to-genus-two}
Let $B$ be a closed spin symplectic four-manifold containing disjoint
symplectic tori $T_0,T$ of square zero such that
\[
 \pi_1\bigl(B\setminus\nu(T_0\cup T)\bigr)=1.
\]
There is a closed spin symplectic four-manifold $X$ containing the
retained torus $T$ and a disjoint symplectic genus-two surface $F$ of
square zero, with
\[
 e(X)=e(B),\qquad \sigma(X)=\sigma(B).
\]
For a product normal framing of $F$ and a based oriented symplectic
basis $(x,y,u,v)$, its joint exterior satisfies
\[
 \begin{split}
 P&=\pi_1\bigl(X\setminus\nu(F\cup T)\bigr)
       \cong\mathbb Z\langle x\rangle,\\
 y&=u=v=\mu_F=\mu_T=1\quad\text{in }P,\qquad
 q_F(x)=q_F(y)=1.
 \end{split}
\]
Moreover,
\[
 \pi_1(X\setminus\nu F)\cong\pi_1(X)\cong\mathbb Z\langle x\rangle;
\]
in particular $[y]=0$ in $H_1(X\setminus\nu F;\mathbb F_2)$.
The manifold $X$ is minimal.
\end{proposition}

\begin{proof}
Give
\[
 R=\Sigma_2\times T^2
\]
the standard product curves $a_1,b_1,a_2,b_2$ on its first factor and
$c,d$ on its second.  Put $L=a_1\times c$.  Choose disjoint parallel
copies so that the following three product tori are pairwise disjoint
and disjoint from $L$:
\[
\begin{array}{c|c|c}
 &\text{torus}&\text{selected Luttinger slope}\\ \hline
 K_1&a_2\times c'&a_2\\
 K_2&b_2\times c''&b_2\\
 K_3&a_1'\times d&d .
\end{array}
\]
Here $c,c',c''$ are distinct parallel curves, and $a_1'$ is a parallel
of $a_1$.  All three surgeries have unit coefficient, say $-1$.
Let $R_*$ denote the resulting manifold.  Choose a point $q$ off all
second-factor curves and their narrow parallel strips, and set
$F=\Sigma_2\times\{q\}$.  Thus $F$ survives the surgeries and is
disjoint from $L$.

The torus $L$ can be made symplectic while the three surgery tori stay
Lagrangian and $F$ stays symplectic.  Indeed, add a sufficiently small
closed term $\epsilon\alpha\wedge\gamma$ to the product form, where
$\alpha$ is a closed first-factor one-form supported in the first handle,
$\alpha|_{a_1}>0$, and $\gamma$ is a closed second-factor one-form with
$\gamma|_c>0$ and $\gamma|_d=0$.  The added term restricts to zero
on every $K_i$ and on $F$, and is a positive area form on $L$.  Apply the
three Luttinger surgeries and then form
\[
 X=B\mathbin{\#}_{T_0=L}R_* .
\]
The torus $T$ and the surface $F$ survive, with the asserted
self-intersections.  Torus sum and Luttinger surgery give the stated
Euler characteristic and signature.

Write $E$ for the exterior in $R$ of $F,L,K_1,K_2,K_3$,
before any surgery. Since
$B\setminus\nu(T_0\cup T)$ is simply connected, van Kampen expresses
$P$ as the quotient of $\pi_1(E)$ obtained by killing the entire
boundary subgroup of $L$ and imposing the three Luttinger surgery
relations.  In particular, the product longitudes $a_1,c$ and the
meridian $\mu_L$ die.  The last equality allows us to restore the
\emph{original meridional filling} of $L$ for the group calculation,
while retaining the two relations $a_1=c=1$.  This restoration means
that the quotient map factors through that filling; it does not
reverse the geometric torus sum.

Consider a product torus
\[
 D_3=b_1\times c_*,
\]
where $c_*$ is another sufficiently close parallel of $c$.  It meets
$K_3$ once, misses $K_1,K_2$, and misses $F$.  Its punctured version
therefore expresses $\mu_{K_3}$, up to orientation and basepoint
conjugacy, as the commutator of its two factor loops.  Its $c_*$ loop
is conjugate to the already killed $c$ longitude: move its
first-factor basepoint in the first handle away from $a_1'$, and use
the narrow annulus between $c$ and $c_*$.  Both homotopies miss the
remaining deleted tori, and the annulus avoids $q$.  Consequently
$\mu_{K_3}=1$.  The unit surgery relation then kills the selected
longitude $d$.  We may now restore the original meridional filling
of $K_3$, retaining $d=1$.

Next choose
\[
 D_1=b_2^*\times d_*,
\]
where $b_2^*$ is disjoint and parallel to $b_2$ and $d_*$ is a small
parallel of $d$.  This torus meets $K_1$ once and misses $K_2$ and
$F$.  Its $d_*$ factor represents a conjugate of the killed $d$.
To see this without moving a homotopy through a surgery torus,
first move between the parallel $d$ curves at a first-factor point
in the first handle, and then move that point through
\[
 \Sigma_2\setminus(a_2\cup b_2).
\]
This complement is connected: $a_2,b_2$ are the standard intersecting
curves in one handle, whose regular neighborhood is a one-holed
torus.  Choose the endpoint on $b_2^*$ away from $a_2\cup b_2$.
The transport thus avoids both remaining surgery tori.  The
punctured-dual commutator gives $\mu_{K_1}=1$, and the unit surgery
relation gives $a_2=1$.  Restore the original filling of $K_1$.

Finally, a torus
\[
 D_2=a_2^*\times d_{**}
\]
meets the only remaining surgery torus $K_2$ once and misses $F$.
Its second factor is again a conjugate of $d$: after $K_1$ has been
filled, the required first-factor transport may be chosen in the
connected complement of $b_2$.  Hence $\mu_{K_2}=1$, the surgery
relation gives $b_2=1$, and the original filling of $K_2$ may also be
restored.

These arguments kill based meridians in the actual quotient group,
not merely in its abelianization.  After the restorations, $P$ is a
quotient of
\[
 \pi_1(R\setminus\nu F)
 =\pi_1(\Sigma_2)\times\pi_1(T^2\setminus D^2)
\]
with $a_1=a_2=b_2=c=d=1$.  Thus $P$ is cyclic, generated by the
remaining first-factor loop $b_1$, and $\mu_F=[c,d]=1$.
There is no additional power relation on $b_1$: the integral
first-factor cohomology class which evaluates to one on $b_1$ and
to zero on $a_1,a_2,b_2$ restricts to a homomorphism on $\pi_1(E)$
which vanishes on every meridian, both $L$ longitudes, and every
selected surgery slope.  It therefore extends to a homomorphism
$P\to\mathbb Z$ taking $b_1$ to one.  This proves
$P\cong\mathbb Z$.

Use the oriented marking
\[
 (x,y,u,v)=(b_1,a_1^{-1},a_2,b_2)
\]
on the product normal parallel of $F$.  The factor transports in
the restored product identify these based lifts with the above
classes; hence $y=u=v=1$.  The meridian $\mu_T$ is represented in
$B\setminus\nu(T_0\cup T)$, whose group is trivial, so $\mu_T=1$
in $P$.  Filling $\nu T$ quotients $P$ by the normal closure of this
meridian and therefore gives
$\pi_1(X\setminus\nu F)\cong P\cong\mathbb Z$.  Filling $F$ as
well gives $\pi_1(X)\cong\mathbb Z$, since $\mu_F=1$.

The spin choices can be made simultaneously with
this marking.  Choose the product spin structure with
\[
 q_{\Sigma_2}(a_1)=q_{\Sigma_2}(b_1)
 =q_{\Sigma_2}(a_2)=q_{\Sigma_2}(b_2)=1,
 \qquad q_{T^2}(d)=1.
\]
The remaining value $q_{T^2}(c)$ is free.  The selected slopes
$a_2,b_2,d$ have nonbounding spin, so this spin structure extends
over all three unit Luttinger surgeries.  For the torus sum, start with any oriented identification of $T_0$
and $L$. The chosen spins on both closed summands restrict to bounding
spins on their normal circles. A normal gauge corrects the difference
of their torus spin structures, because every class in
$H^1(T^2;\mathbb F_2)$ lifts to an integral normal degree.
This choice has no effect on the group argument: the simply connected
old joint exterior kills the entire $L$ boundary group for every
normal gauge. Thus $X$ is spin and its product framing near $F$
has $q_F(x)=q_F(y)=1$. In particular $X$ is minimal.
\end{proof}

\begin{proof}[Proof of \cref{thm:torus-pair-conversion}]
Apply \cref{prop:torus-to-genus-two}. Its marked configuration satisfies
the hypotheses of \cref{prop:Y1-parity-completion}, with the stronger
conclusions
\[
 \pi_1(X\setminus\nu(F\cup T))
 \cong\pi_1(X\setminus\nu F)\cong\mathbb Z\langle x\rangle,
 \qquad y=u=v=\mu_F=1.
\]
These conclusions also permit an arbitrary normal degree on the
first coordinate. Namely, use the identification
\[
 (a_1,b_1,a_2,b_2,\mu_S)\longmapsto
 (x\mu^r,y\mu^k,u\mu^\ell,v\mu^m,\mu^{-1})
\]
for any $(r,k,\ell,m)\in\mathbb Z^4$. Since $\mu=1$ already in the
old joint exterior, the additional $r$ does not change the group
calculation. The four surface generators from $Y_1(1,1)$ have images
$x,1,1,1$. Its relations give
\[
 x=[1,d^{-1}]=1,\qquad c=[d^{-1},1]=1,\qquad d=[c^{-1},1]=1.
\]
The two-fiber collar then kills the meridian of the retained $S'$.
The joint exterior, and hence the closed sum, are simply connected.
Write $T'=T$ for the retained torus.

The spin obstruction has a cohomological description. Fix as reference
the degree-zero spin-compatible gluing supplied by
\cref{prop:Y1-parity-completion}. Identify the
framed fiber cohomology groups by the reference surface map and use
the basis dual to $(a_1,b_1,a_2,b_2)$. The restrictions of differences
of spin structures on the two exteriors are
\[
 D_X=\langle a_1^*\rangle,\qquad
 D_Y=\langle a_2^*,b_2^*\rangle
 \quad\text{in }H^1(\Sigma_2;\mathbb F_2).
\]
The first equality follows from the computed cyclic exterior group.
For the second, $a_1,b_1$ are commutators in the $Y$ exterior, while
the two second-handle quadratic values are independent. The restrictions
of the closed-summand spins are bounding on the normal circles; because
the meridians vanish in first homology, the same holds for every
exterior spin structure. The normal-frame calculation in
\cref{prop:Y1-parity-completion} therefore gives
\[
 W_{r,k,\ell,m}\text{ is spin}
 \quad\Longleftrightarrow\quad
 \bar r\,a_1^*+\bar k\,b_1^*+\bar\ell\,a_2^*+\bar m\,b_2^*
 \in D_X+D_Y
 \quad\Longleftrightarrow\quad \bar k=0.
\]
Thus the obstruction space is one-dimensional: the first summand
absorbs $r$, the second absorbs $\ell,m$, and $k$ determines parity.

Both closed summands are spin and minimal, so every sum is minimal
by \cite{Usher}. The retained torus is symplectic throughout.
The relative homology sequence gives
\[
 H_2(W_{r,k,\ell,m};\mathbb Z)\longrightarrow
 H_2\bigl(W_{r,k,\ell,m},
 W_{r,k,\ell,m}\setminus\nu(T'\cup S');\mathbb Z\bigr)
 \cong\mathbb Z^2\longrightarrow0.
\]
Its two coordinates are intersection with the retained surfaces,
so both classes are primitive.
The torus conversion preserves $e$ and $\sigma$, and the final
genus-two sum adds four to $e$ and zero to $\sigma$.
The manifold $B$ is simply connected, since it is obtained by filling
its simply connected joint exterior. The formulas for $b_2^\pm$
therefore follow from those for $e$ and $\sigma$.
\end{proof}

\subsection{The genus-nine fibration construction}
\label{sec:aps-independent-seed}

The preceding conversion applies to a published construction of
Akhmedov--Park--Sakall\i.  Theorem~2 and its proof in
Sections~2--5 of \cite{APS2023} provide a closed spin symplectic
four-manifold $B$, homeomorphic to $\#_{27}(S^2\times S^2)$,
with two disjoint square-zero tori $T_0,T$ such that
\[
 \pi_1\bigl(B\setminus\nu(T_0\cup T)\bigr)=1.
\]
Both tori can be made symplectic for a common perturbation of the
symplectic form. These properties are established at the end of
Section~5 of \cite{APS2023}, using Lemma~3.
Since $B$ is spin, it is minimal.

The geometry begins with the genus-nine holomorphic fibration
$\Sigma_2\times\Sigma_2\to T^2$ of
Catanese--Corvaja--Zannier \cite[Theorem~3.5]{CCZ2020}, whose unique
singular fiber is irreducible with four nodes.  In \cite[Section~5]{APS2023},
a genus-nine sum is followed by a sum along the genus-six surface
obtained by completing a degree-four genus-two multisection.
The two retained tori lie in the second surgery block.  This supplies
the starting manifold for the torus-pair conversion without the diagonal and
square-two smoothing used in the smaller construction.

\begin{corollary}\label[corollary]{cor:independent-relative-geography}
For every odd integer $n\ge29$ and each $\varepsilon\in\{0,1\}$,
there is a simply connected minimal symplectic four-manifold
$V_n^\varepsilon$ containing disjoint symplectic surfaces $F_n,T_n$
of genera two and one, respectively, with
\[
 F_n^2=T_n^2=0,
 \qquad
 \pi_1\bigl(V_n^\varepsilon\setminus\nu(F_n\cup T_n)\bigr)=1.
\]
Their classes are primitive.  The manifold $V_n^0$ is spin and
homeomorphic to $\#_n(S^2\times S^2)$, whereas $V_n^1$ is nonspin
and homeomorphic to $n\CP^2\#n\overline{\CP}{}^2$.
\end{corollary}

\begin{proof}
Apply \cref{thm:torus-pair-conversion} to $(B,T_0,T)$.
The normal degrees $(0,\varepsilon,0,0)$ give $V_{29}^\varepsilon$ with the asserted
relative configuration.  Since $e(B)=56$ and $\sigma(B)=0$, the
conversion gives $e(V_{29}^\varepsilon)=60$ and
$\sigma(V_{29}^\varepsilon)=0$.  Simple connectivity and the
parity calculation therefore identify the forms as $29H$ and
$29\langle1\rangle\oplus29\langle-1\rangle$.

For the induction, apply \cref{prop:Y1-parity-completion} along
the retained genus-two surface in the spin member $V_{n-2}^0$.
Its exterior is simply connected.  Choose a symplectic basis for
its induced quadratic refinement whose first pair both have
value one.  The two gluings give both parities, increase the
Euler characteristic by four, and preserve the stated joint
complement property.  Primitivity follows from the relative
homology sequence, and Freedman's theorem gives the asserted
homeomorphism types.
\end{proof}

For each of these homeomorphism types, the retained torus also
allows application of \cite[Theorem~16]{AHP2013}, giving infinite
families of irreducible symplectic and irreducible nonsymplectic
smooth structures.  The present contribution is the relative
configuration and its conversion; the bound $n\ge29$ is not an
improvement of the existing existence bounds.

\subsection{A smaller product-surface configuration}

For \cref{thm:main} we pair the diagonal in
$\Sigma_2\times\Sigma_2$ with a smoothed coordinate-torus
surface. We use the symplectic-sum and Luttinger-surgery conventions of
\cite[Sections~2.4 and~3]{ABP2008}. The next construction supplies
the first summand of the genus-two completion.

\begin{theorem}\label{thm:own-spin-signature-zero}
There is a closed minimal spin symplectic four-manifold $X$ with
\[
 H_1(X;\mathbb Z)=0,\qquad e(X)=8,\qquad \sigma(X)=0,
 \qquad Q_X\cong 3H,
\]
where $H$ is the integral hyperbolic form.  In particular,
$b_2^+(X)=b_2^-(X)=3$, $c_1^2(X)=16$, and $\chi_h(X)=2$.
\end{theorem}

\begin{proof}
Let $B=\Sigma_2\times\Sigma_2$ with its product symplectic form.  Its diagonal
$\Delta$ is a symplectic genus-two surface with
$\Delta^2=\chi(\Sigma_2)=-2$.  Choose standard symplectic curves $a_i,b_i$ on
the first factor, and use $c_i,d_i$ for corresponding parallel curves on the
second factor, for $i=1,2$.  Every repeated curve symbol below allows a separate
small parallel translate.  In $B\setminus\Delta$ choose the six Lagrangian tori $L_1,\ldots,L_6$
in the first six rows of the following table.  The last column specifies a
closed torus meeting the indicated surgery torus once and missing every other
surgery torus.
\[
\begin{array}{c|c|c|c}
 &\text{Surgery torus}&\text{Surgery slope}&\text{Geometric dual}\\ \hline
 1&a_1\times c_2&a_1&b_1\times d_2\\
 2&b_1\times c_2&c_2&a_1\times d_2\\
 3&a_2\times c_1&a_2&b_2\times d_1\\
 4&a_2\times d_1&d_1&b_2\times c_1\\
 5&b_1\times d_1&b_1&a_1\times c_1\\
 6&b_2\times d_2&b_2&a_2\times c_2\\ \hline
 7&a\times c&a&b\times d\\
 8&b\times c&c&a\times d
\end{array}
\]
For rows 1 and 2, use distinct parallel $c_2$ curves; for rows 3 and 4, use
distinct parallel $a_2$ curves.  All other pairs have a disjoint factor.  The
first four tori miss $\Delta$ because their factor curves lie in different
handles.  In rows 5 and 6, choose the two factor curves to be disjoint parallel
curves under the identification of the factors.  Their product then misses
$\Delta$.  The same choices, with further parallel translates when necessary,
produce the six geometric duals in $B\setminus\Delta$.  For the duals in rows 5
and 6, take disjoint parallel $a_i,c_i$ curves.  Each dual meets precisely its
own surgery torus, once.  The geometric duals need not be disjoint from one
another.

Let $A=T^2\times T^2$, with standard symplectic factors generated by $a,b$ and
$c,d$.  Smooth the single positive intersection of its coordinate symplectic
tori to obtain a symplectic genus-two surface $C$ with $C^2=2$.  The surgery
tori and duals in rows 7 and 8 lie in $A\setminus C$.  To see this directly,
choose every factor circle away from the two coordinate basepoints and the
small smoothing region.  Distinct parallel $c$ curves separate the surgery
tori.  In each dual, choose its first-factor circle disjoint from the parallel
first-factor circle in the other surgery torus.  The dual then meets only its
own surgery torus, once.

Choose symplectic bases $(a,b,c,d)$ for $H_1(C;\mathbb Z)$ and
$(\alpha_1,\beta_1,\alpha_2,\beta_2)$ for
$H_1(\Delta;\mathbb Z)$.  Their images in ambient homology are respectively
the four coordinate classes of $A$ and
\[
 \alpha_i=a_i+c_i,\qquad \beta_i=b_i+d_i.
\]
Choose an orientation-preserving diffeomorphism $C\to\Delta$ inducing
\[
 (a,b,c,d)\longmapsto
 (\alpha_1,\beta_1,\beta_2,-\alpha_2)
 \quad\text{on }H_1.
\]
This map fixes the first handle and performs the standard symplectic
interchange on the second handle.  Since the normal Euler numbers are opposite,
it lifts to a fiber-reversing isomorphism of the normal circle bundles.  After
matching the surface areas, form the symplectic sum
\[
 X_0=B\mathbin{\#}_{\Delta=C}A.
\]
The eight surgery tori and their geometric duals survive in $X_0$.  Perform a
coefficient $+1$ or $-1$ Luttinger surgery on each torus, with the slope in the
table, to obtain $X$.  The following argument applies to every choice of these
eight signs.

Both summing surfaces are primitive: a coordinate factor torus pairs once with
$C$, and a coordinate factor genus-two surface pairs once with $\Delta$.
The homology sequence of a surface exterior therefore gives
\[
 H_1(A\setminus\nu C;\mathbb Z)\cong\mathbb Z^4,
 \qquad
 H_1(B\setminus\nu\Delta;\mathbb Z)\cong\mathbb Z^8,
\]
with the normal meridians equal to zero in homology.  The inclusion
$H_1(C;\mathbb Z)\to H_1(A;\mathbb Z)$ is an isomorphism.  Mayer--Vietoris
then identifies $H_1(X_0;\mathbb Z)$ with $H_1(B;\mathbb Z)$, and under this
identification
\[
 a=a_1+c_1,\qquad b=b_1+d_1,\qquad
 c=b_2+d_2,\qquad d=-a_2-c_2.
\]

Let $W$ be the complement of all eight surgery-torus neighborhoods in $X_0$.
The geometric duals make the intersection homomorphism
\[
 H_2(X_0;\mathbb Z)\longrightarrow\mathbb Z^8
\]
surjective.  The exact sequence of the pair consequently identifies
$H_1(W;\mathbb Z)$ with $H_1(X_0;\mathbb Z)=\mathbb Z^8$; in particular,
every surgery meridian is zero in this group.  The eight surgery slopes have
classes
\[
 a_1,\ c_2,\ a_2,\ d_1,\ b_1,\ b_2,\ a_1+c_1,\ b_2+d_2,
\]
which form an integral basis.  The Luttinger fillings therefore give
$H_1(X;\mathbb Z)=0$.

We next check that $X$ is spin.  Both $A$ and $B$ are spin.  The normal circle
bundle $p:E\to\Sigma_2$ has even Euler number.  On a normal fiber, with the
base tangent plane framed, an ambient-induced boundary spin structure is the
bounding spin structure.  Fiber reversal preserves this property.  Thus the
difference of the two boundary spin structures has zero restriction to the
fiber.  The mod-two Gysin sequence places this difference in
$p^*H^1(\Sigma_2;\mathbb F_2)$.  Since
\[
 H^1(A;\mathbb F_2)\longrightarrow H^1(C;\mathbb F_2)
\]
is an isomorphism, a change of spin structure on $A$ matches the two boundary
spin structures.  Hence $X_0$, and therefore $W$, is spin.

For a fixed gluing of $T^2\times D^2$ to a torus boundary, the extendible spin
structures form an affine hyperplane in $\operatorname{Spin}(T^3)$; its
direction is the kernel of evaluation on the filling meridian.  Thus each
Luttinger filling imposes one affine condition on
$\operatorname{Spin}(W)$.  Its meridian is $\mu_i\pm\lambda_i$, where $\mu_i$
is the old meridian and $\lambda_i$ the chosen Lagrangian longitude.  Changing
a spin structure on $W$ by $\eta\in H^1(W;\mathbb F_2)$ changes the $i$th
obstruction by
\[
 \eta(\mu_i\pm\lambda_i)=\eta(\lambda_i).
\]
The eight $\lambda_i$ form a basis modulo two, so the eight affine conditions
have a simultaneous solution.  This spin structure extends over all fillings,
and $X$ is spin.

Finally, symplectic sum and torus surgery give
\[
 e(X)=e(B)+e(A)-2e(\Sigma_2)=4+0+4=8,
 \qquad \sigma(X)=0.
\]
Together with $H_1(X;\mathbb Z)=0$, these yield $b_2^+=b_2^-=3$.
Poincar\'e duality and the universal coefficient theorem show that
$H_2(X;\mathbb Z)$ is torsion free.  Its even unimodular indefinite
intersection form is $3H$.  An even form contains no class of square $-1$,
so $X$ is minimal.  The remaining numerical identities follow from
$c_1^2=2e+3\sigma$ and $\chi_h=(e+\sigma)/4$.
\end{proof}

\subsubsection{A genus-two surface in the \texorpdfstring{$3H$}{3H} construction}

\begin{lemma}\label{lem:genus-two-in-three-H-seed}
The $3H$ construction of Theorem~\ref{thm:own-spin-signature-zero} can be
performed so that its resulting manifold $X$ contains a primitive symplectic
genus-two surface $F$ with $F^2=0$.  Moreover,
\[
 H_1(X\setminus\nu F;\mathbb Z)=0.
\]
\end{lemma}

\begin{proof}
Retain the notation $B=\Sigma_2\times\Sigma_2$, $A=T^4$, $\Delta\subset B$,
and $C\subset A$ from the construction.  In $B$, choose a product torus
$F_B=a_1\times d_1$ meeting $\Delta$ once.  Orient it so that this
intersection is positive.  Its positive handle basis is $(a_1,d_1^{-1})$.  It has square zero and can be chosen disjoint
from all six surgery tori.  For the torus $a_1\times c_2$, use a distinct
parallel first-factor $a_1$ curve; for $b_1\times d_1$, use a distinct
parallel second-factor $d_1$ curve.  The other four tori have a disjoint
factor because their relevant curves lie in different handles.

Initially $F_B$ is Lagrangian.  We make it symplectic by a perturbation
supported away from the six surgery neighborhoods.  Choose a closed two-form
$\eta$ representing $\operatorname{PD}[\Delta]$, supported in a small normal
neighborhood of $\Delta$ disjoint from those neighborhoods.  Then
$\int_{F_B}\eta=1$.  Let $\rho$ be a positive area form of total area one
on the oriented $F_B$.  Since $\rho-\eta|_{F_B}$ has integral zero, it is
$d\alpha$ for a one-form $\alpha$ on $F_B$.  Extend $\alpha$ to a one-form
$\widetilde\alpha$ supported in a neighborhood of $F_B$ disjoint from the
surgery neighborhoods.  For sufficiently small $t>0$,
\[
 \omega_t=\omega_B+t\bigl(\eta+d\widetilde\alpha\bigr)
\]
is symplectic, remains positive on $\Delta$, and restricts to $t\rho$ on
$F_B$.  The six surgery tori retain their original Lagrangian neighborhoods.
The two symplectic surfaces $F_B$ and $\Delta$ meet positively once; use the
standard local symplectic adjustment to make the intersection orthogonal.

In $A$, use coordinates $(x_a,x_b,x_c,x_d)$ modulo one and the product form
$dx_a\wedge dx_b+dx_c\wedge dx_d$.  The two coordinate symplectic tori whose
intersection is smoothed to form $C$ are
\[
 T_{ab}=\{x_c=c_0,\ x_d=d_C\},\qquad
 T_{cd}=\{x_a=a_0,\ x_b=b_0\}.
\]
Choose a point $q_F=(c_F,d_F)$ different from
$q_C=(c_0,d_C)$, with $d_F$ distinct from $d_C$ and the two constant
$x_d$ levels of the surgery tori $a\times c$ and $b\times c$.
Take the shifted coordinate torus
\[
 F_A=T^2_{ab}\times\{q_F\},
 \qquad F_A(s,t)=(s,t,c_F,d_F).
\]
Its pulled-back symplectic form is $ds\wedge dt$, and its product normal
bundle is trivial.  It misses $T_{ab}$ and both surgery tori, and meets
$T_{cd}$ at precisely
\[
 (a_0,b_0,c_F,d_F),
\]
with positive sign.  This point lies away from the coordinate intersection.
Choose the smoothing ball sufficiently small; then $F_A$ misses that ball
and meets $C$ positively once.  For the later based comparisons, $q_C,q_F$
and a nearby parallel point $q_F'$ may all be chosen in one open $d$ strip
avoiding the two surgery levels.

Choose the surface gluing to match the two marked intersection points and
the normal-bundle gluing to be constant in their local product coordinates.
Such choices can be made without changing the specified action on first
homology.  In the symplectic sum, the punctured tori $F_B$ and $F_A$ join to
a symplectic surface
\[
 F=F_B\mathbin{\#}F_A.
\]
It has genus two.  The constant local gluing identifies their relative
normal framings, so
\[
 F^2=F_B^2+F_A^2=0.
\]
All eight Luttinger surgeries are disjoint from this surface.  Thus $F$
survives as a symplectic genus-two square-zero surface in $X$.

The manifold $X$ is spin and $H_1(X;\mathbb Z)=0$, so its integral second
cohomology is torsion free and its symplectic canonical class is $K_X=2k$
for some $k\in H^2(X;\mathbb Z)$.  Adjunction gives
\[
 2=2g(F)-2=F^2+K_X\cdot F=2k\cdot F.
\]
Hence $k\cdot F=1$ and $[F]$ is primitive.  In the exact sequence of the
surface exterior, the intersection map
$H_2(X;\mathbb Z)\to H_0(F;\mathbb Z)=\mathbb Z$ is therefore onto.
Consequently
$H_1(X\setminus\nu F;\mathbb Z)\cong H_1(X;\mathbb Z)=0$.
\end{proof}

\subsection{Peripheral curves and normal generation}

\begin{proposition}\label{prop:marked-partner}
The construction of Theorem~\ref{thm:own-spin-signature-zero} can be
performed with disjoint embedded surfaces $F,T\subset X$, where $F$ is
symplectic of genus two, $T$ is a Lagrangian torus, and
\[
 F^2=T^2=0.
\]
The class $[F]$ is primitive and $H_1(X\setminus\nu F;\mathbb Z)=0$.
One can choose a product normal framing of $F$ and a common based lift
$(x,y,u,v)$ of an oriented symplectic surface basis such that, for
\[
 P=\pi_1\bigl(X\setminus\nu(F\cup T)\bigr),
\]
we have
\[
 [y,v]=1,\qquad P/\langle\!\langle x\rangle\!\rangle_P=1.
\]
The quadratic refinement induced on $F$ by the spin structure of $X$
and this normal framing satisfies
\[
 q_F(x)=q_F(y)=1.
\]
\end{proposition}

Retain $L_1,\ldots,L_6$ and their selected slopes
from the table in Theorem~\ref{thm:own-spin-signature-zero}.  Repeated
curve symbols denote independent parallel translates: the $c_2$ curves
of $L_1,L_2$ are distinct, as are the $a_2$ curves of $L_3,L_4$.

In $A=T^2_{ab}\times T^2_{cd}$, let $C$ be the positive smoothing of
\[
 H=T^2_{ab}\times\{q_C\},\qquad V=\{p\}\times T^2_{cd},
\]
where $p=(a_0,b_0)$.  The two $A$-side surgery tori are
\[
 L_7=S^1_a\times\{b_7\}\times S^1_c\times\{d_7\},\qquad
 L_8=\{a_8\}\times S^1_b\times S^1_c\times\{d_8\},
\]
with slopes $a$ and $c$.  Use the surfaces and relative symplectic
perturbation of Lemma~\ref{lem:genus-two-in-three-H-seed}:
\[
 F_B=a_1^F\times d_1^F,\qquad
 F_A=T^2_{ab}\times\{q_F\}.
\]
The positive handle basis on $F_B$ is $(a_1^F,(d_1^F)^{-1})$.
Its first curve is distinct from that of $L_1$; its second curve is
distinct from those of $L_4,L_5$.  Choose $q_C,q_F$ and a nearby parallel
point $q_F'$ in the same open $d$ strip avoiding $d_7,d_8$.  Both
surfaces have square zero, miss the surgery tori, and meet their respective
summing surfaces positively once.  Fix the vertical $d$ circle on the
$V$ handle of $C$ at $c=c_D$, where $c_D$ is distinct from the $c$
coordinates of $q_F$ and $q_C$; choose its normal first-factor push-off
to miss both first-factor surgery curves.

Choose also an additional product torus
\[
 T=a_1^T\times c_2^T
\]
parallel to $L_1$, outside its surgery neighborhood.  Its first circle
is distinct from the first circles of $F_B,F_B',L_1$ and from the
chosen first-factor push-off representing the selected $L_1$ longitude.
Its second circle is distinct from those of $L_1,L_2$.  Make all these
parallel choices before fixing the disjoint tubular neighborhoods.
The two factors lie in different handles, so $T$ misses $\Delta$.
It misses $F_B$ by its second factor, and every surgery torus by a distinct
parallel factor or a different handle.  The perturbation near $\Delta$
and $F_B$ can be supported away from $T$.  Thus $T$ remains Lagrangian
and retains its product normal framing throughout the construction.

\begin{lemma}\label{lem:B-annular-based-comparison}
The configurations and normal collars can be chosen so that, in the joint
exterior of $\Delta,F_B,T,L_1,\ldots,L_6$, a punctured normal parallel
$F_B'$ has based generators $x,y$ and a based diagonal boundary lift
$\beta$ satisfying
\[
 [x,y]=\mu_\Delta^{\pm1},\qquad [y,\beta]=1.
\]
Here $x$ is the pushed first-factor $a_1$ generator, $y$ is the inverse
of the pushed second-factor $d_1$ generator, and the free projection of $\beta$ to
$\Delta$ is its first-handle $b_1$ curve.  The lift $\beta$ also lies,
up to the specified transport, on a Lagrangian boundary parallel of $L_5$.
\end{lemma}

\begin{proof}
Use annular coordinates $(\theta,r)$ around the $b_1/d_1$ curve.  Put
$L_5$ at radial levels $(s_0,t_0)$ in the two factors and choose
\[
 s_0<r_U=s_0+\eta<t_0<r_F<r'.
\]
Let the second curves of $F_B,F_B'$ have radii $r_F,r'$, respectively.
Let their first $a_1$ curves cross this annulus at angles
$\theta_F,\theta_F+\epsilon$.  The first curve of $L_1$ is a further
parallel translate, distinct from both.  The second $d_1$ curve of $L_4$
has a radius $r_4$ distinct from $t_0,r_F,r'$.  These are compatible
with all the disjointness choices for the six surgery tori.

The torus
\[
 U=b_1(r_U)\times d_1(t_0)
\]
is the near-diagonal Lagrangian boundary parallel of $L_5$.  Its
simultaneous angular loop is a genuine normal push-off of the diagonal
circle $r=t_0$: keep the second radial coordinate equal to $t_0$ and
move the first from just below $t_0$ to $r_U$.  The interpolation stays
strictly above $s_0$ and hence misses $L_5$; it misses $F_B$ because its
second radius is $t_0\ne r_F$.  Both factors lie in the first handle,
so the other five surgery tori are absent from this annular region.

The actual normal parallel
$F_B'=a_1'\times d_1(r')$ is disjoint from $L_5$, since $r'\ne t_0$.
It is obtained from $F_B$ by a small product-normal push that stays on
the side $r>t_0$.  Let
$z=(r_U,\theta_F+\epsilon)$ be the first-factor point.  The annulus
\[
 \{z\}\times\{d_1(r):t_0\leq r\leq r'\}
\]
identifies the $d_1$ generator on $F_B'$ with the $d_1$ longitude on $U$.
It misses the diagonal because $r>r_U$, misses $L_5$ because
$r_U\ne s_0$, and misses $F_B$ because its first angular coordinate is
$\theta_F+\epsilon\ne\theta_F$.  The other surgery tori are again in
other handle products.  These annuli and the triangle below lie in the
first-handle product, so they also miss $T$.  Use this annulus as the
based transport.

The parallel $F_B'$ meets $\Delta$ once.  Delete a small disk about this
intersection and take its usual punctured-torus generators.  At a synchronized
basepoint, the naive first-factor cycle would pass through the puncture;
represent $x$ instead by moving the second angle slightly, traversing the
first $a_1'$ circle, and returning.  This is the standard punctured-torus
generator.  Set $y$ equal to the inverse of the second-factor generator,
as prescribed by the orientation of $F_B$.  Its boundary relation is
$[x,y]=\mu_\Delta^{\pm1}$, with a
conjugate meridian if a different boundary whisker is used.

The annular transport agrees with the peripheral whisker
from this punctured parallel.  At the fixed angle $\theta_F+\epsilon$,
compare the path toward its diagonal puncture, followed by a diagonal-boundary
radial path, with the path keeping the first radius $r_U$ and moving the
second from $r'$ to $t_0$.  They bound a triangle in $r_1<r_2$ with
$r_1\geq r_U>s_0$.  This triangle misses $L_5$, the diagonal, and $F_B$;
the last assertion uses the fixed first angle different from $\theta_F$.
Thus the simultaneous loop on $U$ is the indicated based peripheral lift
$\beta$.  On $U$, it commutes with the second-factor longitude.  The
transport annulus therefore gives $[y,\beta]=1$ at the common basepoint.
\end{proof}

\begin{lemma}\label{lem:A-based-horizontal-comparison}
Choose a parallel $F_A'=T^2_{ab}\times\{q_F'\}$ close to $F_A$, with
$q_C,q_F,q_F'$ in the same open strip avoiding $d_7,d_8$.  The $b$ generator
of $F_A'\setminus\nu C$ equals a horizontal $b$ boundary lift of $C$,
with common based connecting paths in the joint exterior of $C,F_A,L_7,L_8$.
The paths and normal phases are compatible with a constant product collar at
$F_A'\cap C$.
\end{lemma}

\begin{proof}
Choose a first-factor point $w=(a_*,b_*)$, with $a_*$ different from
$a_0,a_8$ and outside the first-factor projection of the smoothing ball.
Choose an arc $\rho$ from a small normal point $p_\delta$ of $p$ to $w$,
missing $p$, and an arc $\tau$ from $q_F'$ to a small normal point of
$q_C$, staying in the strip and missing $q_F,q_C$.  The annulus
$b_w\times\tau$ identifies the two horizontal $b$ circles.  It misses
$V$ because $a_*\ne a_0$, misses $H,F_A$ because $\tau$ avoids their
second-factor points, and misses both surgery tori because the strip avoids
their $d$ levels.  The rectangle $\rho\times\tau$ compares the two
connecting paths, starting at $(p_\delta,q_F')$.

The remaining smoothing corner can be treated explicitly.  Write its local
equation as $zw=s>0$.  For small $\kappa>0$, put
$\theta=\arg(s+i\kappa)$ and take the small portions of $\rho,\tau$ in
the positive $z$ ray and the $w$ ray of angle $\theta$.  Their product
quadrant is disjoint from $zw=s$.  The arc $zw=s+i\kappa$ is a small
normal push-off of the smoothing arc and is homotopic, relative endpoints,
to the rectangular corner inside this contractible quadrant.  Join it to
the product normal push-offs on the two unchanged branches.  The whole modified vertical-then-horizontal connector is therefore
actual $C$-boundary transport; the inner rectangular corner itself need
not lie on the boundary.
Put $z_A=(p_\delta,q_F')$ and let $\Lambda$ denote
the complete modified boundary connector from $z_A$ to $(w,q_C^\delta)$.
The rectangle and corner homotopy give
\[
 \Lambda\simeq(p_\delta\times\tau)\cdot\rho_{q_C^\delta}
 \simeq\rho_{q_F'}\cdot(w\times\tau).
\]
Consequently
\[
 b_A=\rho_{q_F'}b_w(q_F')\rho_{q_F'}^{-1}
     =\Lambda b_w(q_C^\delta)\Lambda^{-1}=b_C.
\]
These are equal based loops, with the displayed connecting paths.  The marked point lies on the unchanged $V$
branch, away from this corner, so its constant product collar is preserved.
Normal phase choices on the connecting tree introduce no twist on a closed
handle generator.
\end{proof}

\paragraph{The marked surface sum.}
Choose the original surface gluing $C\to\Delta$ to send the oriented
cut pair $(b,d)$ to $(\beta_1,-\alpha_2)$, where $\beta_1$ is the
first-handle circle in Lemma~\ref{lem:B-annular-based-comparison} and
$\alpha_2$ is a standard first generator in the second handle of
$\Delta$.  Include the specified $b$ connecting path and the marked
intersection disks in the gluing data.  Such a map exists by cutting the
two genus-two surfaces along these disjoint nonseparating curves and
identifying the resulting marked four-holed spheres.  Its homological action
necessarily satisfies
\[
 a\equiv\alpha_1,\qquad c\equiv\beta_2
 \pmod{\langle\beta_1,\alpha_2\rangle}.
\]
This is all that the eight-slope homology calculation requires.

Lift this map to a fiber-reversing normal-bundle isomorphism.  Its phase may
be prescribed to be constant on the marked disk and to carry the precise
horizontal $b$ lift of Lemma~\ref{lem:A-based-horizontal-comparison} to
$\beta$.  Indeed, fix a disk $D_C$ containing both nearby marked intersections
and a common connecting tree. An initial lift takes $b_C$ to
$\beta\mu_\Delta^k$ in the boundary group. A gauge transformation equal
to $1$ on $D_C$ realizes any class in
$H^1(C,D_C;\Z)\cong H^1(C;\Z)$, so its degree on $b$ can cancel $k$.
The $F,F'$ necks and their common whisker remain fixed. Powers of
$\mu_\Delta$ on the other boundary generators are immaterial after that
meridian is killed. Match the marked normal parallels as well.  The sum contains
\[
 F=F_B\mathbin{\#}F_A,
 \qquad g(F)=2,\qquad F^2=0.
\]
The locally constant normal gluing gives the product normal framing on each
punctured torus.  All eight surgeries miss $F$ and $T$.  The homology and spin
arguments of Theorem~\ref{thm:own-spin-signature-zero} therefore apply
to this marked construction.  In the joint exterior of $F,T$, choose the
based surface generators
\[
 (x,y,u,v),
\]
where $(x,y)=(a_F,d_F^{-1})$ is the oriented handle basis of the
punctured $F_B'$, and $(u,v)$ is the $a,b$ handle basis of the punctured
$F_A'$.  The two based lemmas give
\[
 [x,y]=\mu_\Delta^{\pm1},\qquad [y,v]=1.
\]

\begin{proof}[Proof of Proposition~\ref{prop:marked-partner}]
The surface assertions and the primitivity of $F$ follow from
Lemma~\ref{lem:genus-two-in-three-H-seed}; the placement above gives
the disjoint Lagrangian torus $T$.  The based comparisons give
$[y,v]=1$ in $P$.  We check the induced spin structure before proving
normal generation.

Let $X_0$ be the sum before its eight surgeries and put
$W=X_0\setminus\nu(L_1\cup\cdots\cup L_8)$.
The geometric duals give an isomorphism
$H^1(X_0;\mathbb F_2)\to H^1(W;\mathbb F_2)$.  Since $X_0$ is spin,
every spin structure on $W$ extends over $X_0$: one extension exists, and
this isomorphism identifies all affine differences.  Primitivity of the
diagonal similarly gives an isomorphism
$H^1(B;\mathbb F_2)\to H^1(B\setminus\nu\Delta;\mathbb F_2)$,
so every spin structure on that exterior extends over $B$.  Therefore the
restriction of the spin structure on $X$ can be computed from a
product spin structure on $B$.

For a product-framed
coefficient $\pm1$ Luttinger surgery, the extending spin structures have
nonbounding restriction on the selected factor circle, or quadratic value
$q=1$.  One way to see the convention is to use the product framing of the
boundary three-torus.  The old meridian has bounding spin holonomy.  The
new meridian is $\mu\pm\lambda$, so it has bounding holonomy exactly when
the selected longitude $\lambda$ has nonbounding holonomy.

The product spin structure on the $B$ piece therefore has $q(a_1)=q(d_1)=1$,
because these are the slopes of $L_1,L_4$.  The product normal framing of
$F_B$ gives
\[
 q_F(x)=q_F(y)=1.
\]
This comparison takes place in the original product spin structure on
parallel factor curves; it does not require transporting an annulus through
the surgery exterior.  Reversing the orientation of $F_B$ and its normal
frame does not change these mod-two values.

Put
\[
 Q=P/\langle\!\langle x\rangle\!\rangle_P.
\]
We prove that $Q=1$.  All vanishing statements
below concern images in $Q$ of the relevant complement groups.  A filling
map has kernel normally generated by the meridian of the surface or torus
being filled.  Once that meridian is trivial, the homomorphism to $Q$
therefore factors through the filling.  We use these factorizations only
after proving the required meridian vanishing.

Since $x=1$, the relation $[x,y]=\mu_\Delta^{\pm1}$ gives
$\mu_\Delta=1$.  The original sum identifies $\mu_C$ with
$\mu_\Delta^{-1}$, so $\mu_C=1$ as well.  We may consequently fill
$\Delta$ and $C$ in the two group images, while keeping $F_B,F_A,T$
and the surgery tori deleted.  The punctured first generator $x$ now
becomes the ordinary first-factor loop $a_1'$ on the parallel $F_B'$.
Thus $a_1'=1$.  We do not assume that its second generator $d_1'$ is
trivial.

First use the punctured geometric duals
\[
 D_2=a_1'\times d_2^*,\qquad
 D_5=a_1'\times c_1^*.
\]
Here the starred circles are suitable independent parallel translates.
Both duals miss $F_B,T$ and every surgery torus except their own.
The first-factor loop on either dual is freely homotopic to the killed
$a_1'$ loop.  Indeed, its stationary second point can move through the
complement of $c_2(L_2)$ and $d_1(L_5)$; these curves lie in different
handles and have connected complement.  These are the only surgery
curves that this transport can meet.  The fixed first circle $a_1'$
is distinct from the parallel first circles of $F_B,L_1,T$, and the
remaining first-factor surgery circles lie in the other handle.
The boundary commutator of each punctured dual is therefore trivial.
Hence $\mu_2=\mu_5=1$, and the unit-coefficient filling relations give
\[
 c_2(L_2)=1,\qquad b_1(U)=1.
\]
We can now fill $L_2,L_5$ at the level of the $B$ group image.  The
second equality uses the boundary parallel $U$ chosen above, whose
first longitude is the selected $L_5$ longitude.

Next take
\[
 D_6=a_2(L_3)\times c_2(L_2).
\]
The notation $a_2(L_3)$ here specifies the actual factor circle used
for the selected $L_3$ longitude; its image need not yet be trivial.
It is distinct from the parallel first circle of $L_4$, and the
second circle $c_2(L_2)$ is distinct from those of $L_1,T$.  Thus
$D_6$ misses the remaining deleted surfaces and surgery tori except
$L_6$, which it meets once.  Its second-factor loop is freely homotopic
to the killed $c_2(L_2)$ longitude: after filling $L_2,L_5$, its
stationary first point need only avoid $b_2(L_6)$.  That nonseparating
circle has connected complement.  The fixed second circle is in the
other handle from the second factors of $F_B,L_3,L_4$, and is disjoint
from the parallel second factors of $L_1,T$.  The punctured-dual
commutator gives $\mu_6=1$, so the selected longitude $b_2(L_6)$
vanishes.  Fill $L_6$ in the group image.

Now use
\[
 D_3=b_2^*\times d_1',
\]
where $b_2^*$ represents the just-killed $L_6$ longitude and $d_1'$
is the actual second circle of $F_B'$.  Since $L_6$ has been filled,
the first circle may be adjusted by a small parallel isotopy with
its stationary second point in the second handle.  The dual meets
$L_3$ once, misses $L_4$ because $d_1'$ is a distinct parallel of
its second circle, and misses $F_B,L_1,T$ by its first factor.
To transport the killed $b_2$ longitude to this dual, move its
stationary second point in
\[
 \Sigma_2\setminus\bigl(c_1(L_3)\cup d_1(L_4)\bigr).
\]
This complement is connected: the two displayed circles form a
standard transverse pair in the first handle, and a regular
neighborhood of their union is a once-punctured torus with connected
complement in $\Sigma_2$.  Choose the endpoints away from both
circles.  This transport avoids precisely the two remaining surgery
tori whose first circles meet $b_2^*$; it also misses $F_B,L_1,T$,
whose first circles lie in the first handle.  Thus the first factor
of the punctured-dual commutator is trivial, even though $d_1'$
has not yet been killed.  We obtain $\mu_3=1$, followed by
$a_2(L_3)=1$, and can fill $L_3$.

The remaining deleted tori on the $B$ side are
$L_1,L_4,T$, in addition to $F_B$.  The second-handle diagonal
generator $\alpha_2$ is trivial.  Its two factor loops are freely
conjugate to the killed $a_2(L_3)$ and $c_2(L_2)$ loops.  For the
first comparison, the actual $a_2(L_3)$ circle is distinct from
the first circle of $L_4$ and lies in the other handle from the
first circles of $L_1,T,F_B$.  For the second, the actual
$c_2(L_2)$ circle is distinct from the second circles of $L_1,T$
and lies in the other handle from those of $L_4,F_B$.  Their
stationary-point transport annuli therefore miss all remaining
deleted tori.  The local diagonal comparison itself lies in the
second-handle product, which meets none of these tori or $F_B$.
The prescribed original gluing consequently kills the $A$-side
$d$ generator.  No vanishing of $b_A$ is needed here.

Use the transverse $d$ circle at $c=c_D\ne c_F$ chosen for the
vertical $C$ generator.  After $\mu_C=1$, its normal first-factor
push-off is the ordinary product circle and is trivial in $Q$.
The geometric dual $b\times d$ of $L_7$ misses $F_A$; choose its
first circle to be a parallel distinct from that of $L_8$.  Its
$d$ loop is freely transported from the killed one by moving the
stationary first point in the complement of the first-factor
$a$ and $b$ surgery circles.  These circles meet once, and their
complement in the first torus is a disk.  The second circle stays
at $c_D\ne c_F$, so this transport also misses $F_A$.  The
$d$ factor alone makes the punctured-dual commutator trivial.
Thus $\mu_7=1$, and the selected $a$ longitude vanishes.  Fill
$L_7$.

The same argument applies to the dual $a\times d$ of $L_8$.
Now the stationary first point of the killed $d$ loop need only
avoid the nonseparating first $b$ surgery circle.  The dual misses
$F_A$, and its punctured-dual commutator is again trivial.  Hence
$\mu_8=1$, and the actual selected $c$ longitude of $L_8$ vanishes.
Fill $L_8$.

In $A\setminus\nu F_A$, take the just-killed $L_8$ longitude as
the $c$ circle and the already killed transverse circle at $c=c_D$
as the $d$ circle.  They intersect once and give a free basis of
the punctured second torus $T^2_{cd}\setminus\{q_F\}$.
Consequently its boundary relation gives
\[
 \mu_F=[c,d]^{\pm1}=1.
\]
The meridians on the $F_A$ and $F_B$ pieces are conjugate meridians
of the connected surface $F$.  Both pieces can therefore be filled
in the quotient group, while $T$ remains deleted.

Only $L_1,L_4,T$ are now deleted on the $B$ side.  We first kill
the selected longitude of $L_1$, using $a_1'=1$.  Represent this
longitude by a first-factor parallel $a_1^\lambda$ distinct from
the first circles of $L_1,T$, with its stationary second point
on the $L_1$ $c_2$ circle.  Move the second point of $a_1'$ into
the first handle, away from both $c_2$ circles; there slide the
first circle through its parallel annulus to $a_1^\lambda$;
then return the second point to the longitude's position.
During the middle step the second point is outside both torus
factors, and during the other steps the fixed first circle is
disjoint from the first factors of $L_1,T$.  All these first
circles lie in the first handle, whereas $L_4$ has its first
circle in the second handle.  These homotopies avoid all three
remaining tori.  Thus the selected longitude of $L_1$ is trivial;
its unit-coefficient filling relation gives $\mu_1=1$.
Fill the original $L_1$ neighborhood, keeping $T$ deleted.

The product torus
\[
 D=b_1(U)\times d_2^*
\]
is now a once-punctured geometric dual of $T$: its old intersection
with $L_1$ has been filled.  It misses $L_4$ by its first factor.
Its $b_1$ cycle is freely homotopic to the killed first longitude
of $U$, by moving the stationary second point through the connected
complement of $c_2^T$.  The boundary commutator is trivial, so
$\mu_T=1$.  Fill $T$ in the group image.

Only $L_4$ remains removed from $B$.  Its punctured dual uses the
killed $b_2(L_6)$ direction and a transverse $c_1$ circle.  The
$b_2$ factor is freely transported while its stationary second
point avoids the nonseparating circle $d_1(L_4)$.  Hence
$\mu_4=1$.  The selected $d_1$ longitude of $L_4$ is now trivial,
and $L_4$ can be filled.

All deleted surfaces and tori on the $B$ side have now been filled
in the group image.  The second longitude of $U$ is freely
homotopic to the killed $d_1(L_4)$ longitude, while its first
longitude was killed at $L_5$.  Thus $\beta=1$, and the exact
based comparison across the original sum gives $b_A=1$.
The other three coordinate generators $a,c,d$ of $A$ have already
been killed.  The image of $\pi_1(A)$ is therefore trivial.
Since $\mu_C=1$, the entire original $C$-boundary subgroup,
and hence the corresponding diagonal subgroup on the $B$ side,
is trivial.  The first-factor group of $B$ is already trivial,
generated by the killed $a_1,b_1,a_2,b_2$.  Projection of the
diagonal subgroup onto the second factor is surjective, so its
vanishing kills the remaining second-factor generators.

This accounts for every generator of the complements.  The kernels
of the maps obtained by filling the deleted surfaces and tori are
normally generated by their meridians, all of which have been
killed, and the ambient $A$- and $B$-factor groups have trivial
images.  Van Kampen introduces no further generators at a torus
filling, since its boundary maps onto the fundamental group of the
filling torus neighborhood.  Hence $Q=1$, proving
$P/\langle\!\langle x\rangle\!\rangle_P=1$.
\end{proof}

\subsection{Completion of the odd-rank construction}

\begin{proof}
Apply Proposition~\ref{prop:Y1-parity-completion} to the configuration
of Proposition~\ref{prop:marked-partner}. The vanishing of
$H_1(X\setminus\nu F;\mathbb Z)$ implies the required condition
$[y]=0$ in mod-two homology. The normal degrees
$(k,\ell,m)=(\varepsilon,0,0)$ give minimal symplectic sums
\[
 Z_5^\varepsilon=X\mathbin{\#}_{F=S}Y_1(1,1),
 \qquad \varepsilon=0,1,
\]
with a retained torus $T$ and a parallel genus-two surface $S'$ whose
joint complement is simply connected. Their invariants are
\[
 e(Z_5^\varepsilon)=8+0-2e(\Sigma_2)=12,
 \qquad \sigma(Z_5^\varepsilon)=0.
\]
Filling either or both of the deleted surfaces preserves simple
connectivity, since the boundary maps onto the fundamental group of
each filling neighborhood. Thus both closed sums are simply connected.
The spin sum has even form $5H$. The nonspin sum has odd indefinite
unimodular form $5I_{1,1}$. Freedman's classification
\cite{FreedmanTopology} gives the two stated homeomorphism types for
$n=5$.

The joint-complement sequence gives a surjection, for either gluing,
\[
 H_2(Z_5^\varepsilon;\Z)\longrightarrow
 H_2\bigl(Z_5^\varepsilon,
       Z_5^\varepsilon\setminus\nu(T\cup S');\Z\bigr)
 \cong\Z^2.
\]
The two coordinates are intersection with $T$ and $S'$. Each class
is therefore primitive, and in particular $[T]\ne0$.
Choose a closed two-form with positive integral on the Lagrangian
torus $T$, and make its restriction a positive area form by an exact
correction near $T$. Adding a sufficiently small positive multiple
to the symplectic form makes $T$ symplectic while keeping $S'$
symplectic. This gives the required pair for $n=5$ in both parities.

For each odd $n\ge7$, start with the spin manifold $Z_{n-2}^0$ and
its pair $T_{n-2}^0,S_{n-2}^0$. Sum along $S_{n-2}^0$ with the fiber
of a fresh $Y_1(1,1)$ and retain a parallel fiber in the new block.
The old joint complement is simply connected. Consequently the
four new fiber generators and the gluing meridian vanish, for every
choice of surface identification and normal gauge. The relations
\[
 c=[d^{-1},b_2^{-1}],\qquad d=[c^{-1},b_2]
\]
kill the remaining two generators. The two-fiber collar of
Proposition~\ref{prop:Y1-parity-completion} then kills the meridian
of the new parallel fiber. The new pair again has simply connected
joint complement. Its classes are primitive by the same relative
homology argument, and the retained torus remains symplectic.

For the spin gluing, choose a spin structure on the new block whose
fiber quadratic refinement has the Arf invariant of the framed
$S_{n-2}^0$. Such a choice is possible by the independent values on
$a_2,b_2$. An orientation-preserving surface diffeomorphism identifies
the two quadratic refinements; the product normal-circle reflection
then matches the boundary spin structures.

For the nonspin gluing, insert into this identification a normal
gauge of degree one on the new $b_1$ and zero on the other basis
curves. The old single-surface exterior is simply connected and
therefore has a unique spin structure. Every spin structure on the
new block's exterior has the same framed $b_1$ value, because
$b_1=[a_1^{-1},d]$. The odd gauge changes that value by one, so the
obstruction proved in Proposition~\ref{prop:Y1-parity-completion}
again rules out a spin structure on the closed sum. We start from
a spin $Z_{n-2}^0$ separately for each $n$.

Both summands are minimal, so both sums are minimal by \cite{Usher}.
Each sum increases the Euler characteristic by four and leaves the
signature unchanged. The two resulting forms are $nH$ and $nI_{1,1}$,
and \cite{FreedmanTopology} identifies their oriented homeomorphism
types as asserted. This proves the theorem.
\end{proof}

\begin{corollary}\label{cor:signature-zero-families}
For every odd $n\ge5$, each of
\[
 \#_n(S^2\times S^2),\qquad
 \#_n(\CP^2\#\overline{\CP}{}^2)
\]
supports infinitely many pairwise nondiffeomorphic irreducible
symplectic manifolds and infinitely many pairwise nondiffeomorphic
irreducible nonsymplectic manifolds.
\end{corollary}

\begin{proof}
For either parity, fill $S_n^\varepsilon$ in the joint complement
to obtain $\pi_1(Z_n^\varepsilon\setminus\nu T_n^\varepsilon)=1$.
The closed manifold is simply connected and minimal, has
$b_2^+=n>1$, and contains the square-zero symplectic torus
$T_n^\varepsilon$ with simply connected exterior. These are precisely
the hypotheses of \cite[Theorem~16]{AHP2013}, which imposes no parity
restriction and gives the two infinite families.
\end{proof}

\begin{remark}
For both parities,
\[
 c_1^2(Z_n^\varepsilon)=4n+4,\qquad
 \chi_h(Z_n^\varepsilon)=\frac{n+1}{2}.
\]
Minimal simply connected symplectic manifolds are irreducible in
this setting, as recalled in \cite[Theorem~2]{ABP2008}. Thus the
constructed manifolds are exotic relative to the displayed connected
sums. Here nonsymplectic means that no symplectic form induces the
specified orientation. Infinitely many oriented types give infinitely
many unoriented types after passage to a subfamily.
The intermediate $3H$ construction establishes trivial integral first
homology and the stated marked-complement property; its simple
connectivity is not asserted. The theorem concerns odd $n\ge5$ and
does not assert a simply connected rank-two example or a complex
realization.
\end{remark}

\subsection{The rank-three case}\label{sec:rank-three-boundary}

The first possible simply connected target in signature zero has
$e=8$.  A spin target has intersection form $3H$, while a nonspin
target has the odd unimodular form $3I_{1,1}$.  The numerical
identity alone does not decide the fundamental group.  In
particular, the symplectic spin manifold $X$ of
Theorem~\ref{thm:own-spin-signature-zero} satisfies
\[
 H_1(X;\mathbb Z)=0,\qquad e(X)=8,\qquad
 \sigma(X)=0,\qquad Q_X\cong3H,
\]
but these properties do not prove $\pi_1(X)=1$.

\begin{proposition}\label{prop:rank-three-barriers}
The following conclusions hold for the constructions developed in
this article.
\begin{enumerate}
\item The genus-two completion of $X$ by $Y_1(1,1)$ has
$e=12$ and hence cannot give an $e=8$ example without a further
operation changing Euler characteristic.
\item A signature-zero resolution arising from the order-three
fake-projective-plane quotient of
Proposition~\ref{prop:order-three-zero} has $e=24t$ for $t\ge1$;
one arising from the order-seven quotients of
Section~\ref{sec:order-seven-zero} has $e\ge36$.
Consequently neither resolution mechanism produces a rank-three
example as stated.
\item A genus-two symplectic sum with the symmetric-square block
$(Q,\widehat C_p)$ of Proposition~\ref{prop:symmetric-square-block}
can have $(e,\sigma)=(8,0)$ only if the other summand $B$
has $(e(B),\sigma(B))=(2,2)$ and contains a square-zero
genus-two symplectic surface with appropriate normal and
peripheral data.  In that case $b_2(B)=2b_1(B)$, and
$b_2^+(B)=b_1(B)+1$, $b_2^-(B)=b_1(B)-1$.
In particular $b_1(B)\ge1$; no simply connected $B$ can have
these invariants.
\end{enumerate}
\end{proposition}
\begin{proof}
For the first assertion, additivity of Euler characteristic under
a genus-two sum gives
$e(X\#_{\Sigma_2}Y_1(1,1))=8+0+4=12$.
The second assertion is the signature-zero degree calculation in
the two indicated quotient constructions.  For the third, the
symmetric-square block has $(e,\sigma)=(2,-2)$, so the sum has
$(e(B)+6,\sigma(B)-2)$.  The stated values follow by equating
these with $(8,0)$.  Finally
$e(B)=2-2b_1(B)+b_2(B)=2$ and
$b_2^\pm=(b_2\pm\sigma)/2$.
\end{proof}

The key nonabelian question for the smaller spin construction is to
calculate the group after the eight Luttinger fillings.  Write $W$
for the complement of their torus neighborhoods in $X_0$ and let
$\mu_i,\lambda_i\in\pi_1(W)$ be based meridians and selected
Lagrangian longitudes.  The complete van Kampen calculation is
\[
 \pi_1(X)=\pi_1(W)\big/\big\langle\!\big\langle
 \mu_i\lambda_i^{\epsilon_i}:1\le i\le8
 \big\rangle\!\big\rangle,
 \qquad\epsilon_i\in\{+1,-1\},
\]
with the based relations inherited from the diagonal--smoothing
sum.  The homological calculation of
Theorem~\ref{thm:own-spin-signature-zero} shows this group has
trivial abelianization.  Therefore it is a perfect group, but it
need not be the trivial group.  In particular, checking its
nilpotent or solvable quotients cannot resolve simple connectivity:
every solvable quotient of a perfect group is trivial.
A proof must instead give normal-generation relations which kill
all the generators, or a different geometric handle cancellation.
The use of based peripheral curves and their conjugating paths is
essential to this step.

The nonspin rank-three case requires a separate construction or
modification at $e=8$, not merely an odd normal twist in the
$e=12$ completion.  Any proposed parity change must specify the
framed torus or surface along which it is performed, verify
that the new filling preserves $\pi_1=1$, and compute the
obstruction $w_2$ for the resulting closed manifold.  A
smooth structure in either homeomorphism class is not new simply
because its intersection form has the required parity; one must
also establish irreducibility and distinguish it from the
standard connected sum.

These restrictions concern the constructions studied here.
A simply connected realization would also require explicit
control of the marked surface complements.

\subsection{Involution quotients and signature-zero geography}
\label{sec:odd-range-architecture}

The geography problem is to realize the two forms
\begin{equation}\label{eq:odd-range-forms}
   nH,\qquad nI_{1,1},\qquad n=2k-1\geq3,
\end{equation}
by simply connected minimal symplectic four-manifolds, and, where an
appropriate torus survives, to produce infinite smooth families.  We distinguish the characteristic-number calculation, the fundamental-group
argument, the spin-parity calculation, and the retained-torus construction.
Characteristic numbers alone determine none of the latter three.

The involution construction appears in
\cite{APS2S2,APZero2010}. Related building blocks occur in
\cite{APGokova2008,AP2010Odd,AAHigher,APS2023,ASY2024}.
We compute the characteristic numbers and fundamental groups
needed below; no simple-connectivity claim is inferred from the
homology calculations in \cite{APS2S2,APZero2010}.

\begin{proposition}
\label{prop:architecture-numerical}
For $k\geq2$, let $\tau$ be a genus-two involution with a fixed
point and torus quotient, and let $\iota_k$ be a free involution
on $\Sigma_{2k+1}$ with quotient $\Sigma_{k+1}$.  The diagonal
action on $\Sigma_2\times\Sigma_{2k+1}$ is free.  Its quotient
$B_k$ has a sectioned genus-two fibration, and
\[
 e(B_k)=4k,\quad \sigma(B_k)=0,\quad
 H_1(B_k;\mathbb Z)\cong\mathbb Z^{2k+4}.
\]
Every torus-surgery filling $V_k$ for which $H_1(V_k;\mathbb Z)=0$
has $e(V_k)=4k$ and $b_2^+(V_k)=b_2^-(V_k)=2k-1$.
If $V_k$ is simply connected, its intersection form is one of the
two forms in \eqref{eq:odd-range-forms}, according to spin parity.
\end{proposition}
\begin{proof}
The Euler characteristic of the covering product is
$(2-2\cdot2)(2-2(2k+1))=8k$, so the free quotient has Euler
characteristic $4k$.  The product has signature zero, and a
finite covering multiplies signature by its degree.  The fixed
point of $\tau$ gives a section of the genus-two fibration.  Its
monodromy factors through $\mathbb Z/2$; on first homology the
coinvariants of the two exchanged handle pairs have rank two and
no torsion, while the base contributes $\mathbb Z^{2k+2}$.
Therefore $H_1(B_k;\mathbb Z)\cong\mathbb Z^{2k+4}$.
Torus surgery replaces a copy of $T^2\times D^2$ by another
copy and leaves Euler characteristic and signature unchanged.
After $b_1$ becomes zero, Poincar\'e duality gives
$b_2=4k-2$.  Vanishing signature splits this evenly.  Under
simple connectivity the integral form is unimodular and
indefinite; its parity determines its isomorphism class.
\end{proof}

The resulting numerical possibilities are shown below; none implies
simple connectivity:
\[
\begin{array}{c|c|c|c}
 k & n=2k-1 & (e,\sigma) & \text{candidate forms}\\ \hline
 2&3&(8,0)&3H,\ 3I_{1,1}\\
 3&5&(12,0)&5H,\ 5I_{1,1}\\
 4&7&(16,0)&7H,\ 7I_{1,1}\\
 k&2k-1&(4k,0)&(2k-1)H,\ (2k-1)I_{1,1}
\end{array}
\]
These numerical possibilities do not assert simple connectivity.

\begin{lemma}
\label{lem:architecture-peripheral}
Let $W_k$ be the common complement of the proposed surgery tori
in $B_k$, and let $\mu_i,\lambda_i'$ denote based meridians and
Lagrangian push-offs.  The surgeries produce a simply connected
manifold if and only if
\begin{equation}\label{eq:architecture-normal}
 \pi_1(W_k)=\langle\!\langle
 \mu_i(\lambda_i')^{m_i}\ :\ i=1,\ldots,2k+4
 \rangle\!\rangle.
\end{equation}
Furthermore, if the deck character of the double covering sends
every filling word to zero, the resulting manifold still has a
$\mathbb Z/2$ quotient of its fundamental group.
\end{lemma}
\begin{proof}
The first assertion is van Kampen applied to the boundary-torus
fillings, with the specified based framing.  The meridians of
$W_k$ map trivially under the deck character because they bound
normal disks before filling.  The character is onto on $W_k$,
since any loop can be moved off finitely many codimension-two
tori.  If every filling word maps trivially, it descends to a
surjection from the quotient fundamental group.
\end{proof}

In particular the half-period longitude in the original
Akhmedov--Park model must be traced in the based exterior, not
merely in the abelianization.  At $k=2$ the displayed surgery
relations have trivial abelianization, as checked in
Lemma~\ref{lem:ap-abelian-certificate}; they have not been shown
to satisfy \eqref{eq:architecture-normal}.  Thus a statement
that these eight surgeries construct a simply connected $3H$
manifold still requires a nonabelian proof.

\begin{proposition}
\label{prop:architecture-rank-shift}
Suppose $X$ contains a square-zero genus-two symplectic surface
$F$, and form a symplectic sum with $\Sigma_2\times T^2$ along
$F=\Sigma_2\times\{q\}$.  The new manifold $X'$ satisfies
\[
 e(X')=e(X)+4,\qquad\sigma(X')=\sigma(X).
\]
If both $X$ and $X'$ are simply connected with signature zero,
then $b_2^\pm(X')=b_2^\pm(X)+2$.  In the spin case the free
intersection form changes from $nH$ to $(n+2)H$.  The same
rank increase holds for the odd unimodular form when both
manifolds are nonspin.  No assertion concerning $\pi_1(X')$
or spin follows from the characteristic-number calculation alone.
\end{proposition}
\begin{proof}
The Euler characteristic formula for a surface sum is
$e(X')=e(X)+e(\Sigma_2\times T^2)-2e(\Sigma_2)
=e(X)+4$; signature is additive in this normal sum.
If the manifolds are simply connected, $b_2=e-2$ and the
signature equation gives the stated increase of both Betti
numbers.  Classification of indefinite unimodular forms gives
the descriptions conditional on parity.
\end{proof}

The rank shift accounts for the change $n\mapsto n+2$.  For a valid inductive
construction, a new proof is needed at each step that the
peripheral maps normally generate the glued group and that the
required retained surfaces survive.  The published constructions
of \cite{APS2023,ASY2024} provide unconditional larger-rank
examples; the unpublished quotient approach does not supply a
replacement for their group-theoretic proofs.

\begin{proposition}
\label{prop:architecture-complex-23}
Let $F$ be a fake projective plane with an order-three action
having three isolated fixed points, each of local type
$\frac13(1,2)$.  Let $W$ be the smooth locus of $F/(\mathbb Z/3)$
with neighborhoods of the three singular points removed.  Suppose
$\widetilde W\to W$ is a connected degree-$d$ cover with $s$
boundary components covering $L(3,2)$ by degree one; all other
boundary components cover it by degree three.  Let $Y$ be the
smooth filling obtained by putting an $A_2$ chain over each
lens-space boundary and a ball over each sphere boundary.
If the covering extends to the corresponding orbifold cover,
then
\begin{equation}\label{eq:architecture-orbifold}
 e(Y)=d+\frac{8s}{3},\qquad
 K_Y^2=3d,\qquad
 9\sigma(Y)=3d-16s.
\end{equation}
In particular, signature zero implies
$d=16t$, $s=3t$, $e(Y)=24t$.  If moreover $\pi_1(Y)=1$, its
intersection lattice has rank $24t-2$, with
$b_2^+=b_2^-=12t-1$.  The first numerical possibilities are
$t=1$ (rank eleven) and $t=2$ (rank twenty-three).
\end{proposition}
\begin{proof}
Removing the three fixed-point balls from $F$ gives Euler
characteristic zero, and so does its free order-three quotient
$W$.  Therefore $e(\widetilde W)=0$.  The total boundary degree
is $3d$, with $s$ degree-one components and $(3d-s)/3$
degree-three components.  Each $A_2$ plumbing has Euler
characteristic three and each filling ball has Euler
characteristic one.  Thus
$e(Y)=3s+(3d-s)/3=d+8s/3$.
The singularities are canonical, so the crepant resolution
preserves the canonical square of the orbifold cover, namely
$K_Y^2=dK_F^2/3=3d$.
The identity $K_Y^2=2e(Y)+3\sigma(Y)$ now gives
$3\sigma(Y)=3d-2(d+8s/3)$, proving the formula.
\end{proof}

This arithmetic is independent of a choice of permutation
representation.  It does \emph{not} establish the existence of
any cover with the required monodromy, the triviality of
$\pi_1(Y)$, or the parity of its lattice.  The exact normal
closure of the local isotropy subgroups and the global class
$w_2(Y)$ must be computed separately.  A degree-$32$ example
with six lens-space boundaries realizing the rank-twenty-three
cases was constructed in \cite{Baykur2026}; the present
proposition is only an independent numerical calculation, not
an independent construction of those particular covers.

The quotient blocks, genus-two sum arithmetic, graph configurations,
and larger-rank constructions arise from the earlier works cited
above. For the rank-three construction, the remaining tasks are to
establish \eqref{eq:architecture-normal}, verify the nonspin torus
filling, and produce a torus with simply connected exterior.

\subsection{The Akhmedov--Park involution model for odd ranks}
\label{sec:ap-involution-odd-range}

An earlier involution construction gives the required Euler
characteristic for every odd rank without the diagonal--smoothing sum
or a genus-two completion. Its fundamental-group calculation remains
a separate question.

For $k\ge2$ let $\tau$ be an involution of $\Sigma_2$ with quotient a
torus, and let $\iota_k$ be a fixed-point-free involution of
$\Sigma_{2k+1}$ with quotient $\Sigma_{k+1}$.  The diagonal action
$(\tau,\iota_k)$ is free, and we obtain the complex surface
\begin{equation}\label{eq:ap-quotient-block}
  B_k= (\Sigma_2\times\Sigma_{2k+1})/
    \langle(\tau,\iota_k)\rangle.
\end{equation}
This block was considered in \cite[Section~2]{APZero2010}.
It is a surface bundle with genus-two fiber over $\Sigma_{k+1}$,
and its
fundamental group fits into the finite-extension sequence
\begin{equation}\label{eq:ap-quotient-extension}
 1\longrightarrow
 \pi_1(\Sigma_2)\times\pi_1(\Sigma_{2k+1})
 \longrightarrow\pi_1(B_k)
 \xrightarrow{\chi}\mathbb Z/2\longrightarrow1.
\end{equation}
The map $\chi$ remembers the two-sheeted covering, not merely the
abelianization of $\pi_1(B_k)$.

\begin{proposition}
\label{prop:ap-block-numerics}
For every $k\ge2$ the quotient block satisfies
\[
 e(B_k)=4k,\qquad \sigma(B_k)=0,\qquad b_1(B_k)=2k+4.
\]
If a collection of torus surgeries on $B_k$ produces a closed manifold
$V_k$ with $H_1(V_k;\mathbb Z)=0$, then
\[
 b_2^+(V_k)=b_2^-(V_k)=2k-1,
 \qquad e(V_k)=4k,\quad\sigma(V_k)=0.
\]
If in addition $\pi_1(V_k)=1$, its homeomorphism type is
$\#_{2k-1}(S^2\times S^2)$ when its form is even, and
$\#_{2k-1}(\CP^2\#\overline{\CP}{}^2)$ when its form is odd.
In particular, $k=2$ gives exactly the two possible rank-three
targets, while all odd ranks $n=2k-1\ge3$ occur numerically.
\end{proposition}
\begin{proof}
The free cover has degree two.  Multiplicativity of Euler
characteristic and multiplicativity of signature under finite
unramified covers give
\[
 e(B_k)=\tfrac12(2-4)(2-2(2k+1))=4k,
 \qquad \sigma(B_k)=0.
\]
The first Betti number follows from the invariant part of the
first rational homology of the covering product: the involution on
$H_1(\Sigma_2;\Q)$ has a two-dimensional invariant subspace,
whereas the invariant subspace from $\Sigma_{2k+1}$ has dimension
$2(k+1)$.  Torus surgeries preserve Euler characteristic and
signature.  If $b_1(V_k)=0$, Poincar\'e duality gives
$b_2(V_k)=4k-2$, and vanishing signature gives
$b_2^+=b_2^-=2k-1$.  Under the additional hypothesis of simple
connectivity the integral form is unimodular.  The classification
of indefinite unimodular forms and Freedman's theorem then give
the indicated homeomorphism types, according to parity.
\end{proof}

The original construction specifies $2k+4$ surgeries on product
tori descended from the double cover.  At $k=2$, its eight surgery
slopes may be organized as follows (the primed curves and the
torus framings are those of \cite[Equation~(2)]{APZero2010}):
\[
\begin{array}{c|c|c}
\text{torus in the quotient} & \text{selected longitude}&\text{coefficient}\\ \hline
 a'_1\times c'_1 & a'_1&-1\\
 b'_1\times c''_1 & b'_1&-1\\
 a'_2\times c'_1 & c'_1&-1\\
 a''_2\times d'_1 & d'_1&-1\\
 a'_2\times c'_2 & c'_2&-1\\
 a''_2\times d'_2 & d'_2&-1\\
 b''_1\times d'_3 & d'_3&-1\\
 (\widetilde b_1\widetilde b_2)\times
   \widetilde c'_3 &\widetilde c'_3&-1
\end{array}
\]
Here a displayed product represents the projection of a chosen
equivariant product torus in the covering space; it is not a claim
that arbitrary based lifts of the indicated curves commute in the
surgered group.  The same preprint gives the $2k+4$-torus version
for every $k\ge2$, as well as a later torus logarithmic
transformation intended to change parity.

There is a useful extra constraint on any attempt to prove
simple connectivity from these surgeries.  It comes from the
finite group action itself.

\begin{lemma}
\label{lem:ap-deck-character}
Let $N\to B$ be a connected regular cover of closed manifolds with
deck group $D$, and let $T_1,\ldots,T_s\subset B$ be disjoint
codimension-two tori.  Write $W=B\setminus\bigcup_i\operatorname{int}\nu T_i$.
Suppose torus fillings impose relations
$\mu_i(\lambda'_i)^{m_i}=1$, where $\mu_i$ is the old meridian.
If the image of every $(\lambda'_i)^{m_i}$ under the covering
character $\pi_1(W)\to D$ is trivial, then the character descends
to a surjection $\pi_1(B_{\mathrm{sur}})\twoheadrightarrow D$.
In particular, $B_{\mathrm{sur}}$ is not simply connected when
$D\ne1$.
\end{lemma}
\begin{proof}
The restriction of the covering character to $\pi_1(W)$ is
surjective: inclusion $W\hookrightarrow B$ is surjective on
fundamental groups, since based loops can be moved off the finite
union of codimension-two tori.  Every old meridian becomes trivial
in $\pi_1(B)$ and hence has trivial deck image.  By hypothesis
the additional filling relations also have trivial deck image.
Therefore the character factors through the normal quotient by all
these relations and remains surjective.
\end{proof}

For the $\mathbb Z/2$ covering in \eqref{eq:ap-quotient-extension},
the lemma shows that it is necessary for at least one odd surgery
longitude to have nontrivial deck character.  The half-period
path denoted $\widetilde c_{k+1}$ in \cite{APZero2010} is the
natural candidate: it represents the passage between the two
sheets, unlike an ordinary closed lift in the covering product.
Its precise based representative and the effect of the other
surgery relations must be checked in the complement.  Killing the
deck character is necessary, but does not show that the kernel of
\eqref{eq:ap-quotient-extension} has been killed.

\begin{problem}[The based fundamental-group calculation at $n=3$]
\label{prob:ap-quotient-certificate}
Starting with $B_2=(\Sigma_2\times\Sigma_5)/(\mathbb Z/2)$,
choose common basepoints, whiskers, and framings for the eight
tori displayed above.  Determine a presentation of their common
exterior group and establish, or disprove, the normal-generation
identity
\[
 \pi_1(W)=
 \big\langle\!\big\langle
  \mu_i(\lambda'_i)^{\epsilon_i},\ 1\le i\le8
 \big\rangle\!\big\rangle_{\pi_1(W)}.
\]
The numerical invariants and the abelianization of the proposed
surgery group alone do not imply this identity.  The proof in
\cite[Lemmas~4--5]{APZero2010} invokes the analogous calculation
from the earlier unpublished $S^2\times S^2$ preprint
\cite{APS2S2}; for that reason we do not use its conclusion of
simple connectivity without verifying the based peripheral
relations anew.
\end{problem}

\begin{proposition}
\label{prop:ap-split-bundle}
Let $\tau$ be the genus-two involution used in
\cite{APS2S2,APZero2010}, and let
$\rho:\Sigma_{2k+1}\to\Sigma_{k+1}$ be the unramified
involution quotient.  The manifold
$B_k=(\Sigma_2\times\Sigma_{2k+1})/(\tau,\tau_{k+1})$
is a genus-two surface bundle over $\Sigma_{k+1}$ with a section.
If $\chi:\pi_1(\Sigma_{k+1})\to\mathbb Z/2$ is the
classifying character of $\rho$, then
\begin{equation}\label{eq:ap-split-extension}
 \pi_1(B_k)\cong
 \pi_1(\Sigma_2)\rtimes_{\tau_*\circ\chi}
 \pi_1(\Sigma_{k+1}).
\end{equation}
In particular the action of the base on the fiber group factors
through $\mathbb Z/2$, and
\[
 H_1(B_k;\mathbb Z)\cong\mathbb Z^{2k+4}.
\]
\end{proposition}
\begin{proof}
The involution $\tau$ has a fixed point $z_0$.  The map
$[w]\mapsto[z_0,w]$ is therefore a section of the bundle
$B_k\to\Sigma_{k+1}$.  The long exact homotopy sequence
of a surface bundle gives a short exact sequence of fundamental
groups; the section splits it.  Transport around a base loop
acts on the fiber through $\tau$ precisely when its lift under
$\rho$ exchanges sheets.  This proves
\eqref{eq:ap-split-extension}.  Abelianization of a semidirect
product with section is the direct sum of the base abelianization
and the coinvariants of the fiber abelianization.  In the standard
handle marking of \cite{APS2S2}, the involution interchanges the
two handle pairs of $H_1(\Sigma_2;\mathbb Z)$, so the coinvariants
form $\mathbb Z^2$.  Since
$H_1(\Sigma_{k+1};\mathbb Z)=\mathbb Z^{2k+2}$, the assertion
follows.
\end{proof}

We next fix the marking used in the surgery calculation.  For $k=2$ we can mark the base by
$c_1,d_1,c_2,d_2,t,d_3$, where $t=\widetilde c_3$
represents the nonzero deck character and the remaining marked
base generators have zero character.  Together with fiber
generators $a_1,b_1$, these eight classes form an integral basis
of $H_1(B_2;\mathbb Z)$.  The conjugacy formulas
$a_2=t^{-1}a_1t$ and $b_2=t^{-1}b_1t$ have to be interpreted
with the corresponding choice of based paths.  They are
manifestations of the semidirect product, but do not yet specify
the meridians or Lagrangian pushoffs in the \emph{common torus
exterior}.

\begin{lemma}\label{lem:ap-abelian-certificate}
Let $P_{k,n}^{p,r}$ denote the group presented by the generators
and all of the relations displayed in
\cite[Lemma~4]{APZero2010}, interpreted purely as an abstract
presentation.  For $k\ge2$ its abelianization is
\[
  P_{k,n}^{p,r}/[P_{k,n}^{p,r},P_{k,n}^{p,r}]
  \cong\mathbb Z/p\oplus\mathbb Z/r,
\]
with the convention $\mathbb Z/0=\mathbb Z$.  In particular
$P_{k,n}^{1,1}$ is perfect.
\end{lemma}
\begin{proof}
In the abelianization, the two conjugacy relations identify
$a_2=a_1$ and $b_2=b_1$.  The relations
$[b_1^{-1},d_1^{-1}]=a_1$,
$[a_1^{-1},d_1]=b_1$,
$[b_2^{-1},d_1^{-1}]=c_1$, and
$[b_2,c_1^{-1}]^n=d_1$ kill
$a_1,b_1,c_1,d_1$.  The same argument kills $c_j,d_j$
for $j\ge3$ (when present), and the two final mixed
relations kill $d_{k+1}$ and $\widetilde c_{k+1}$.
The remaining two surgery relations become
$p[c_2]=0$ and $r[d_2]=0$.  Every other displayed relation
has zero total exponent on $c_2,d_2$, so there is no additional
abelian relation.  This proves the asserted isomorphism.
\end{proof}

\begin{remark}
\label{rem:ap-gap-precise}
The presentation in the preceding lemma is a list of relations
that hold in the proposed surgery group.  The actual fundamental group is a quotient of
$P_{k,n}^{p,r}$, provided every displayed relation holds with
the geometric based paths.  Importantly, to prove simple
connectivity it would be \emph{sufficient} to show that this
abstract relation group is trivial; no completeness of the
presentation is needed for that direction.  Conversely, if the
abstract relation group is nontrivial, extra geometric relators
might still kill it.  At $p=r=1$ the abstract group is perfect,
but perfectness alone is weaker than triviality.  The proof of
\cite[Lemma~5]{APZero2010} obtains the decisive relation
$[b_1,b_2]=1$ by referring to
\cite[Theorem~9]{APS2S2}.  Thus a self-contained proof
must establish this relation, or an equivalent normal-generation
statement, for the actual higher-genus exterior without
transferring an unverified isotopy or based peripheral relation
from the smaller quotient.  Likewise, the statement that
$c_2,d_2$ have infinite order \emph{before} filling does not
by itself control their orders \emph{after} filling; that requires
the presented relations or a homology calculation.
\end{remark}

\begin{proposition}\label{prop:ap-certificate-criterion}
For each $k\ge2$, suppose the based meridians and Lagrangian
pushoffs of the $2k+4$ tori of \cite[Eq.~(2)]{APZero2010}
are verified in a single exterior group, and that the resulting
normal quotient is trivial.  Suppose further that the
symplectic filling is spin and has the even unimodular form
$(2k-1)H$.  Then it is homeomorphic to
$\#_{2k-1}(S^2\times S^2)$.  To obtain the corresponding
nonspin type via the additional $m$-fold logarithmic
transformation, it is sufficient in addition to verify that
its retained torus has simply connected exterior and that the
resulting primitive core class satisfies
$w_2\equiv (m-1)\operatorname{PD}[T]\pmod 2$.
\end{proposition}
\begin{proof}
The van Kampen hypothesis gives simple connectivity.  The
Euler characteristic and signature computations above give the
form's rank and signature; the asserted parity determines its
isomorphism type and Freedman's theorem gives the first
homeomorphism statement.  A logarithmic transformation preserves
Euler characteristic and signature.  Its stated complement-group
hypothesis ensures simple connectivity after filling, while the
characteristic-class calculation distinguishes the two parities.
The classification theorem then gives the second homeomorphism
type.  The proposition intentionally treats these as hypotheses:
none follows from the numerical calculation alone.
\end{proof}

The nonspin case requires a separate fundamental-group and spin calculation.  In
the notation of \cite[Section~4]{APZero2010}, the relevant additional
torus is $q(a'_1\times c'_2)$.  One needs both the vanishing of its
complement group and the framed mod-two calculation for the
proposed multiplicity-two logarithmic transformation.  The
preprint proposes the parity rule
$w_2\equiv(m-1)\operatorname{PD}[T]\pmod2$ for the core class $T$;
we retain this as a proposed construction, not as an
established result for $k=2$.

A second route was already described in
\cite[Remark~8]{APZero2010}: start with the original
Akhmedov--Park genus-two block and sum with copies of
$\Sigma_2\times T^2$, applying four Luttinger surgeries for each
new product block.  Each additional genus-two sum raises $e$
by four and leaves $\sigma$ unchanged.  This is a useful
alternative for the geography calculation, but its smallest
base case inherits the simple-connectivity question of
\cite{APS2S2}.  Accordingly neither route is asserted here to
provide an independent proof of the full odd range.

The involution blocks \eqref{eq:ap-quotient-block} are surface
bundles with a prescribed free finite action. Their surgery
presentations require the corresponding nonabelian fundamental-group
calculation; the numerical invariants and first homology alone do not
determine the smooth manifolds.

\subsection{The rank-three braid-group calculation}
\label{sec:rank-three-braid-presentation}

We describe the group presentation needed for the rank-three
product-surface construction.
We distinguish the group of the diagonal exterior from
its abelianization before introducing the Luttinger relations.
Let
\[
 U_B=(\Sigma_2\times\Sigma_2)\setminus\Delta
     =F_2(\Sigma_2),\qquad
 U_A=T^4\setminus C,
\]
where $F_2(\Sigma_2)$ is the ordered configuration space of two distinct
points and $C$ is the smoothed union of two coordinate tori.  Removing
closed tubular neighborhoods gives homotopy-equivalent exteriors.

\begin{proposition}
\label{prop:rank-three-braid-exact}
There is an exact sequence
\[
1\longrightarrow\pi_1(\Sigma_2\setminus\{*\})
\longrightarrow\pi_1(U_B)
\longrightarrow\pi_1(\Sigma_2)\longrightarrow1.
\]
The kernel is a free group of rank four.  In particular the six
Luttinger slopes on the diagonal side must be interpreted as elements
of a surface pure-braid group, with their based push-offs and conjugating
paths; they cannot in general be replaced by commuting symbols from
$\pi_1(\Sigma_2)\times\pi_1(\Sigma_2)$.
\end{proposition}
\begin{proof}
Projection to the first point
$F_2(\Sigma_2)\to\Sigma_2$ is the configuration-space
fibration with fiber $\Sigma_2\setminus\{*\}$.  As $\Sigma_2$ is
aspherical, its second homotopy group vanishes, and the long exact
homotopy sequence gives the asserted short exact sequence.  The
punctured genus-two surface has free fundamental group of rank four.
\end{proof}

Write $E_B=B\setminus\operatorname{int}\nu\Delta$ and
$E_A=A\setminus\operatorname{int}\nu C$.  Their common boundary is
the normal circle bundle of a genus-two surface, with Euler numbers
$-2$ and $+2$, respectively.  Fix a basepoint, a complete system of
whiskers, and a fiber-reversing boundary identification $\varphi$.
Before surgery the fundamental group has the precise pushout form
\[
\pi_1(X_0)\cong
\pi_1(E_B)*_{\pi_1(\partial\nu\Delta)}\pi_1(E_A),
\]
where the amalgamation uses the two actual maps of the circle-bundle
group, including the normal fiber and the lifts of all four surface
curves.  The fiber class is central in the oriented circle-bundle group;
relative to a choice of lifts its surface relator equates the product
of the two handle commutators with the appropriate second power of the
fiber.  The sign depends on the orientation and the choice of normal
fiber generator.  Passing to first homology erases exactly the
commutator information that may decide the rank-three case.

Let $W$ again denote the complement of the eight marked surgery tori
in $X_0$.  For a fixed choice of the eight signs, set
\[
 G_{\boldsymbol\epsilon}=\pi_1(W)\Big/
 \big\langle\!\big\langle
  \mu_i(\lambda_i')^{\epsilon_i}\ (1\le i\le8)
 \big\rangle\!\big\rangle,
\]
where all $\mu_i$ and $\lambda_i'$ are \emph{based} words in one
presentation of $\pi_1(W)$ and $\lambda_i'$ is the Lagrangian push-off.
This is $\pi_1(X)$ by van Kampen. To prove
$G_{\boldsymbol\epsilon}=1$, one must specify the peripheral words and
give a sequence of consequences of the normal relations that kills a
generating set.  Conversely, any nontrivial finite permutation representation of
$G_{\boldsymbol\epsilon}$ would disprove simple connectivity for that
choice of signs.  The calculation $H_1(X;\mathbb Z)=0$ rules out
nontrivial abelian quotients, but does not settle either possibility.

\begin{remark}
For reproducibility the required data are: (i) a based presentation for
$\pi_1(E_B)$ derived from the surface pure-braid fibration;
(ii) a based presentation for $\pi_1(E_A)$, including the smoothing
meridian; (iii) the four surface-curve words and normal-fiber word on
each side of the gluing; (iv) whiskered meridians and Lagrangian
push-offs for each of the eight tori; and (v) explicit reductions of
the resulting filling presentation.  This is also the correct point at
which to test the desired surviving torus complement.  In the absence
of (iii)--(v), neither a trivial abelianization nor a computer
simplification of an unbased presentation constitutes a proof.
\end{remark}

\subsection{Direct mixed sums at rank three}
\label{sec:rank-three-mixed-obstruction}

The higher mixed sums of \cite{AAHigher} supply an independent
numerical source of signature-zero manifolds with the rational
cohomology of connected sums of $S^2\times S^2$.  For direct sums they also give an obstruction to simple
connectivity in rank three.  The two constructions have different
peripheral homomorphisms.

\begin{proposition}
\label{prop:rank-three-mixed-five}
Let $F_{g,p}\subset\Sigma_g\times S^2$ and
$F_{h,q}\subset\Sigma_h\times S^2$ be connected unbranched cyclic
multisections of equal genus, with $p,q\ge2$ and $g,h\ge2$.
Suppose their direct symplectic sum has the rational cohomology ring of
$\#_3(S^2\times S^2)$. Up to interchanging the summands, the five
numerical types $(p,q;g,h;G)$ are
\[
 (4,4;2,2;5),\quad (6,2;2,4;7),\quad
 (3,3;3,3;7),\quad (4,2;3,5;9),\quad
 (3,2;5,7;13).
\]
For each type, every direct gluing has an infinite fundamental group;
indeed it contains $\pi_1(\Sigma_G)\times\mathbb Z$.
Consequently none of these direct sums, without a further operation
altering the peripheral fundamental-group maps, gives a simply
connected $3H$ or $3I_{1,1}$ example.
\end{proposition}
\begin{proof}
Put $a=g-1$, $b=h-1$, $m=p a=q b=G-1$.
The Euler characteristic of the sum is
$4m(1-p^{-1}-q^{-1})=8$, which is equivalent to
\[
 m=a+b+2,\qquad a\mid b+2,\qquad b\mid a+2.
\]
The last two conditions imply, for positive $a,b$, that
$a\le b+2$ and $b\le a+2$. Write
$b=a+\delta$ with $\delta\in\{-2,-1,0,1,2\}$.
Then $a\mid \delta+2$ and $a+\delta\mid 2-\delta$.
When $\delta=0$, $a\mid2$, giving $(a,b)=(1,1),(2,2)$.
For $\delta=1$, $a\mid3$ and $a+1\mid1$, giving no solution;
$\delta=-1$ is symmetric.  For $\delta=2$, $a\mid4$,
so $(a,b)=(1,3),(2,4),(4,6)$; the opposite sign gives the
swapped types. These are precisely the five listed types.
Their common genus is $G=m+1$.
The boundary incompressibility and group injection established for
the direct cyclic mixed sums in \cite{AAHigher} give
$\pi_1(\Sigma_G)\times\mathbb Z\hookrightarrow\pi_1(Z)$.
This excludes simple connectivity for every direct gluing.  It does
not exclude a subsequent surgery or a quotient-and-resolution
construction, where the peripheral group maps can change.
\end{proof}

\subsection{Fundamental-group constraints at small rank}
\label{sec:akhmedov-ledger}

For a signature-zero construction one must distinguish the
characteristic numbers of the closed sum, the fundamental group of
the exterior with its based peripheral homomorphisms, and the topology
of the complement of a retained surface. These conditions must be checked separately.
We examine which of them follow from the constructions in
\cite{AP2010Odd,APS2023,AAHigher,ASY2024,AkhmedovNonnegative},
and which require further proof for the intersection forms
$3H$ and $3I_{1,1}$.  The graph and product-surface constructions of Akhmedov and Park
\cite{APGokova2008} furnish an additional source of symplectic surfaces,
but their closed-manifold calculations alone do not determine the
peripheral homomorphisms required for a new sum.

\begin{proposition}
\label{prop:akhmedov-completion-budget}
Let $X$ be a closed oriented four-manifold with an embedded
square-zero genus-two surface $F$, and let $Y=Y_1(1,1)$ be the
Akhmedov--Park genus-two completing block used above. Suppose a
normal symplectic sum $Z=X\#_{F=S}Y$ is defined. Then
\[
 e(Z)=e(X)+4,\qquad \sigma(Z)=\sigma(X).
\]
If $Z$ is simply connected, has signature zero, and has intersection
form $nH$ or $nI_{1,1}$, then
\[
 e(X)=2n-2,\qquad \sigma(X)=0.
\]
In particular, an application of this completion to the rank-three
homeomorphism types requires $e(X)=4$, whereas the
smaller product-surface construction starts with $e(X)=8$ and
lands at $n=5$. This restriction is independent of the chosen
normal twist and of the peripheral marking.
\end{proposition}
\begin{proof}
The Euler-characteristic and signature formulas for a normal fiber
sum along $F$ are
\[
 e(Z)=e(X)+e(Y)-2e(F),\qquad
 \sigma(Z)=\sigma(X)+\sigma(Y).
\]
Here $e(F)=-2$, $e(Y)=0$ and $\sigma(Y)=0$.  For a simply
connected form of rank $2n$ one has $e(Z)=2n+2$.
Substitution proves the formulas.
\end{proof}

The distinction between the starting manifold and the
genus-two sum is important.  The genus-two block of
\cite{AP2010Odd} supplies nonabelian relations that can kill a normally
generating curve; it cannot lower the Euler characteristic.  For
$n=3$, one must either construct a starting manifold with Euler
characteristic four and the required peripheral group, or use a
different operation to change the Euler characteristic.

\begin{proposition}
\label{prop:rank-three-canonical-constraints}
Let $Z$ be a closed simply connected symplectic four-manifold with
$e(Z)=8$ and $\sigma(Z)=0$. Then
\[
 b_2^+(Z)=b_2^-(Z)=3,\qquad
 \chi_h(Z)=2,\qquad K_Z^2=16.
\]
Suppose in addition that $Z$ is spin and contains a symplectic
genus-two surface $F$ with $F^2=0$. Then
\[
 K_Z=2L\quad\text{in }H^2(Z;\mathbb Z),\qquad
 L^2=4,\qquad L\cdot[F]=1.
\]
In particular $[F]$ is primitive in $H_2(Z;\mathbb Z)$.
If $Z$ contains a symplectic square-zero torus $T$, then
$K_Z\cdot[T]=0$.
\end{proposition}
\begin{proof}
Simple connectivity and the Euler formula give $b_2=6$;
signature zero then gives $b_2^+=b_2^-=3$.  The standard
identities $\chi_h=(e+\sigma)/4$ and
$K_Z^2=2e+3\sigma$ give $\chi_h=2$ and $K_Z^2=16$.
For a spin simply connected manifold, the integral intersection
lattice is even and unimodular, and the characteristic canonical
class is divisible by two. The cohomology is torsion free, so write
$K_Z=2L$; the square identity yields $L^2=4$.  Adjunction
for the symplectic genus-two surface with square zero gives
$K_Z\cdot[F]=2$, hence $L\cdot[F]=1$. This pairing
excludes any nontrivial divisibility of $[F]$. The adjunction formula
for a square-zero symplectic torus gives $K_Z\cdot[T]=0$.
\end{proof}

\begin{remark}
\label{rem:rank-three-certificate}
The preceding proposition gives necessary conditions for a marked
configuration, but does not establish simple connectivity.  For the
eight-surgery configuration of Section~\ref{sec:rank-three-braid-presentation},
one needs a presentation of the ordered
configuration-space group $\pi_1(F_2(\Sigma_2))$ and the smoothing
exterior group; the actual homomorphisms from their common circle-bundle
boundary; based words for the eight Lagrangian push-offs and their
meridians; and an explicit reduction of the
resulting van Kampen presentation to the trivial group using the normal relations.  Only after
this calculation may one identify the closed manifold by Freedman's
theorem and discuss exoticness using minimality and gauge theory.
An odd-framing variant must be checked separately for $\pi_1$ and
$w_2$; numerical equality of the two intersection-form ranks does not
supply either conclusion.
\end{remark}

The higher braided mixed sums of \cite{AAHigher} provide a different
rank-three source.  Their five numerical types are listed in
Proposition~\ref{prop:rank-three-mixed-five}.  For each direct sum the
incompressible edge group $\pi_1(\Sigma_G)\times\mathbb Z$ persists.
This makes a particularly concrete challenge: introduce a new surgery,
quotient, or filling whose \emph{based} peripheral map normally kills
that subgroup, while preserving $e=8$ and $\sigma=0$.  Merely changing
the gluing isomorphism of two boundary-injective exteriors cannot
achieve this.

\begin{proposition}
\label{prop:source-based-orbifold-certificate}
Let $\rho:\Gamma\to S_d$ be a transitive monodromy
representation of a two-dimensional complex orbifold with isolated
cyclic singular points, let $H$ be a point stabilizer in $\Gamma$,
and let $C_1,\ldots,C_s$ be its local inertia subgroups.  Suppose
$V$ is the minimal resolution of the corresponding connected orbifold
cover, with the usual local neighborhoods removed before taking the
cover. Then simple connectivity of $V$ requires
\[
 H=\left\langle\!\left\langle
 H\cap gC_i g^{-1}:
 g\in\Gamma,\ 1\le i\le s
 \right\rangle\!\right\rangle_H.
\]
In particular, any homomorphism from $H$ to a nontrivial group that
annihilates these intersections obstructs simple connectivity.
\end{proposition}
\begin{proof}
By van Kampen, the fundamental group of the resolved cover is the
orbifold covering subgroup modulo the normal closure of the
peripheral isotropy groups killed on replacing the singular
neighborhoods by their resolutions. These peripheral groups are the
stabilizer intersections displayed in the statement. If the quotient
were trivial, the indicated normal closure would equal $H$. Any
nontrivial quotient annihilating the same normal subgroup therefore
gives an obstruction.
\end{proof}

In the quotient constructions coming from fake projective planes,
the local plumbing chains are not interchangeable with the global
fundamental-group calculation.  The order-three $A_2$ chains are
even as lattices, but this does not by itself make the resolved cover
spin: one must check the integral divisibility of its canonical
class.  Conversely, a cyclic singularity whose minimal resolution
contains an odd self-intersection curve produces a nonspin resolved
manifold.  The degree and fixed-sheet restrictions of
Section~\ref{sec:order-seven-zero} exclude the rank-three numerical
target within the two particular quotient families treated here;
they do not exclude all group actions on fake projective planes.

\begin{remark}
The construction of Akhmedov and Park \cite{APGokova2008} includes
nonspin signature-zero examples with odd rank at least $49$.  The Akhmedov--Park--Sakall\i{} construction
establishes the spin homeomorphism types for every odd rank at least
$27$ \cite{APS2023}, and Akhmedov--Sakall\i{}--Yeung gives nonspin
signature-zero examples for odd rank at least $17$
\cite{ASY2024}.  The smaller relative construction in
Theorem~\ref{thm:main} is treated separately. None of these
published large-rank results, by itself, proves the rank-three case. The exact range of each theorem
must be kept distinct from the existence of homology models with
unresolved fundamental group.
\end{remark}

\subsection{Geometric sources and complement groups}
\label{sec:signature-zero-citation-context}

The constructions in
\cite{AkhmedovCohomology2006,APGokova2008,AHP2013,APSpinGeography2010,
AkhmedovNonnegative,APS2S2,APZero2010,AAHigher} provide several
starting manifolds, branch configurations, and surface complements.
Their Euler characteristics and signatures alone do not establish
simple connectivity after a sum. For the applications here one must
also control the complement fundamental group, the peripheral
normal closures, and the spin obstruction $w_2$. In particular, the
homology calculations in \cite{APS2S2,APZero2010} do not supply the
simple-connectivity assertions needed for the marked gluing.

\subsection{Two obstructions at Euler characteristic eight}
\label{sec:homology-antecedents}

We record two restrictions on direct symplectic sums with Euler
characteristic eight.  The first concerns sums along unbranched cyclic
multisections in ruled surfaces.  The possible degrees are few, and the
fundamental group of the gluing boundary survives in every such sum.
The second calculation concerns a sum with the Cartwright--Steger
surface: even when the numerical invariants are those of a
signature-zero manifold, the first homology need not vanish.

\begin{proposition}\label{prop:braided-e8}
For connected unbranched cyclic multisections of degrees $p,q\ge2$ in
$\Sigma_g\times S^2$ and $\Sigma_h\times S^2$, respectively, the direct
mixed sums with $e=8$ have, up to exchange of the summands, exactly the
following data $(p,q;g,h;G)$:
\[
 (4,4;2,2;5),\quad (2,6;4,2;7),\quad (3,3;3,3;7),
 \quad (2,4;5,3;9),\quad (2,3;7,5;13).
\]
Here $G$ is the common multisection genus. For the untwisted cyclic
complements of \cite{Braided,FakeQuadrics,AAHigher}, every such direct sum has
infinite fundamental group, for every boundary gluing.
\end{proposition}
\begin{proof}
Put $n=p(g-1)=q(h-1)$, so $G=n+1$. The Euler characteristic formula is
$e=4n(1-1/p-1/q)$. Thus $e=8$ is equivalent to
\[
 n-\frac np-\frac nq=2,\qquad p\mid n,\quad q\mid n.
\]
Assume $p\le q$. The pair $(2,2)$ cannot occur; for all other pairs the
positive factor $1-1/p-1/q$ is at least $1/6$. Hence $n\le12$.
The divisibility conditions for $1\le n\le12$ give precisely the five
displayed possibilities.

The boundary-injectivity argument does not depend
on this enumeration. Each complement fibres over its base with fibre a
sphere minus at least two disks. The boundary projects to the unbranched
multisection cover. Both the induced map of base surface groups and the
map of the normal circle into the punctured-sphere group are injective.
The two fibration exact sequences therefore show that the boundary group
injects into the complement group. The normal form theorem for amalgamated
products then injects
$\pi_1(\Sigma_G\times S^1)$ into the group of every direct sum. This
subgroup is infinite. An additional surgery, with its own peripheral
calculation, is necessary for simple connectivity.
\end{proof}

\begin{proposition}\label{prop:cs-homology}
Suppose a symplectic four-manifold $M$ contains a genus-two surface of
square $-1$. Sum it with $Q=T^4\#\overline{\CP}{}^2$ along the square-$+1$
surface obtained by blowing up one smooth point of the coordinate-torus
smoothing. For every gluing, the sum $Z$ satisfies
\[
 H_1(Z;\Z)\cong H_1(M;\Z).
\]
In particular, if $M$ is the Cartwright--Steger surface, this numerical
$(e,\sigma)=(8,0)$ proposal would have $H_1(Z;\Z)=\Z^2$.
The existence of the required genus-two surface in $M$ is not asserted.
\end{proposition}
\begin{proof}
The exceptional sphere in $Q$ is a geometric dual, so its puncture kills
the normal meridian in the $Q$ exterior. The sum therefore kills the
meridian on the $M$ side as well. After abelianization, van Kampen gives
the quotient of $H_1(M)\oplus H_1(Q)$ by the surface-gluing relations.
The map from the genus-two surface to $H_1(Q)=\Z^4$ is an isomorphism,
so these relations eliminate precisely the $Q$ summand. For the
Cartwright--Steger surface, $H_1(M)=\Z^2$, $e(M)=3$, and $\sigma(M)=1$;
see \cite{ASY2024}. Since $e(Q)=1$ and $\sigma(Q)=-1$, the numerical
sum has $(e,\sigma)=(8,0)$, but retains the asserted first homology.
\end{proof}

\subsection{Graph blocks and symmetric squares of curves}
\label{sec:symmetric-square-blocks}

There are two related but different constructions that are useful for
signature-zero sums.  The earlier work of the first two authors
\cite{APGokova2008} starts with the Cartesian product
$\Sigma_g\times\Sigma_g$.  If $\gamma$ is an order-$(g+1)$ rotation
with four fixed points, its graphs
\[
\Gamma_i=\{(x,\gamma^i x):x\in\Sigma_g\},\qquad
1\leq i\leq g+1,
\]
are symplectic.  After blowing up the four common fixed points, their
proper transforms are disjoint branch curves.  The cyclic branched
covers in \cite[Section~2]{APGokova2008} give explicit
positive-signature symplectic building blocks.  This supplies a
published graph-configuration antecedent for using group actions on
products of curves in the present geography problem.  The product
$\Sigma_g\times\Sigma_g$ should not, however, be confused with its
symmetric square: passage to the symmetric square introduces branching
along the diagonal.

Write $C=\Sigma_g$ and $S_g=\operatorname{Sym}^2(C)$.  The interchange
involution on $C\times C$ has fixed curve the diagonal, and the quotient
$S_g$ is smooth.  Thus its quotient map is a double cover branched
along a smooth curve, \emph{not} a quotient with isolated $A_1$
singularities.  The following elementary calculations record the
advantages and limitations of this second block.

\begin{proposition}\label{prop:symmetric-square-block}
For $g\geq2$, the symmetric square $S_g$ is a smooth projective
surface satisfying
\[
\pi_1(S_g)\cong H_1(C;\mathbb Z)\cong\mathbb Z^{2g},
\quad e(S_g)=(g-1)(2g-3),\quad\sigma(S_g)=1-g.
\]
In particular,
\[
 c_1^2(S_g)=(g-1)(4g-9).
\]
For $p\in C$, the embedded curve
$C_p=\{p+q:q\in C\}\subset S_g$ is symplectic, has genus $g$,
and satisfies $C_p^2=1$.  After one blowup at a point of $C_p$, its
proper transform $\widehat C_p$ has square zero, and
\[
\pi_1\bigl((S_g\#\overline{\CP}{}^2)
             \setminus\nu\widehat C_p\bigr)
\cong\mathbb Z^{2g}.
\]
The inclusion of $\widehat C_p$ induces the abelianization map
$\pi_1(C)\twoheadrightarrow\mathbb Z^{2g}$ on this exterior.
\end{proposition}
\begin{proof}
The generating series for the Euler characteristics of symmetric
products is $(1-t)^{-e(C)}=(1-t)^{2g-2}$; the coefficient of $t^2$
is $(g-1)(2g-3)$.  Equivalently, the branched double-cover formula
gives $e(C\times C)=2e(S_g)-e(C)$.  Let $D\subset S_g$ be the branch
curve.  Since its inverse image is twice the diagonal,
$D^2=2\Delta^2=4-4g$.  The signature formula for a double cover
branched over $D$ gives
\[
0=\sigma(C\times C)=2\sigma(S_g)-\frac12 D^2,
\]
so $\sigma(S_g)=1-g$.  The claimed Chern number follows from
$c_1^2=2e+3\sigma$.

The standard description of the fundamental group of a symmetric
square gives $\pi_1(S_g)=H_1(C;\mathbb Z)$.  The curves $C_p$ and
$C_q$ for $p\ne q$ meet transversely once at $p+q$, so $C_p^2=1$.
The inclusion of $C_p$ realizes the abelianization homomorphism.
After blowing up one point on $C_p$, the exceptional sphere meets
$\widehat C_p$ transversely once.  Its punctured sphere kills the
meridian of $\widehat C_p$ in the complement.  Van Kampen for the
filling therefore identifies the exterior group with the group of
the blown-up ambient surface, which is $\mathbb Z^{2g}$.
\end{proof}

For $g=2$ this gives the explicit genus-two block
\[
(Q,\widehat C_p)=
\bigl(\operatorname{Sym}^2(\Sigma_2)\#\overline{\CP}{}^2,
\widehat C_p\bigr),\qquad
(e(Q),\sigma(Q))=(2,-2),
\]
with square-zero summing surface and abelian exterior group $\mathbb Z^4$.
This is a possible replacement for a product-surface summand in a
\emph{different} completion problem, not an assertion that the previous
simply connected constructions remain unchanged: the replacement
changes the numerical invariants and the peripheral homomorphism.
For a genus-two symplectic sum with a square-zero surface in another
manifold $X$, the numerical consequences alone are
\[
 e(X\#_{\Sigma_2}Q)=e(X)+6,\qquad
 \sigma(X\#_{\Sigma_2}Q)=\sigma(X)-2.
\]
Thus signature zero requires an input of signature $+2$.  The
positive-signature blocks of \cite{APGokova2008,ASY2024} are natural
candidates to investigate, but they must first be shown to contain a
suitable genus-two surface with the required peripheral maps.

There is a separate equivariant question.  A graph $\Gamma_{\gamma^i}$
in $C\times C$ is sent by factor interchange to
$\Gamma_{\gamma^{-i}}$.  Hence the union of an inverse pair is
interchange invariant, while the diagonal is fixed.  This provides a
concrete route to invariant branch configurations on the symmetric
square.  Before taking further quotients or resolving singularities,
one must compute the stabilizer representation at each intersection
point and the image of the branch meridian in the complement group.
The initial interchange quotient has a \emph{fixed curve} and does not
itself create isolated quotient singularities.  Accordingly, we make
no simple-connectivity, spin, or new signature-zero existence claim
from this equivariant proposal.

\subsection{Involutions of higher mixed sums and their resolutions}
\label{sec:equivariant-mixed}

The cyclic covers of \cite{AAHigher} carry free deck actions. To relate
mixed sums to resolutions of ball-quotient singularities, we instead
construct an action with isolated fixed points. The following symmetric
subfamily illustrates the distinction between the numerical and group
problems without using the diagonal--smoothing model.

\begin{proposition}\label{prop:equivariant-mixed}
Let $C\to D$ be a connected double cover of closed oriented surfaces,
branched at $b>0$ points, where $D$ has genus $h\ge1$ and $b$ is even.
Write $g=2h-1+b/2$ for the genus of $C$. Assume $g\ge2$ and let $p\ge4$
be even. There is a symplectic sum $M$ of two copies of $C\times S^2$
along connected cyclic degree-$p$ multisections, with a symplectic
involution having exactly $4b$ isolated fixed points. Its quotient admits
a symplectic resolution $V$ with
\[
 \sigma(V)=-4b,\qquad e(V)=2(p-2)(g-1)+6b.
\]
The exceptional spheres form a disjoint union of $4b$ configurations of
type $A_1$.
\end{proposition}
\begin{proof}
Choose a smooth map $D\to S^1$ inducing a primitive integral character
and pull it back to $C$, obtaining $u:C\to S^1$. The pullback character
is surjective: a loop in $D$ can be modified by a small meridian of a
branch value to make its monodromy trivial, without changing its integral
character. It then lifts to a closed loop in $C$. In the equator of the
sphere, define the multisection by $z^p=u(c)$. It is connected, has genus
$1+p(g-1)$, and has square zero, with an equatorial normal framing.
The product symplectic form restricts positively to it since the sphere
coordinate has rank at most one.

Let $\tau$ be the covering involution on $C$ and let $\rho(z)=-z$ be
rotation of the sphere in its complex coordinate. The product action
$(\tau,\rho)$ preserves the multisection because $p$ is even. Its fixed
points are the $b$ ramification points paired with the two poles. None
lies on the multisection. Choose invariant area forms on the factors.
The equatorial tangent and latitude directions give an equivariant
trivialization of the symplectic normal bundle (by projection along the
multisection tangent space). In this framing the action on the normal
coordinate is trivial. Identify the two copies by the identity on the
multisection and conjugation on the normal circle. The symplectic sum
can be made equivariantly using invariant tubular neighborhoods and
matching area forms. The action on the seam is free because the action
on the multisection is free. Hence the only fixed points are the $4b$
points in the interiors of the two pieces. Their tangent representations
are $(-1,-1)$, giving $A_1$ singularities.

The sum formulas give $e(M)=4(p-2)(g-1)$ and $\sigma(M)=0$. By the
$G$-signature theorem \cite{AtiyahSingerIII}, each isolated fixed point
of the involution contributes zero to the equivariant signature (both
rotation angles are $\pi$). The quotient therefore has signature zero
before resolution, in the sense of its rational intersection pairing.
Each resolution adds one negative direction. Consequently the signature
of the resolution is $-4b$. Its Euler characteristic is
$(e(M)+4b)/2+4b=2(p-2)(g-1)+6b$.
\end{proof}

This negative signature is an obstruction to obtaining signature zero
by resolving isolated involution fixed points on a signature-zero mixed
sum. More generally, for a symplectic involution on a closed symplectic
four-manifold $M$ with $N$ isolated fixed points and no fixed surfaces,
its $A_1$ resolution satisfies
\[
 e(V)=\frac{e(M)+3N}{2},\qquad
 \sigma(V)=\frac{\sigma(M)}2-N.
\]
Thus the required positive-signature input must have $\sigma(M)=2N$.
For example, $h=1,b=2,p=4$ gives $g=2$, $e(M)=8$, $N=8$ and
$(e(V),\sigma(V))=(16,-8)$. This is not a signature-zero example.
The positive-signature ball-quotient blocks of \cite{ASY2024} suggest
seeking equivariant sums which supply the missing signature, but the
existence of compatible invariant summing surfaces and matching normal
representations must be proved.

There is also a group-theoretic requirement independent of these
formulas. Remove invariant balls around the fixed points of $M$ and
write $U$ for the quotient of the resulting free-action locus. Then
\[
 1\longrightarrow\pi_1(M)\longrightarrow\pi_1(U)
 \longrightarrow\mathbb Z/2\longrightarrow1,
 \qquad
 \pi_1(V)=\pi_1(U)/\langle\!\langle s_1,\ldots,s_N\rangle\!\rangle,
\]
where $s_i$ is the image of the generator of the corresponding
$\mathbb RP^3$ boundary group. Removing balls does not change the
fundamental group upstairs. Each disk bundle of Euler number $-2$ is
simply connected, giving the second equality. In particular, boundary
incompressibility of the original mixed sum does not alone decide
simple connectivity of its resolution. The normal closure must be
computed in the extension group. Likewise the even local lattices do
not settle global spin matching. These two tests are the natural
counterparts of the marked-complement calculations above.

\subsection{Equivariant gluing and smooth structures}
\label{sec:equivariant-exotic}

We examine the quotient construction of Proposition~\ref{prop:equivariant-mixed}
more closely.  The vanishing of the Euler characteristic of the summing
surface is not relevant to the fundamental-group question.  The first
obstruction already appears in rational first homology.

\begin{proposition}\label{prop:quotient-betti}
In Proposition~\ref{prop:equivariant-mixed}, take the gluing to be the
identity in the common surface marking, with the stated normal framing.
Then
\[
 b_1(M)=2g,\qquad b_1(V)=2h.
\]
In particular, for $h\geq1$ the resolved quotient is not simply connected.
Moreover,
\[
\begin{aligned}
 b_2^+(V)&=(p-2)(g-1)+b+2h-1,\\
 b_2^-(V)&=(p-2)(g-1)+5b+2h-1,\\
 c_1^2(V)&=4(p-2)(g-1).
\end{aligned}
\]
If $b\equiv2\pmod4$, then $V$ is nonspin.
\end{proposition}
\begin{proof}
Write $E=(C\times S^2)\setminus\operatorname{int}\nu F_p$.
The inclusion $F_p\to C\times S^2\to C$ is a connected covering
map of degree $p$.  Its map on first homology is surjective over
$\mathbb Q$.  The meridian in $H_1(E;\mathbb Z)$ is torsion, so
$H_1(E;\mathbb Q)=H_1(C;\mathbb Q)$.  Mayer--Vietoris for the
identity double therefore identifies $H_1(M;\mathbb Q)$ with
$H_1(C;\mathbb Q)$.

The induced involution on this group is the covering involution
$\tau_*$.  Removing the isolated fixed points does not change rational
first homology.  Rational transfer for the resulting free action and
Mayer--Vietoris for the exceptional disk bundles show that
\[
 H_1(V;\mathbb Q)\cong H_1(M;\mathbb Q)^{\tau}
 \cong H_1(C;\mathbb Q)^{\tau}
 \cong H_1(D;\mathbb Q).
\]
Thus $b_1(M)=2g$ and $b_1(V)=2h$.  From the Euler characteristic and
signature in Proposition~\ref{prop:equivariant-mixed},
$ b_2(V)=e(V)-2+2b_1(V)$, and the asserted formulas follow.
Finally $\sigma(V)=-4b$.  If $b\equiv2\pmod4$, this is not divisible
by $16$, so Rokhlin's theorem excludes spin.
\end{proof}

For example, $h=1$, $b=2$, and $p=4$ give $g=2$ and
\[
 (e(V),\sigma(V),b_1(V),b_2^+(V),b_2^-(V),c_1^2(V))
 =(16,-8,2,5,13,8).
\]
The exceptional curves are even, but the resulting manifold is
nonspin.  Neither its intersection form nor the number of fixed points
alone determines its fundamental group.

A different equivariant boundary identification can change the first
homology.  Let $f:H_1(F_p;\mathbb Q)\to H_1(C;\mathbb Q)$ be induced by
the covering projection.  The involution acts freely on $F_p$, and
$f$ intertwines its action with $\tau_*$.  Suppose a surface gluing
$\varphi$ commutes with this involution and extends to an equivariant
symplectic normal gluing.  Put
\[
 A_\varphi=(f,-f\circ\varphi_*):
 H_1(F_p;\mathbb Q)^{\tau}
 \longrightarrow H_1(C;\mathbb Q)^{\tau}
 \oplus H_1(C;\mathbb Q)^{\tau}.
\]

\begin{proposition}\label{prop:equivariant-homology-test}
For the equivariant sum obtained with $\varphi$, assume that the only
fixed points are those described in
Proposition~\ref{prop:equivariant-mixed}.  Its resolved quotient
$V_\varphi$ satisfies
\[
 H_1(V_\varphi;\mathbb Q)\cong\operatorname{coker}A_\varphi.
\]
Consequently $b_1(V_\varphi)=0$ if and only if $A_\varphi$ is
surjective.  In the symmetric case a necessary dimension condition is
\[
 p(g-1)+2\geq4h.
\]
\end{proposition}
\begin{proof}
The Mayer--Vietoris sequence for the sum identifies its rational first
homology with the cokernel of the two boundary inclusion maps.
Taking invariants under a finite group is exact over $\mathbb Q$.
The rational first homology of the resolution is the invariant part
of the first homology of the sum, as in the preceding proof.  This
gives the first assertion.  The action on $F_p$ is free, and its
quotient is a surface of genus $(G+1)/2$, where
$G=1+p(g-1)$.  Hence
\[
 \dim H_1(F_p;\mathbb Q)^{\tau}=G+1=p(g-1)+2,
\]
whereas the target of $A_\varphi$ has dimension $4h$.
\end{proof}

Surjectivity in Proposition~\ref{prop:equivariant-homology-test}
does not imply simple connectivity.  For an equivariant sum with
isolated fixed points let $U$ denote the quotient of the free locus,
and let $s_i$ denote the peripheral inertia elements.  One must also
establish
\[
 \pi_1(U)=\langle\!\langle s_1,\ldots,s_N\rangle\!\rangle.
\]
The signature formula from Proposition~\ref{prop:equivariant-mixed}
then gives a second obstruction: if the sum has signature zero and the
action has $N>0$ isolated fixed points with linear representation
$(-1,-1)$, its resolution has signature $-N$.  Thus these particular
quotients do not furnish signature-zero examples without an additional
operation.  Replacing the disjoint exceptional $(-2)$-spheres
individually by rational homology balls is not available: the linking
form of $L(2,1)$ has no metabolizer.

One possible construction of exotic smooth structures would use
surgery on a homologically essential square-zero torus in a
resolved quotient.  The standard knot-surgery formula
\cite{FSKnotsLinks} requires a suitable cusp neighborhood; neither
such a torus nor a simply connected torus exterior has been
established in the present quotient family.  More precisely, suppose
a resolved quotient $V_\varphi$ is simply connected, contains a
$c$-embedded essential square-zero torus $T$ with
$\pi_1(V_\varphi\setminus\nu T)=1$, and has nonzero Seiberg--Witten
invariant.  Under these hypotheses, knot surgery using fibered knots
with distinct Alexander polynomials yields symplectic manifolds with
the same intersection form and distinct Seiberg--Witten invariants.
They are homeomorphic by the simply connected classification and
nondiffeomorphic by the knot-surgery formula.  These hypotheses are
not asserted for the mixed-sum quotients constructed above.

To obtain such an example, one must find an equivariant gluing for which
$A_\varphi$ is surjective and compute the normal closure of the
local inertia elements.  For a signature-zero application, the
fixed-point signature defect must also be compensated, for example
by an equivariant positive-signature summand.  The finite group action alone does not establish an exotic
smooth structure on the resolution.

\appendix
\section{Verification of the C20 source map}\label{sec:c20-checks}

To verify smoothness in \cref{prop:c20-seed} modulo $43$, take
the nine quadrics of \cite[Appendix (7.2)]{BorisovKeum} in the
\texttt{QuadricsW} order \cite{BorisovQuadrics}, and reduce at the
prime over $43$ with $r=6$. The residual-value polynomial of
\cref{prop:c20-seed} has distinct reduced roots $24,26,40$.
For each root $x$, set $u_0=u_1=x^{-1}$, giving $u_1^2/u_0^3=x$,
and use the strata $w_1=\cdots=w_{j-1}=0$, $w_j=1$, for
$1\le j\le6$. Before dehomogenizing, form the Jacobian with
respect to $w_1,\ldots,w_6$. In the first two strata use these
$4$-by-$4$ minors, indexed from zero.
\[
\begin{array}{c|c|c}
j & \text{rows} & \text{columns}\\ \hline
1 & 1,4,6,8 & 1,2,4,5\\
1 & 1,3,6,8 & 1,2,3,4\\
1 & 0,1,2,6 & 1,2,4,5\\
1 & 3,4,6,7 & 1,3,4,5\\
2 & 1,4,6,8 & 0,2,4,5
\end{array}
\]
For $j=1,2$, the reduced Gr\"obner basis of the ideal of
the specialized quadrics and the listed minors is $\{1\}$
in the variables $w_{j+1},\ldots,w_6$, in graded reverse
lexicographic order. For $j=3,4,5$ the quadrics alone give
$\{1\}$, and for $j=6$ one of the evaluated quadrics is
a nonzero constant. This holds at each of the three values. Differentiate before
imposing the stratum equations, form the listed determinants,
then specialize all generators and compute over $\mathbb F_{43}$.
The script \texttt{verify\_appendices.py} performs these tests
from Borisov's coefficient table.

The roots of the monic polynomial $B$ are integral units at
this prime. The quadrics and all $4$-by-$4$ minors define a
projective locus over the finite algebra of residual values.
After extending the valuation, any point above a characteristic-zero
residual value would specialize above a reduced value, contradicting
the unit ideal calculations. In characteristic zero, the fibers
away from $x=0,\infty,1$, including nodal fibers, have degree-six
elliptic normal curve equations in this model. A singular point
would have Jacobian rank at most three, proving smoothness.

For the incidence calculation at $x=1$, up to a scalar
$C^2-Q^3$ is the product
\[
(t-1)\left(t+\frac{-11+r}{16}\right)
\left(t^2+\frac{-11+r}{16}\right)
\left(t^2-\frac{31+3r}{16}t+\frac{5+r}{4}\right).
\]
Put $\lambda=C/Q$ on these roots. At $u_0=u_1=1$ the
parametrization in output~22 of \cite{BorisovData} gives the point
\[
 \left(0,\lambda^2,\lambda,t\lambda,
 \frac{-3+r}{2}+4t+\frac{-3-r}{2}t^2,
 -4+(8+r)t+(-3-r)t^2\right).
\]
In the same order, the first two factors give points on the
lines with row spans
\[
\begin{pmatrix}1&0&0&0&0&0\\0&1&1&1&1&1\end{pmatrix},
\quad
\begin{pmatrix}
1&0&(-7+3r)/4&(-25+11r)/16&(7+11r)/32&0\\
0&1&(1-r)/4&(1-3r)/16&(1-3r)/32&0
\end{pmatrix}.
\]
The last quadratic gives two points in the span of
\[
\begin{pmatrix}
1&0&0&0&0&0\\
0&2&(-3-r)/4&(-9-5r)/16&(-15+13r)/32&(-2+r)/2\\
0&0&0&1&(-7+r)/4&(-21+r)/8
\end{pmatrix}.
\]
In this plane the nine quadrics restrict to multiples of one
nonsingular conic equation. Reduce the coordinates modulo each indicated factor and test
$\operatorname{rank}\binom{M}{p}=\operatorname{rank}M$ for each
resulting row $p$ and matrix $M$ over the factor field. The other
quadratic lies on neither line nor the conic. The four retained
components of the $I_9$ fiber thus carry one, one, two and two
intersections. The script \texttt{check\_incidence.py} verifies
these row-span tests and nonsingularity of the conic.

\section{The ordinary singular values for the Keum contour}
\label{sec:keum-contour-check}

Keep the base coordinate $x=u_1^2/u_0^3$ of
\cref{sec:ordinary-block} and put $r=i\sqrt7$. In this coordinate
the $j$-function of the Jacobian of Keum's fibration is
\[
 j(x)=\frac{\kappa(x)(\kappa(x)-24)^3}{\kappa(x)-27},\qquad
 \kappa(x)=
 \left(\frac{3369}{56}-\frac{4663r}{392}\right)
 \left(1+\frac{935-107r}{466(x-1)}\right)^3 .
\]
Thus the three $I_1$ values are the roots of
\[
\begin{split}
N(x)={}&(12999-4663r)x^3+(80472-30324r)x^2\\
      &-(31458+41706r)x-(11662+14014r).
\end{split}
\]
Here $N=392(x-1)^3(\kappa-27)$.

Exact interpolation verifies the $j$-identity. In $\xi=1/(x-1)$,
numerator and denominator have degrees at most $12$ and $3$:
$I_9$ is the pole of order nine and the other three poles are
simple. The proposed expression has these same bounds, so sixteen
distinct samples suffice. We use the quadrics of
\cite[Appendix (7.6)]{BorisovKeum}, available as
\texttt{QuadricsWforKeum} \cite{BorisovKeumQuadrics}.

For each $t\in\{-8,\ldots,-1,1,\ldots,8\}$ substitute the
values $u_0(t),u_1(t)$ of \cref{sec:ordinary-block} in the
nine quadrics. On the resulting elliptic normal sextic use
the point
\[
 p=\left(0,1,1,t,t^2-\frac{1+r}{3}t+\frac{r-1}{6},
                    \frac{2t^2}{3}-\frac{1+r}{6}t\right).
\]
Let $Q_a$ be the symmetric matrices of the quadrics and take a
local lift $p+v_1s+v_2s^2+v_3s^3$ with second coordinate one.
Normalize the first nonzero coordinate of $v_1$ to one and
use that coordinate, relative to its value at $p$, as parameter;
the corresponding coordinates of $v_2,v_3$ vanish. Solve the jet
equations with left side $(2p^TQ_a v_k)_a$ and right side
$(-\sum_{\ell=1}^{k-1}v_\ell^TQ_a v_{k-\ell})_a$, for $k=1,2,3$.
Hyperplanes vanishing on $p,v_1,v_2$ form $|H-3p|$, with $H$ the
hyperplane class, and give a plane cubic. Applying the linear forms
to $v_3$ gives the image of $p$. Substitute these forms into a
general ternary cubic and solve for membership in the span of
$w_i Q_a(w)$, the products of the nine quadrics by the six
coordinates. At every sample the equation is unique up to scalar.

Use projection from the image of $p$ to put the equation in
the form $LZ^2+QZ+C=0$ with $L,Q,C$ binary forms of
degrees one, two and three. Write $aX^4+bX^3Y+cX^2Y^2+dXY^3+eY^4$
for $Q^2-4LC$, and compute
\[
 I=12ae-3bd+c^2,\qquad
 J=72ace+9bcd-27ad^2-27b^2e-2c^3.
\]
For the sixteen samples the expressions
$6912I^3/(4I^3-J^2)$ are defined and satisfy
\[
 (4I^3-J^2)\,\kappa(\kappa-24)^3
       =6912 I^3(\kappa-27)
\]
over $\Q(r)$, with $\kappa$ evaluated at $x=u_1(t)^2/u_0(t)^3$.
The sixteen values of $x$ are distinct, proving the identity
by the degree bound. The script verifies both distinctness and
the sixteen identities over $\mathbb Q(r)$.

The following table gives rational centers for disks of radius
$10^{-6}$ isolating the punctures used by the Keum contour.
The rows above the last rule are in the cyclic order of their
rays from $x_0=1+i/10$.
\[
\begin{array}{l|r@{\;}l}
\text{puncture}&\multicolumn{2}{c}{\text{center}}\\ \hline
I_1&-5.98478322&-0.78139742i\\
\text{first residual}&-0.96113907&-0.15520499i\\
I_1&-0.32983321&-0.10259104i\\
\text{second residual}&-0.21223744&-0.13876167i\\
I_9&1&\\
I_1&-0.02409598&+1.04001513i\\ \hline
\text{third residual}&0.57846910&+0.50832151i
\end{array}
\]
For $N$ and the residual polynomial of
\cref{prop:actual-residual-polynomial}, expand at each center
and apply Rouch\'e's inequality with the linear Taylor term
on the circle of radius $10^{-6}$. Use the enclosure of $\sqrt7$
in \cref{sec:ordinary-block}, bounding each complex modulus
between its largest absolute coordinate and their sum. The
integer coefficients of $N$ and the unscaled residual polynomial
bound the coefficient-approximation contribution by $10^{-7}$.
All six inequalities are strict. The multiple values are $0,\infty$.

Each segment from $x_0$ to the first six centers stays more
than $1/500$ from every other finite center, including zero
and the third residual center. Projection onto the segment
and comparison of squared distances over $\Q$ give these bounds;
determinants give the displayed cyclic order. A thin closed
neighborhood of the six segments and terminal disks is a disk
$V$ enclosing exactly these punctures. For the first two residual
values the based source permutations are $(26)$ and $(46)$.
To verify them with the Rouch\'e test in
\cref{sec:ordinary-block}, label at $1$ as there, transport
along the segment to $x_0$, and run the same two square loops
with half-width $0.001$ about the original rounded centers,
using the straight paths from $x_0$ to the upper right
corners. These terminal squares and their approach paths lie in a thin
neighborhood of the corresponding rays and avoid the other
punctures. The ordinary fibers give trivial source permutations.
Hence $V$ can be chosen for \cref{thm:explicit-keum-pair}
with these explicit corridors.

\section*{Acknowledgments}
The first author thanks Clifford Taubes for discussions concerning
plumbing constructions and the Bauer--Furuta invariants. He thanks
the Department of Mathematics at Harvard University for its hospitality
during his visits in 2018--2019 and 2026--2027. The first and second
authors discussed the plumbing construction in 2019; the first and
third authors worked on related fake-projective-plane constructions
between 2019 and 2022. The present collaboration began in 2024.

\section*{Declaration of AI use}
We used an LLM for some computations, for suggestions concerning
constructions, and for assistance in developing arguments and revising
the exposition.

\end{document}